\documentclass[11pt,a4paper]{article}

\usepackage[T1]{fontenc}
\usepackage[utf8]{inputenc}
\usepackage{lmodern}
\usepackage{microtype}
\usepackage[margin=1in]{geometry}

\usepackage{amsmath,amssymb,amsfonts,amsthm}
\usepackage{mathtools}
\usepackage{bm}

\usepackage[shortlabels]{enumitem}
\usepackage{algorithm}
\usepackage{algorithmic}

\usepackage{graphicx}
\usepackage{xcolor}
\usepackage{booktabs}
\usepackage{multirow}
\usepackage{makecell}
\usepackage{adjustbox}
\usepackage{float}
\usepackage[section]{placeins}
\usepackage{tikz}
\usepackage{caption}
\usepackage{longtable}
\usepackage{subcaption}
\graphicspath{{./}{figures/}}

\newlength{\tblwidth}
\usepackage[numbers,sort&compress]{natbib}
\bibpunct[, ]{[}{]}{,}{n}{,}{,}

\usepackage[
colorlinks=true,
linkcolor=blue,
citecolor=blue,
urlcolor=blue
]{hyperref}

\theoremstyle{plain}
\newtheorem{theorem}{Theorem}[section]
\newtheorem{lemma}{Lemma}[section]
\newtheorem{proposition}{Proposition}[section]
\newtheorem{corollary}{Corollary}[section]

\theoremstyle{definition}
\newtheorem{definition}{Definition}[section]

\newtheorem{example}{Example}[section]

\theoremstyle{remark}
\newtheorem{remark}{Remark}[section]

\AtBeginDocument{
	\setlength{\abovedisplayskip}{5pt}
	\setlength{\belowdisplayskip}{5pt}
	\setlength{\abovedisplayshortskip}{3pt}
	\setlength{\belowdisplayshortskip}{3pt}
}

\title{Safeguarded Spectral Acceleration of Projected Splitting Methods for Linear Complementarity Problems}

\author{
	Abhishek Kumar Singh Sengar%
	\thanks{Corresponding author. Discipline of Natural Sciences, Indian
		Institute of Information Technology Design and Manufacturing Jabalpur,
		Madhya Pradesh 482005, India. Email:
		\href{mailto:abhishek47sengar@gmail.com}{abhishek47sengar@gmail.com}.}
	\and
	Bharat Kumar%
	\thanks{Department of Economics, Indian Institute of Technology Kanpur,
		Uttar Pradesh 208016, India. Email:
		\href{mailto:bharatnishad.kanpu@gmail.com}{bharatnishad.kanpu@gmail.com}.}
	\and
	Deepmala%
	\thanks{Discipline of Natural Sciences, Indian Institute of Information
		Technology Design and Manufacturing Jabalpur, Madhya Pradesh 482005,
		India. Email: \href{mailto:dmrai23@gmail.com}{dmrai23@gmail.com}.}
}

\date{}

\begin{document}
	
	\maketitle
	
\begin{abstract}
	\noindent
	A safeguarded spectral acceleration framework is developed for the classical projected Gauss-Seidel (PGS) and projected successive overrelaxation (PSOR) methods for large-scale sparse linear complementarity problems. A scalar secant estimate is used to extrapolate the input to a second projected sweep. The trial input is checked using a safeguarding functional, and its projected image is checked using the natural residual. The first projected image is retained if either check fails. Iterate-wise equivalences with two auxiliary-variable formulations are established for specific parameter choices. Global \(R\)-linear convergence is proved under weighted contractivity with fixed-point residual safeguarding and, over the full classical relaxation interval, for symmetric positive definite problems with quadratic-objective safeguarding. A computable relaxation bound is obtained for \(H_+\)-matrices, and a contractive PGS sweep is exhibited for a \(P\)-matrix outside this class. Under strict complementarity, conditions for eliminating an error component and improving on two ordinary sweeps are derived. Numerical experiments on structured test problems, a porous-dam free-boundary problem, and an American put-option pricing problem
	demonstrate substantial improvements over the corresponding classical projected iterations and competitive performance relative to recent modulus-based and projection-based methods.
\end{abstract}
	
	
	\medskip
	
	

\section{Introduction}
\label{sec:introduction}

Given \(A\in\mathbb{R}^{n\times n}\) and \(q\in\mathbb{R}^n\),
the linear complementarity problem, denoted by
\(\operatorname{LCP}(A,q)\), is to find \(z,w\in\mathbb{R}^n\)
such that
\begin{equation}\label{eq:lcp}
	w=Az+q,\qquad z\geq0,\qquad w\geq0,\qquad z^Tw=0.
\end{equation}
The inequalities are understood componentwise. Since \(z\) and
\(w\) are non-negative, the last condition is equivalent to
\(z_iw_i=0\) for every \(i=1,\ldots,n\).

Linear complementarity problems arise in the optimality conditions
of quadratic programs, in economic equilibrium models, and in
engineering applications such as contact mechanics and free-boundary
problems~\cite{CottlePangStone2009,Murty1988,FerrisPang1997}.
Discretizing free-boundary problems can lead to large sparse LCPs,
for which the structure of the coefficient matrix plays an important
role in the choice of solver.
	
Numerical methods for LCPs include pivoting methods
\cite{CottlePangStone2009}, interior-point methods
\cite{KojimaMegiddoYe1992}, and stationary iterative methods.
Matrix-splitting iterations are particularly useful for large sparse
LCPs because their updates can exploit the structure of the coefficient
matrix. The development of projected relaxation methods traces back to
Cyer's systematic overrelaxation method for symmetric positive definite
problems~\cite{Cryer1971}. Mangasarian~\cite{Mangasarian1977} developed
a common framework for projected Jacobi, projected SOR, and projected
symmetric SOR iterations for symmetric LCPs. Ahn~\cite{Ahn1981}
extended the analysis to nonsymmetric problems, and
Pang~\cite{Pang1984} studied convergence of matrix-splitting iterations
for LCPs. Setting the relaxation parameter to \(\alpha=1\) in the
projected successive overrelaxation (PSOR) method gives the projected
Gauss-Seidel (PGS) method. Subsequent developments include modified
AOR and SOR methods for two-cyclic LCPs~\cite{YuanSong2003},
generalized AOR and SOR methods with a positive diagonal relaxation
matrix~\cite{LiDai2007}, and projected iterations based on an SSOR
splitting~\cite{DehghanHajarian2009}.

Modulus-based matrix-splitting methods reformulate the LCP as a
fixed-point equation involving the componentwise absolute value of an
auxiliary variable. Bai~\cite{Bai2010} developed a framework that
recovers several classical modulus iterations as special cases.
Subsequent work extended these methods to \(H\)-matrix
problems~\cite{Li2013}, established improved convergence
conditions~\cite{ZhangRen2013}, and developed accelerated schemes
for \(H_+\)-matrices~\cite{ZhengYin2014}, preconditioned schemes for
\(H\)-matrices~\cite{WuPengLi2018}, and relaxed iterations for positive
definite problems~\cite{WenZhengLiPeng2018}. Extensions of the
splitting strategy include two-step and two-sweep
methods~\cite{Zhang2011,WuLi2016}, modulus-based double
splitting~\cite{FangZhu2019}, and general and double-relaxation
two-sweep schemes~\cite{RenWangTangWang2019,HuangCui2023}.
Multisplitting has also been used in two-stage
methods~\cite{Zhang2014JOTA} and modified synchronous
schemes~\cite{XuZhuPengLiuYin2020}. A different equivalent
fixed-point formulation led to another class of modulus-based
methods~\cite{WuLi2022}, and Fang~\cite{Fang2021} developed
projection-type fixed-point iterations. More recently, Liu et al.~\cite{LiuWangHuang2025} proposed improved
modulus-based and projected Gauss-Seidel methods for LCPs with
\(Z\)-matrices whose diagonal entries may be non-positive. They also
developed an improved modulus-based Jacobi method.

Fixed-point iterations can be accelerated by extrapolating from
successive iterates. Orbach and Crowe~\cite{OrbachCrowe1971} used
the asymptotic behavior of successive iterate differences to estimate
a dominant eigenvalue and extrapolate toward the fixed point. For
LCPs, Hadjidimos and Tzoumas~\cite{HadjidimosTzoumas2009} incorporated
nonstationary extrapolation into modulus and block-modulus algorithms,
and Liu and Zhang~\cite{LiuZhang2026} used momentum to accelerate
modulus iterations. An unsuitable extrapolation can impair the
convergence of a nonsmooth fixed-point iteration, which motivates
acceptance safeguards such as those used in the Anderson acceleration
framework of Zhang et al.~\cite{ZhangODonoghueBoyd2020}.

Recent work has also developed projection-based methods from
reformulations of the LCP. Alcantara and Lee~\cite{AlcantaraLee2025}
recast the LCP as a feasibility problem involving a union of convex
sets and developed alternating and averaged projection methods,
including extrapolated variants. Xiao et al.~\cite{XiaoZhangZhong2026}
formulated the LCP as a least-squares problem over the complementarity
set and proposed a safeguarded projected-gradient method that combines
Barzilai-Borwein step sizes, a projected line search, and an
active-face refinement.

The classical PGS and PSOR methods are attractive for large sparse
LCPs because their component-wise updates exploit the sparsity of
the coefficient matrix. When some components of the error decay
slowly, reaching the prescribed tolerance can require many projected
sweeps. This motivates the use of information from successive sweeps
to construct a safeguarded spectral extrapolation directly in the
original LCP variables while preserving the triangular structure
of the projected splitting map.
	
We develop safeguarded spectrally accelerated variants of PGS and
PSOR, denoted by SA-PGS and SA-PSOR, respectively. A scalar secant
estimate formed from successive iterates and their first projected
images determines a bounded extrapolation coefficient. The method
extrapolates from the first projected image along the displacement
produced by the first sweep and projects the resulting point onto
the non-negative orthant. A second projected sweep at this trial
point produces the accelerated candidate. The candidate is accepted
if the trial point satisfies the safeguarding-functional condition
and the candidate satisfies the natural-residual conditions. If
any condition fails, the first projected image becomes the next
iterate.
	
	The contribution of this work is fourfold:
\begin{itemize}
	\item We develop a safeguarded spectral acceleration framework
	that acts directly on the classical PGS and PSOR sweeps and
	preserves their component-wise updates. We also establish
	iterate-wise equivalences with the auxiliary-variable
	formulations of Fang and Zhu~\cite{FangZhu2019} and
	Fang~\cite{Fang2021} for specific parameter choices.
	
	\item We prove global \(R\)-linear convergence of the iterates
	for contractive sweeps with weighted fixed-point residual
	safeguarding and for symmetric positive definite problems
	with quadratic-objective safeguarding. The analysis gives
	a computable contraction bound for \(H_+\)-matrices and a
	\(P\)-matrix example outside this class with a contractive
	PGS sweep.
	
	\item Under strict complementarity, we show how spectral
	extrapolation can eliminate an error component and give
	conditions under which the safeguarded candidate improves
	on two ordinary projected sweeps.
	
	\item We compare SA-PGS and SA-PSOR with their classical
	counterparts and with recent modulus-based and projection-based
	solvers. We also assess the effect of spectral extrapolation by repeating
	selected runs with extrapolation disabled and the same sweep
	procedure.
\end{itemize}
	
Section~\ref{sec:preliminaries} introduces the notation and
preliminary results. Section~\ref{sec:projected-equivalence}
expresses the classical PGS and PSOR iterations through a common
projected splitting map and establishes their iterate-wise
equivalences with two auxiliary-variable formulations.
Section~\ref{sec:proposed-methods} develops the safeguarded
spectral acceleration framework. Section~\ref{sec:convergence}
establishes global convergence and analyzes the local effect
of extrapolation. Section~\ref{sec:numerics} presents the
numerical experiments, and Section~\ref{sec:conclusions} gives
the concluding remarks.
	
	\section{Preliminaries}\label{sec:preliminaries}
	
	This section introduces the notation and standard results used in the
	subsequent development. For further details, see \cite{CottlePangStone2009,BermanPlemmons1994}.
	
	Vector and matrix inequalities are understood component-wise. For
	\(x=(x_i)\in\mathbb{R}^n\) and \(A=(a_{ij})\in\mathbb{R}^{n\times n}\),
	the symbols \(|x|=(|x_i|)\) and \(|A|=(|a_{ij}|)\) denote the corresponding
	component-wise absolute values. Let
	$
	\mathbb{R}_+^n
	:=
	\{x\in\mathbb{R}^n:x\geq0\}.
	$
	For \(t\in\mathbb{R}\), define
	$
	[t]_+:=\max\{t,0\}.
	$
For \(x=(x_i)\in\mathbb{R}^n\), the positive part is defined
componentwise by
\[
[x]_+:=\bigl([x_1]_+,\ldots,[x_n]_+\bigr)^T.
\]
Thus, \([x]_+\) is the Euclidean projection of \(x\) onto
\(\mathbb{R}_+^n\). For \(a,b\in\mathbb{R}\), the scalar positive-part mapping satisfies
	\(|[a]_+-[b]_+|\leq |a-b|\). Applying this inequality componentwise
	gives non-expansiveness in the Euclidean norm:
	$
	\|[x]_+-[y]_+\|_2\leq\|x-y\|_2,
	~ x,y\in\mathbb{R}^n.$ The component-wise minimum of two vectors \(x,y\) is
	denoted by \(\min\{x,y\}\).
	
	The spectral radius of a square matrix \(B\) is denoted by \(\rho(B)\). The notation \(\|\cdot\|_2\) denotes the Euclidean norm for vectors and the corresponding induced norm for matrices. For \(\zeta\in\mathbb{R}^n\) with \(\zeta>0\), the weighted
	infinity norm is defined by
	\[
	\|x\|_{\infty,\zeta}
	:=\max_{1\leq i\leq n}\frac{|x_i|}{\zeta_i},
	\qquad x\in\mathbb{R}^n.
	\]
	The vector whose entries are all equal to one is denoted by
	\(\mathbf{1}\).
	
	The solution set of \(\operatorname{LCP}(A,q)\) is denoted by
	\[
	\operatorname{SOL}(A,q)
	:=
	\left\{
	z\in\mathbb{R}^n:
	z\geq0,\quad Az+q\geq0,\quad
	z^T(Az+q)=0
	\right\}.
	\]
	The natural residual of \(\operatorname{LCP}(A,q)\) is defined by
	\begin{equation}\label{eq:natural-residual}
		\mathcal{R}(z)
		:=
		\bigl\|\min\{z,Az+q\}\bigr\|_2.
	\end{equation}
	Since
	$
	\min\{z,Az+q\}
	=
	z-\bigl[z-(Az+q)\bigr]_+,
	$
	\(\mathcal{R}\) is the projection residual associated with the
	variational-inequality formulation of the LCP; see
	\cite{PappalardoMastroeniPassacantando2016}. The residual function
	\(\mathcal{R}:\mathbb{R}^n\to\mathbb{R}_+\) is continuous and satisfies
	$
	\mathcal{R}(z)=0
	\quad\Longleftrightarrow\quad
	z\in\operatorname{SOL}(A,q).
	$
	
	We next recall the matrix classes used in the convergence analysis.

	\begin{definition}
		Let \(\mathcal C\) be a nonempty subset of a normed space
		\((X,\|\cdot\|)\). A map \(T:\mathcal C\to\mathcal C\) is called
		a contraction if there exists \(\kappa\in[0,1)\) such that
		\[
		\|T(x)-T(y)\|\leq\kappa\|x-y\|,
		\qquad x,y\in\mathcal C.
		\]
	\end{definition}
	
	\begin{definition}[\(Q\)-linear convergence]
		A sequence \(\{z^k\}\) is said to converge \(Q\)-linearly to \(z^\ast\)
		with respect to the norm \(\|\cdot\|\) if there exist
		\(\eta\in(0,1)\) and an integer \(k_0\geq 0\) such that
		\[
		\|z^{k+1}-z^\ast\|
		\leq \eta\|z^k-z^\ast\|,
		\qquad k\geq k_0.
		\]
		For scalar sequences, absolute value is used in place of the norm.
	\end{definition}
	
	\begin{definition}[\(R\)-linear convergence]
		A sequence \(\{z^k\}\) in a normed space converges \(R\)-linearly
		to \(z^*\) if there exist constants \(C>0\) and \(r\in(0,1)\)
		and an integer \(k_0\geq0\) such that
		\[
		\|z^k-z^*\|\leq Cr^{k-k_0},
		\qquad k\geq k_0.
		\]
	\end{definition}

	\begin{definition}
		A matrix \(A\in\mathbb{R}^{n\times n}\) is called a \(P\)-matrix if all
		its principal minors are positive.
	\end{definition}
	
	\begin{definition}
		A real square matrix is called a \(Z\)-matrix if all its off-diagonal
		entries are non-positive. A \(Z\)-matrix \(A\) is called a non-singular
		\(M\)-matrix if it is non-singular and \(A^{-1}\geq 0\).
	\end{definition}
	
	\begin{definition}
		For \(A=(a_{ij})\in\mathbb{R}^{n\times n}\), the comparison matrix
		\(\langle A\rangle=(\alpha_{ij})\) is defined by
		\[
		\alpha_{ij}
		=
		\begin{cases}
			|a_{ii}|,  & i=j,\\
			-|a_{ij}|, & i\neq j.
		\end{cases}
		\]
		The matrix \(A\) is called an \(H\)-matrix if \(\langle A\rangle\) is a
		non-singular \(M\)-matrix. If, in addition, \(a_{ii}>0\) for every
		\(i=1,2,\ldots,n\), then \(A\) is called an \(H_+\)-matrix.
	\end{definition}
	
	\begin{definition}
		A real symmetric matrix \(A\in\mathbb{R}^{n\times n}\) is called
		symmetric positive definite if
		$
		x^T A x>0
		~\text{for every }x\in\mathbb{R}^n\setminus\{0\}.
		$
	\end{definition}
	
	\begin{definition}
		For real symmetric matrices \(A,B\in\mathbb{R}^{n\times n}\),
		we write \(A\succeq B\) if \(A-B\) is positive semidefinite,
		that is,
		$
		x^T(A-B)x\geq0
		\qquad\text{for every }x\in\mathbb{R}^n.
		$
	\end{definition}
	
	In particular, \(A\succeq mI\) means that
	\(x^TAx\geq m\|x\|_2^2\) for every \(x\in\mathbb{R}^n\).
	If \(A\) is symmetric positive definite, this holds with
	\(m=\lambda_{\min}(A)>0\), the smallest eigenvalue of \(A\).

	\begin{definition}
		A decomposition \(A=M-N\), where \(M\) is non-singular, is called a
		splitting of matrix \(A\).
	\end{definition}
	The following standard properties of non-singular \(M\)-matrices will be
	used in the matrix-specific convergence analysis.
	
	\begin{lemma}[\cite{BermanPlemmons1994}]
		\label{lem:Mmatrix-properties}
		The following statements hold.
		
		\begin{enumerate}[(i)]
			\item Let \(B\geq0\) and \(p>0\). Then \(pI-B\) is a non-singular
			\(M\)-matrix if and only if \(\rho(B)<p\).
			
			\item Let \(C\) be a non-singular \(M\)-matrix and let \(E\geq0\). If
			\(C-E\) is also a non-singular \(M\)-matrix, then
			$
			\rho(C^{-1}E)<1.
			$
		\end{enumerate}
	\end{lemma}
	
	The following facts connect the matrix classes above with the existence and
	uniqueness of solutions of the LCP.
	
	\begin{lemma}[\cite{CottlePangStone2009,BermanPlemmons1994}]
		\label{lem:Pmatrix-properties}
		The following statements hold.
		
		\begin{enumerate}[(i)]
			\item A matrix \(A\) is a \(P\)-matrix if and only if
			\(\operatorname{LCP}(A,q)\) has a unique solution for every
			\(q\in\mathbb{R}^n\).
			
			\item Every \(H_+\)-matrix is a \(P\)-matrix.
			
			\item Every symmetric positive definite matrix is a \(P\)-matrix.
		\end{enumerate}
	\end{lemma}

\section{Classical projected methods and equivalent formulations}
\label{sec:projected-equivalence}

We express the classical projected successive overrelaxation (PSOR) and
projected Gauss-Seidel (PGS) methods for \(\operatorname{LCP}(A,q)\) through
a common projected splitting map \(T_\alpha\). One application of
\(T_\alpha\) performs a projected sweep, and its fixed points are exactly
the solutions of the LCP. We also identify the parameter choices under
which two auxiliary-variable formulations recover the same iterates as
PGS and PSOR, respectively. The map \(T_\alpha\) provides the base sweep
for the safeguarded spectral acceleration developed in
Section~\ref{sec:proposed-methods}.

\subsection{Projected SOR and projected Gauss-Seidel iterations}
	\label{subsec:projected-methods}
	
	Consider \(\operatorname{LCP}(A,q)\) defined in \eqref{eq:lcp}. Write
	\(A=D-L-U\), where \(D=\operatorname{diag}(a_{11},\ldots,a_{nn})\), and
	\(-L\) and \(-U\) are the strictly lower and upper triangular parts of
	\(A\), respectively. We assume that \(a_{ii}>0\) for every
	\(i=1,\ldots,n\). For a fixed relaxation parameter \(\alpha>0\), the
	PSOR sweep obtained from Ahn's projected iteration \cite{Ahn1981}
	corresponds to the splitting
	\begin{equation}\label{eq:sor-splitting}
		A=M_\alpha-N_\alpha,\qquad
		M_\alpha=\frac{1}{\alpha}D-L,\qquad
		N_\alpha=\left(\frac{1}{\alpha}-1\right)D+U.
	\end{equation}
	
	For the splitting in \eqref{eq:sor-splitting}, define the projected
	splitting map \(T_\alpha\) by taking \(T_\alpha(z)=y\) for each
	\(z\in\mathbb{R}^n\), where \(y\) solves the triangular complementarity
	problem
	\begin{equation}\label{eq:projected-inner-lcp}
		\operatorname{LCP}(M_\alpha,q-N_\alpha z)
		\qquad
		\left\{
		\begin{aligned}
			y &\geq 0,\\
			M_\alpha y+q-N_\alpha z &\geq 0,\\
			y^T\bigl(M_\alpha y+q-N_\alpha z\bigr) &= 0.
		\end{aligned}
		\right.
	\end{equation}
	Since \(M_\alpha\) is lower triangular with positive diagonal entries,
	all its principal minors are positive. Thus \(M_\alpha\) is a
	\(P\)-matrix, so \eqref{eq:projected-inner-lcp} has a unique solution
	for every \(z\), and \(T_\alpha\) is well defined.
	
For \(c>0\), the scalar complementarity conditions \(s\geq 0\),
\(cs-b\geq 0\), and \(s(cs-b)=0\) are equivalent to
\(s=[b/c]_+\). Applying this observation to the \(i^{th}\) component of
\eqref{eq:projected-inner-lcp} with \(c=a_{ii}/\alpha\) gives, for
\(y=T_\alpha(z)\),
\begin{equation}\label{eq:projected-splitting-map}
	y_i
	=
	\left[
	(1-\alpha)z_i
	+\frac{\alpha}{a_{ii}}
	\left(
	\sum_{j<i} l_{ij}y_j
	+\sum_{j>i} u_{ij}z_j
	-q_i
	\right)
	\right]_+,
	\qquad i=1,\ldots,n.
\end{equation}
The components are computed in increasing index order. Thus the
\(i^{th}\) update uses the newly computed \(y_j\) for \(j<i\) and the
input values \(z_j\) for \(j>i\).	
	
Starting from \(z^0\geq 0\), the classical PSOR method applies the
sweep \eqref{eq:projected-splitting-map} repeatedly, giving
\(z^{k+1}=T_\alpha(z^k)\). For \(\alpha=1\), the term
\((1-\alpha)z_i\) vanishes and the sweep reduces to the classical PGS method. The iteration is terminated when the natural residual
in \eqref{eq:natural-residual} satisfies
\(\mathcal{R}(z^{k+1})\leq\varepsilon\) for the prescribed tolerance
\(\varepsilon>0\).
	
Setting \(y=z\) in \eqref{eq:projected-inner-lcp} gives
\[
M_\alpha z+q-N_\alpha z=Az+q.
\]
Thus \(z\) solves the triangular complementarity problem with input
\(z\) if and only if it solves the original LCP. Since the triangular
problem has the unique solution \(T_\alpha(z)\), we obtain
\begin{equation}\label{eq:fixed-point-equivalence}
	z=T_\alpha(z)
	\quad\Longleftrightarrow\quad
	z\in\operatorname{SOL}(A,q).
\end{equation}

Algorithm~\ref{alg:projected-splitting} summarizes the classical
projected splitting iteration.

\begin{algorithm}[h]
	\caption{Projected splitting iteration}
	\label{alg:projected-splitting}
	\begin{algorithmic}[1]
		\REQUIRE Initial vector \(z^0\geq 0\), relaxation parameter
		\(\alpha>0\), and tolerance \(\varepsilon>0\)
		\FOR{\(k=0,1,2,\ldots\)}
		\STATE Compute \(z^{k+1}=T_\alpha(z^k)\) using
		\eqref{eq:projected-splitting-map}.
		\IF{\(\mathcal{R}(z^{k+1})\leq\varepsilon\)}
		\STATE \textbf{stop}
		\ENDIF
		\ENDFOR
	\end{algorithmic}
\end{algorithm}

\subsection{Related auxiliary-variable formulations}
	\label{subsec:related-formulations}
	
	Mezzadri \cite{Mezzadri2019} established iterate-wise equivalences
	between several projected and modulus-based splitting methods. We
	consider two related formulations within this setting: the
	modulus-based matrix double-splitting method of Fang and Zhu
	\cite{FangZhu2019} and the Gauss-Seidel type fixed-point iteration of
	Fang \cite{Fang2021}. In each case, we identify parameter choices for
	which the recovered iterates follow the sweep
	\eqref{eq:projected-splitting-map}, with the projected method starting
	from the recovered initial point.
	
The double-splitting method of Fang and Zhu \cite{FangZhu2019} uses
two splittings \(A=M_1-N_1=M_2-N_2\). We take
\[
M_1=D-L,\qquad N_1=U,\qquad
M_2=D-U,\qquad N_2=L,\qquad \Omega=D.
\]
	These choices give the \(\mathrm{MB\text{-}DS}_L\) iteration
	\begin{equation}\label{eq:mbds-L-iteration}
		(2D-L)x^{k+1}
		=U\bigl(x^k+|x^k|\bigr)+L|x^{k+1}|-\gamma q,
		\qquad
		z^k=\frac{|x^k|+x^k}{\gamma},
	\end{equation}
	where \(x^k\) is the auxiliary iterate, \(z^k\) is the recovered LCP
	iterate, and \(\gamma>0\).

Fang's Algorithm~2 \cite{Fang2021} uses a positive diagonal matrix \(\Omega\). With
\(\xi^k\) denoting the auxiliary iterate, the iteration and the
recovered LCP iterate are given by
\begin{equation}\label{eq:fang-algorithm2}
	\xi^{k+1}
	=
	\bigl(I-\Omega(D-U)\bigr)[\xi^k]_+
	+\Omega L[\xi^{k+1}]_+
	-\Omega q,
	\qquad
	z^k=[\xi^k]_+.
\end{equation}
Since \(L\) is strictly lower triangular, the components of
\(\xi^{k+1}\) are computed in increasing index order. To relate
\eqref{eq:fang-algorithm2} to the projected sweep
\eqref{eq:projected-splitting-map}, we take
\(\Omega=\alpha D^{-1}\).	
	
\begin{proposition}\label{prop:iteration-equivalence}
	The recovered LCP iterates satisfy the following identities for
	every \(k\geq 0\).
	\begin{enumerate}[(i)]
		\item If \(\{x^k\}\) is generated by
		\eqref{eq:mbds-L-iteration}, then the recovered iterates
		satisfy \(z^{k+1}=T_1(z^k)\). Thus they coincide with the PGS
		iterates starting from the initial point \(z^0\).
		
		\item If \(\{\xi^k\}\) is generated by
		\eqref{eq:fang-algorithm2} with
		\(\Omega=\alpha D^{-1}\), then the recovered iterates satisfy
		\(z^{k+1}=T_\alpha(z^k)\). Thus they coincide with the PSOR
		iterates starting from the initial point \(z^0\).
	\end{enumerate}
\end{proposition}

The proof of Proposition~\ref{prop:iteration-equivalence} is given in
Appendix~\ref{app:iteration-equivalence}. In
Section~\ref{sec:proposed-methods}, we use the projected sweep
\(T_\alpha(z^k)\) to construct a spectral trial point. A second
projected sweep produces the candidate to be tested by the safeguards.

	\section{Safeguarded spectrally accelerated projected methods}
	\label{sec:proposed-methods}
	
	Fix the relaxation parameter \(\alpha>0\) and let \(T_\alpha\) denote
	the projected splitting map defined in \eqref{eq:projected-inner-lcp}
	and computed by the sweep \eqref{eq:projected-splitting-map}. The
	displacement from the current iterate to its first projected image
	gives the extrapolation direction. We project the extrapolated point
	onto \(\mathbb{R}_+^n\) and apply a second projected sweep to obtain
	the accelerated candidate. If the candidate satisfies the
	safeguarding conditions, it becomes the next iterate. Otherwise, we
	retain the first projected image.
	
	\subsection{Spectral extrapolation}
	\label{subsec:spectral-extrapolation}
	
	At outer iteration \(k\), let \(z^k\in\mathbb{R}_+^n\) be the current
	iterate. Its first projected image is
	\begin{equation}\label{eq:base-image}
		u^k=T_\alpha(z^k).
	\end{equation}
	For \(k\geq 1\), define the secant differences
	\begin{equation}\label{eq:secant-differences}
		s^k=z^k-z^{k-1},
		\qquad
		p^k=u^k-u^{k-1}.
	\end{equation}
	Here \(s^k\) is the change in the input to \(T_\alpha\), and \(p^k\)
	is the corresponding change in its output.
	
When \(s^k\neq 0\), we fit a scalar multiple of \(s^k\) to the
output difference \(p^k\) in \eqref{eq:secant-differences}.
Minimizing \(\|p^k-\mu s^k\|_2^2\) over \(\mu\in\mathbb{R}\)
gives the spectral estimate
\begin{equation}\label{eq:spectral-quotient}
	\mu_k
	=
	\frac{(s^k)^Tp^k}{(s^k)^Ts^k}.
\end{equation}
Thus \(\mu_k s^k\) is the component of \(p^k\) along \(s^k\).

Let \(z^*\) be a solution of the LCP and set \(e^k=z^k-z^*\).
To motivate the extrapolation coefficient, suppose that one
projected sweep acts on this error according to the scalar model
\[
u^k-z^*=\lambda e^k,
\qquad 0<\lambda<1.
\]
Then \(u^k-z^k=-(1-\lambda)e^k\), so the extrapolated point
before projection satisfies
\[
u^k+\gamma(u^k-z^k)-z^*
=
\bigl[\lambda-\gamma(1-\lambda)\bigr]e^k.
\]
The coefficient of \(e^k\) vanishes for
\(\gamma=\lambda/(1-\lambda)\). Replacing \(\lambda\) by the spectral
estimate \(\mu_k\) from \eqref{eq:spectral-quotient} gives the
untruncated extrapolation coefficient \(\mu_k/(1-\mu_k)\) for
\(0<\mu_k<1\).
	
	The same trial can be written in terms of the vector fixed-point
	residual \(F_\alpha(z)=z-T_\alpha(z)\). Since
	\(F_\alpha(z^k)-F_\alpha(z^{k-1})=s^k-p^k\), for \(0<\mu_k<1\) we have
	\[
	u^k+\frac{\mu_k}{1-\mu_k}(u^k-z^k)
	=
	z^k-
	\frac{(s^k)^Ts^k}
	{(s^k)^T\bigl(F_\alpha(z^k)-F_\alpha(z^{k-1})\bigr)}
	F_\alpha(z^k).
	\]
	The coefficient multiplying \(F_\alpha(z^k)\) is the first
	Barzilai-Borwein (BB1) step length applied to the splitting residual
	\cite{BarzilaiBorwein1988,LaCruzMartinezRaydan2006}.

Let \(\bar{\gamma}>0\) be an upper bound and let
\(0\leq\underline{\gamma}\leq\bar{\gamma}\) be an activation
threshold. For \(k\geq 1\) and \(s^k\neq 0\), define the tentative
extrapolation coefficient by
\begin{equation}\label{eq:tentative-gamma}
	\widehat{\gamma}_k
	=
	\begin{cases}
		0, & \mu_k\leq 0,\\[1mm]
		\displaystyle
		\min\left\{\bar{\gamma},\frac{\mu_k}{1-\mu_k}\right\},
		& 0<\mu_k<1,\\[3mm]
		\bar{\gamma}, & \mu_k\geq 1.
	\end{cases}
\end{equation}
The extrapolation coefficient used in the trial is
\begin{equation}\label{eq:spectral-parameter}
	\gamma_k
	=
	\begin{cases}
		0, & \widehat{\gamma}_k<\underline{\gamma},\\
		\widehat{\gamma}_k,
		& \widehat{\gamma}_k\geq\underline{\gamma}.
	\end{cases}
\end{equation}
If \(k=0\), or if \(k\geq 1\) and \(s^k=0\), set \(\gamma_k=0\).
Thus \(0\leq\gamma_k\leq\bar{\gamma}\) in every outer iteration.
The upper bound limits the extrapolation, and the activation
threshold suppresses small spectral corrections.	
	
Using the extrapolation coefficient \(\gamma_k\) from
\eqref{eq:spectral-parameter}, we define the projected trial point by
\begin{equation}\label{eq:extrapolated-point}
	v^k
	=
	\bigl[u^k+\gamma_k(u^k-z^k)\bigr]_+.
\end{equation}
The positive-part operator ensures that \(v^k\in\mathbb{R}_+^n\).
A second projected sweep, applied at \(v^k\), gives the accelerated
candidate
\begin{equation}\label{eq:accelerated-candidate}
	\widehat{u}^{\,k}=T_\alpha(v^k).
\end{equation}
The acceptance tests below determine whether the next iterate is
\(\widehat{u}^{\,k}\) or the first projected image \(u^k\).

\subsection{Safeguarding functionals and acceptance test}
\label{subsec:merit-safeguard}

The acceptance test uses the natural residual in
\eqref{eq:natural-residual} together with a safeguarding functional.
For a positive weight vector \(\zeta>0\), define the weighted
fixed-point residual by
\begin{equation}\label{eq:fixed-point-merit}
	\Psi_{\alpha,\zeta}(z)
	=
	\|z-T_\alpha(z)\|_{\infty,\zeta},
	\qquad z\in\mathbb{R}_+^n.
\end{equation}
By \eqref{eq:fixed-point-equivalence}, this residual vanishes
exactly at the solutions of \(\operatorname{LCP}(A,q)\). We use it
as a safeguarding functional when \(T_\alpha\) satisfies the
weighted contraction condition stated in
Section~\ref{sec:convergence}.	
	
When \(A\) is symmetric positive definite, the second safeguarding
functional is the objective of the strictly convex quadratic program
\[
\min_{z\in\mathbb{R}_+^n}\varphi(z),
\qquad
\varphi(z)=\tfrac12 z^TAz+q^Tz.
\]
Since \(\nabla\varphi(z)=Az+q\), the optimality conditions of this
problem are exactly the conditions in \eqref{eq:lcp}. Its unique
minimizer \(z^*\) is therefore the unique solution of the LCP.
The constant \(\varphi(z^*)\) cancels when two objective gaps
\(\varphi(z)-\varphi(z^*)\) are compared, so the safeguard can use
\(\varphi\) directly.	
	
We write \(\mathcal{V}_\alpha\) for the safeguarding functional
selected for the problem and keep this choice fixed throughout the
iteration:
\begin{equation}\label{eq:safeguard-functional}
	\mathcal{V}_\alpha(z)
	=
	\begin{cases}
		\varphi(z),
		& \text{if \(A\) is symmetric positive definite and
			\(0<\alpha<2\)},\\[1mm]
		\Psi_{\alpha,\zeta}(z),
		& \text{when the weighted contraction condition holds}.
	\end{cases}
\end{equation}
When both choices
are applicable, the quadratic objective is used in the numerical
experiments.

Let \(\theta\in(0,1)\) be the prescribed residual reduction factor.
The accelerated candidate \(\widehat{u}^{\,k}\) is accepted if all
three conditions hold:
\begin{equation}\label{eq:accelerated-acceptance}
	\begin{aligned}
		\textup{(S1)}\qquad
		&\mathcal{V}_\alpha(v^k)
		\leq \mathcal{V}_\alpha(z^k),\\
		\textup{(S2)}\qquad
		&\mathcal{R}(\widehat{u}^{\,k})
		\leq \mathcal{R}(u^k),\\
		\textup{(S3)}\qquad
		&\mathcal{R}(\widehat{u}^{\,k})
		\leq \theta\,\mathcal{R}(z^k).
	\end{aligned}
\end{equation}
Condition \textup{(S1)} controls the safeguarding functional at the
trial point \(v^k\) and provides the bound used in the convergence
analysis. Conditions \textup{(S2)} and \textup{(S3)} compare the
natural residual of the accelerated candidate with that of the first
projected image and the prescribed fraction of the current residual,
respectively.	
	
The next iterate is selected by
\begin{equation}\label{eq:saps-update}
	z^{k+1}
	=
	\begin{cases}
		\widehat{u}^{\,k},
		& \text{if all conditions in
			\eqref{eq:accelerated-acceptance} hold},\\[1mm]
		u^k,
		& \text{otherwise}.
	\end{cases}
\end{equation}
On rejection, the method retains the first projected image already
computed in \eqref{eq:base-image}.	
	
If the method reaches the trial step with \(\gamma_k=0\), then
\eqref{eq:extrapolated-point} gives \(v^k=[u^k]_+=u^k\), since the
first projected image is non-negative. The candidate is therefore
\[
\widehat{u}^{\,k}=T_\alpha(u^k)=T_\alpha^2(z^k),
\]
where \(T_\alpha^2=T_\alpha\circ T_\alpha\). In this case, condition
\textup{(S1)} reduces to
\(\mathcal{V}_\alpha(u^k)\leq\mathcal{V}_\alpha(z^k)\), which follows
from the one-sweep decrease proved in Section~\ref{sec:convergence}.
Conditions \textup{(S2)} and \textup{(S3)} then determine whether the
second projected image is accepted.	
	
When \(\mathcal{V}_\alpha=\Psi_{\alpha,\zeta}\), the two values in
condition \textup{(S1)} can be computed from the projected images
already available in \eqref{eq:base-image} and
\eqref{eq:accelerated-candidate}. In fact,
\[
\Psi_{\alpha,\zeta}(z^k)
=\|z^k-u^k\|_{\infty,\zeta},
\qquad
\Psi_{\alpha,\zeta}(v^k)
=\|v^k-\widehat{u}^{\,k}\|_{\infty,\zeta}.
\]
Thus the two projected sweeps supply all the map evaluations needed
for this safeguard.	
	
Algorithm~\ref{alg:saps} summarizes the safeguarded projected
iteration.

\begin{algorithm}[H]
	\caption{Safeguarded spectrally accelerated projected method}
	\label{alg:saps}
	\begin{algorithmic}[1]
		\REQUIRE Initial point \(z^0\in\mathbb{R}_+^n\), relaxation
		parameter \(\alpha>0\), tolerance \(\varepsilon>0\), residual
		reduction factor \(\theta\in(0,1)\), upper bound
		\(\bar{\gamma}>0\), activation threshold
		\(0\leq\underline{\gamma}\leq\bar{\gamma}\), and an applicable
		safeguarding functional \(\mathcal{V}_\alpha\) from
		\eqref{eq:safeguard-functional}.
		
		\FOR{\(k=0,1,2,\ldots\)}
		\IF{\(\mathcal{R}(z^k)\leq\varepsilon\)}
		\STATE \textbf{return} \(z^k\).
		\ENDIF
		
		\STATE Compute the first projected image
		\(u^k=T_\alpha(z^k)\).
		\IF{\(\mathcal{R}(u^k)\leq\varepsilon\)}
		\STATE \textbf{return} \(u^k\).
		\ENDIF
		
		\STATE Set \(\gamma_k=0\).
		\IF{\(k\geq 1\)}
		\STATE Compute \(s^k\) and \(p^k\) from
		\eqref{eq:secant-differences}.
		\IF{\(s^k\neq 0\)}
		\STATE Compute \(\mu_k\) from
		\eqref{eq:spectral-quotient}.
		\STATE Compute \(\widehat{\gamma}_k\) and
		\(\gamma_k\) from \eqref{eq:tentative-gamma}
		and \eqref{eq:spectral-parameter}.
		\ENDIF
		\ENDIF
		
		\STATE Form the projected trial point \(v^k\) using
		\eqref{eq:extrapolated-point}.
		\STATE Apply a second projected sweep to compute
		\(\widehat{u}^{\,k}=T_\alpha(v^k)\).
		\IF{all three conditions in
			\eqref{eq:accelerated-acceptance} hold}
		\STATE Set \(z^{k+1}=\widehat{u}^{\,k}\).
		\ELSE
		\STATE Set \(z^{k+1}=u^k\).
		\ENDIF
		\ENDFOR
	\end{algorithmic}
\end{algorithm}

For \(\alpha=1\), Algorithm~\ref{alg:saps} gives the safeguarded
spectrally accelerated projected Gauss-Seidel method (SA-PGS).
For an admissible relaxation parameter \(\alpha\neq 1\), it gives the
safeguarded spectrally accelerated projected successive overrelaxation
method (SA-PSOR). 
%

\section{Convergence analysis}
\label{sec:convergence}

Let \(\{z^k\}\) be the sequence generated by \eqref{eq:saps-update}
with the stopping tests omitted. We first establish global convergence
under a weighted contraction condition on \(T_\alpha\) using the
weighted fixed-point residual as the safeguarding functional. We then
give a computable criterion for this condition and derive its explicit
form for \(H_+\)-matrices. For symmetric positive definite matrices,
we establish global convergence using the quadratic functional.
Finally, we analyze the local effect of spectral extrapolation after
identification of the active set.

\subsection{Convergence under a weighted contraction condition}
\label{subsec:contraction-convergence}

For the given \(\operatorname{LCP}(A,q)\), suppose that there exist
a vector \(\zeta>0\) and a constant \(0<\kappa_\alpha<1\) such that
\begin{equation}\label{eq:weighted-contraction}
	\|T_\alpha(x)-T_\alpha(y)\|_{\infty,\zeta}
	\leq \kappa_\alpha\|x-y\|_{\infty,\zeta},
	\qquad x,y\in\mathbb{R}_+^n.
\end{equation}
We consider the iteration with the safeguarding functional
\(\mathcal V_\alpha=\Psi_{\alpha,\zeta}\), using the same weight
\(\zeta\) as in \eqref{eq:weighted-contraction}.

The non-negative orthant is complete in the weighted norm, and
\(T_\alpha\) maps it into itself. Hence, by the Banach fixed-point
theorem, \(T_\alpha\) has a unique fixed point \(z^*\).
By \eqref{eq:fixed-point-equivalence}, \(z^*\) is the unique solution
of \(\operatorname{LCP}(A,q)\).

\begin{lemma}\label{lem:fixed-point-merit-estimates}
	Suppose that \eqref{eq:weighted-contraction} holds, and let \(z^*\)
	be the unique solution of \(\operatorname{LCP}(A,q)\).
	Then, for every \(z\in\mathbb{R}_+^n\),
	\[
	\Psi_{\alpha,\zeta}\bigl(T_\alpha(z)\bigr)
	\leq \kappa_\alpha\Psi_{\alpha,\zeta}(z)
	\]
	and
	\[
	(1-\kappa_\alpha)\|z-z^*\|_{\infty,\zeta}
	\leq \Psi_{\alpha,\zeta}(z)
	\leq (1+\kappa_\alpha)\|z-z^*\|_{\infty,\zeta}.
	\]
\end{lemma}

\begin{proof}
	By \eqref{eq:fixed-point-merit} and \eqref{eq:weighted-contraction},
	\[
	\begin{aligned}
		\Psi_{\alpha,\zeta}\bigl(T_\alpha(z)\bigr)
		&= \bigl\|T_\alpha(z)-T_\alpha(T_\alpha(z))\bigr\|_{\infty,\zeta}\\
		&\leq \kappa_\alpha\|z-T_\alpha(z)\|_{\infty,\zeta}
		= \kappa_\alpha\Psi_{\alpha,\zeta}(z).
	\end{aligned}
	\]
	Since \(T_\alpha(z^*)=z^*\), the reverse triangle inequality gives
	\[
	\bigl|\Psi_{\alpha,\zeta}(z)-\|z-z^*\|_{\infty,\zeta}\bigr|
	\leq \|T_\alpha(z)-T_\alpha(z^*)\|_{\infty,\zeta}
	\leq \kappa_\alpha\|z-z^*\|_{\infty,\zeta},
	\]
	which yields the two-sided estimate.
\end{proof}

Lemma~\ref{lem:fixed-point-merit-estimates} gives the decrease in the
weighted fixed-point residual after a projected sweep. On acceptance,
\textup{(S1)} bounds the residual at the trial point by that at the
current iterate, so the same contraction bound applies to both branches
of \eqref{eq:saps-update}.

\begin{theorem}\label{thm:contraction-global-convergence}
	Suppose that \eqref{eq:weighted-contraction} holds and that
	Algorithm~\ref{alg:saps} uses
	\(\mathcal V_\alpha=\Psi_{\alpha,\zeta}\). For any initial point
	\(z^0\in\mathbb{R}_+^n\), the sequence generated by
	\eqref{eq:saps-update} satisfies
	\begin{equation}\label{eq:merit-Q-linear}
		\Psi_{\alpha,\zeta}(z^{k+1})
		\leq \kappa_\alpha\Psi_{\alpha,\zeta}(z^k),
		\qquad k\geq 0.
	\end{equation}
	Consequently, for every \(k\geq 0\),
	\[
	\Psi_{\alpha,\zeta}(z^k)
	\leq \kappa_\alpha^k\Psi_{\alpha,\zeta}(z^0),
	\qquad
	\|z^k-z^*\|_{\infty,\zeta}
	\leq \frac{\kappa_\alpha^k}{1-\kappa_\alpha}
	\Psi_{\alpha,\zeta}(z^0).
	\]
	In particular, the iterates converge \(R\)-linearly to the unique LCP
	solution \(z^*\), and \(\mathcal R(z^k)\to 0\).
\end{theorem}

\begin{proof}
	Fix \(k\geq 0\). If the accelerated candidate is accepted, then
	\eqref{eq:saps-update} gives \(z^{k+1}=T_\alpha(v^k)\).
	Since \(\mathcal V_\alpha=\Psi_{\alpha,\zeta}\), condition
	\textup{(S1)} in \eqref{eq:accelerated-acceptance} gives
	\(\Psi_{\alpha,\zeta}(v^k)\leq\Psi_{\alpha,\zeta}(z^k)\).
	It follows from Lemma~\ref{lem:fixed-point-merit-estimates} that
	\[
	\begin{aligned}
		\Psi_{\alpha,\zeta}(z^{k+1})
		&=\Psi_{\alpha,\zeta}\bigl(T_\alpha(v^k)\bigr)\\
		&\leq \kappa_\alpha\Psi_{\alpha,\zeta}(v^k)\\
		&\leq \kappa_\alpha\Psi_{\alpha,\zeta}(z^k).
	\end{aligned}
	\]
	
	If the accelerated candidate is rejected, then
	\(z^{k+1}=u^k=T_\alpha(z^k)\). Applying the same lemma at \(z^k\)
	gives
	\[
	\Psi_{\alpha,\zeta}(z^{k+1})
	=\Psi_{\alpha,\zeta}\bigl(T_\alpha(z^k)\bigr)
	\leq \kappa_\alpha\Psi_{\alpha,\zeta}(z^k).
	\]
	Thus, \eqref{eq:merit-Q-linear} holds in both cases.
	
	For \(k\geq 1\), successive application of
	\eqref{eq:merit-Q-linear} yields
	\[
	\Psi_{\alpha,\zeta}(z^k)
	\leq \kappa_\alpha\Psi_{\alpha,\zeta}(z^{k-1})
	\leq \cdots
	\leq \kappa_\alpha^k\Psi_{\alpha,\zeta}(z^0).
	\]
	The same bound holds with equality at \(k=0\).
	Using the lower estimate in
	Lemma~\ref{lem:fixed-point-merit-estimates}, we obtain
	\[
	\|z^k-z^*\|_{\infty,\zeta}
	\leq \frac{\Psi_{\alpha,\zeta}(z^k)}{1-\kappa_\alpha}
	\leq \frac{\kappa_\alpha^k}{1-\kappa_\alpha}
	\Psi_{\alpha,\zeta}(z^0).
	\]
	Since \(0<\kappa_\alpha<1\), this inequality gives \(R\)-linear
	convergence of \(z^k\) to \(z^*\). The continuity of \(\mathcal R\)
	and the identity \(\mathcal R(z^*)=0\) then imply
	\(\mathcal R(z^k)\to 0\).
\end{proof}

\begin{remark}
	Condition \textup{(S1)} alone suffices to obtain the contraction bound
	\eqref{eq:merit-Q-linear} for an accepted update. The factor
	\(\kappa_\alpha\) in that bound comes from the contraction of
	\(T_\alpha\). The residual reduction factor \(\theta\) specifies
	the decrease in the natural residual required by \textup{(S3)}.
\end{remark}

\subsection{A computable contraction criterion}

To verify \eqref{eq:weighted-contraction}, we use a non-negative
comparison matrix constructed from the splitting \(A=D-L-U\).
For \(\alpha>0\), define
\begin{equation}\label{eq:Galpha}
	G_\alpha
	:=(D-\alpha|L|)^{-1}
	\bigl(|1-\alpha|D+\alpha|U|\bigr).
\end{equation}
Since \(D-\alpha|L|\) is a lower triangular \(Z\)-matrix with
positive diagonal entries, it is a non-singular \(M\)-matrix.
Its inverse is therefore non-negative, and hence \(G_\alpha\geq 0\).

Each component of a projected sweep uses the components already updated
in that sweep. The triangular factor in \eqref{eq:Galpha} accounts for
these dependencies in the comparison estimate.

\begin{lemma}\label{lem:Talpha-comparison}
	For all \(x,y\in\mathbb{R}_+^n\), the componentwise bound
	$
	|T_\alpha(x)-T_\alpha(y)|\leq G_\alpha|x-y|
	$
	holds. If \(\rho(G_\alpha)<1\), then \(T_\alpha\) satisfies
	\eqref{eq:weighted-contraction} for some \(\zeta>0\) and
	\(0<\kappa_\alpha<1\).
\end{lemma}

\begin{proof}
	The scalar positive-part mapping satisfies
	\[
	|[a]_+-[b]_+|\leq |a-b|,
	\qquad a,b\in\mathbb{R}.
	\]
	Applying this inequality to the \(i\)th component of
	\eqref{eq:projected-splitting-map} and using \(a_{ii}>0\) gives
	\[
	\begin{aligned}
		a_{ii}\bigl|(T_\alpha(x))_i-(T_\alpha(y))_i\bigr|
		\leq{}&
		\alpha\sum_{j=1}^{i-1}|l_{ij}|
		\bigl|(T_\alpha(x))_j-(T_\alpha(y))_j\bigr|\\
		&+ |1-\alpha|a_{ii}|x_i-y_i|
		+ \alpha\sum_{j=i+1}^{n}|u_{ij}|\,|x_j-y_j|.
	\end{aligned}
	\]
	Collecting these inequalities for \(i=1,\ldots,n\) yields
	\[
	(D-\alpha|L|)|T_\alpha(x)-T_\alpha(y)|
	\leq \bigl(|1-\alpha|D+\alpha|U|\bigr)|x-y|.
	\]
	Since \((D-\alpha|L|)^{-1}\geq 0\), multiplication by this inverse
	preserves the componentwise inequality. Thus, by \eqref{eq:Galpha},
	\[
	|T_\alpha(x)-T_\alpha(y)|\leq G_\alpha|x-y|.
	\]
	
	Now suppose that \(\rho(G_\alpha)<1\). Choose
	\(\rho(G_\alpha)<\kappa_\alpha<1\) and define
	\[
	\zeta=(\kappa_\alpha I-G_\alpha)^{-1}\mathbf{1},
	\]
	where \(\mathbf{1}\) denotes the vector of ones. Since \(G_\alpha\geq0\)
	and \(\rho(G_\alpha/\kappa_\alpha)<1\), the Neumann series for the
	inverse is non-negative and has positive diagonal entries. Hence
	\(\zeta>0\), and
	\[
	G_\alpha\zeta=\kappa_\alpha\zeta-\mathbf{1}
	<\kappa_\alpha\zeta.
	\]
	By the definition of the weighted infinity norm,
	\(|x-y|\leq\|x-y\|_{\infty,\zeta}\zeta\). The non-negativity of
	\(G_\alpha\) therefore gives
	\[
	\begin{aligned}
		|T_\alpha(x)-T_\alpha(y)|
		&\leq G_\alpha|x-y|\\
		&\leq \|x-y\|_{\infty,\zeta}G_\alpha\zeta\\
		&\leq \kappa_\alpha\|x-y\|_{\infty,\zeta}\zeta.
	\end{aligned}
	\]
	Dividing the \(i^{th}\) component by \(\zeta_i\) and taking the maximum
	over \(i\) gives \eqref{eq:weighted-contraction}.
\end{proof}
	
The condition \(\rho(G_\alpha)<1\) can be expressed in terms of the
comparison matrix of \(A\) and an explicit interval for the relaxation
parameter. Let \(B=|L|+|U|\) and \(r=\rho(D^{-1}B)\).

\begin{theorem}\label{thm:Hplus-convergence}
	Let \(A=D-L-U\) have positive diagonal entries, and let \(\alpha>0\).
	Then \(\rho(G_\alpha)<1\) if and only if \(A\) is an \(H_+\)-matrix
	and
	\[
	0<\alpha<\frac{2}{1+r}.
	\]
	Under these conditions, Algorithm~\ref{alg:saps} with the weighted
	fixed-point residual as the safeguarding functional satisfies the
	convergence estimates in
	Theorem~\ref{thm:contraction-global-convergence}.
\end{theorem}

\begin{proof}
	Set
	\[
	C_\alpha=D-\alpha|L|,
	\qquad E_\alpha=|1-\alpha|D+\alpha|U|.
	\]
	Then \(G_\alpha=C_\alpha^{-1}E_\alpha\), where \(C_\alpha\) is a
	non-singular \(M\)-matrix and \(E_\alpha\geq 0\). By
	Lemma~\ref{lem:Mmatrix-properties}, if \(C_\alpha-E_\alpha\) is a
	non-singular \(M\)-matrix, then \(\rho(G_\alpha)<1\).
	
	Conversely, suppose that \(\rho(G_\alpha)<1\). Since
	\(C_\alpha-E_\alpha=C_\alpha(I-G_\alpha)\), we have
	\[
	(C_\alpha-E_\alpha)^{-1}
	=(I-G_\alpha)^{-1}C_\alpha^{-1}\geq 0.
	\]
	Here \((I-G_\alpha)^{-1}\geq 0\) follows from the Neumann series,
	and \(C_\alpha^{-1}\geq 0\) follows from the non-singular \(M\)-matrix
	property. Moreover, \(C_\alpha-E_\alpha\) is a \(Z\)-matrix, so its
	non-negative inverse implies that it is a non-singular \(M\)-matrix.
	
	Write \(\delta_\alpha=1-|1-\alpha|\). Then
	\[
	C_\alpha-E_\alpha
	=\delta_\alpha D-\alpha B
	=D\bigl(\delta_\alpha I-\alpha D^{-1}B\bigr).
	\]
	Its diagonal entries are \(\delta_\alpha a_{ii}\), so the
	non-singular \(M\)-matrix property requires \(\delta_\alpha>0\).
	For \(\delta_\alpha>0\), positive diagonal scaling and
	Lemma~\ref{lem:Mmatrix-properties} give
	\[
	C_\alpha-E_\alpha \text{ is a non-singular } M\text{-matrix}
	\quad\Longleftrightarrow\quad
	\alpha r<\delta_\alpha.
	\]
	Thus \(\rho(G_\alpha)<1\) holds precisely when
	\(\alpha r<1-|1-\alpha|\).
	
	If \(0<\alpha\leq 1\), this inequality reduces to \(r<1\).
	If \(\alpha>1\), it reduces to \(\alpha(1+r)<2\), which also
	implies \(r<1\). Since \(2/(1+r)>1\) when \(r<1\), the two cases
	give \(r<1\) and \(0<\alpha<2/(1+r)\). Finally,
	\(\langle A\rangle=D-B=D(I-D^{-1}B)\), so
	Lemma~\ref{lem:Mmatrix-properties} shows that \(r<1\) is equivalent
	to the \(H_+\)-matrix property of \(A\).
	
	The convergence estimates follow from
	Lemma~\ref{lem:Talpha-comparison} and
	Theorem~\ref{thm:contraction-global-convergence}.
\end{proof}

\begin{remark}
	For an \(H_+\)-matrix, \(0\leq r<1\), so
	$
	1<\frac{2}{1+r}\leq 2.
	$
	Thus, \(\alpha=1\) is always admissible and gives convergence of
	SA-PGS. The same result gives convergence of SA-PSOR for every
	\(0<\alpha<2/(1+r)\) with \(\alpha\neq 1\). When \(r=0\), the
	admissible interval is \(0<\alpha<2\).
\end{remark}

\begin{remark}
	By Lemma~\ref{lem:Pmatrix-properties}, every \(H_+\)-matrix is a
	\(P\)-matrix. Hence, if \(A\) is an \( H_+\)-matrix, then
	\(\operatorname{LCP}(A,q)\) has a unique solution for every
	\(q\in\mathbb{R}^n\).
	
	By Theorem~\ref{thm:Hplus-convergence}, the comparison criterion
	\(\rho(G_\alpha)<1\) already implies that\(A\) is an \( H_+\)-matrix, so the
	\(P\)-matrix assumption is redundant under this criterion. For a
	\(P\)-matrix outside \(H_+\), a direct verification of
	\eqref{eq:weighted-contraction} still yields the convergence estimates
	in Theorem~\ref{thm:contraction-global-convergence}.
\end{remark}

\begin{example}[A contractive PGS sweep outside \(H_+\)]
Consider \(\operatorname{LCP}(A,q)\) with coefficient matrix
\[
A=
\begin{pmatrix}
	1 & 0 & 2\\
	0 & 1 & 2\\
	\tfrac38 & -\tfrac38 & 1
\end{pmatrix}.
\]
	The principal minors of order one are all \(1\), those of order two
	are \(1\), \(1/4\), and \(7/4\), and \(\det A=1\). Hence \(A\)
	is a \(P\)-matrix. Since \(D=I\), we have
	\[
	B=|L|+|U|=
	\begin{pmatrix}
		0 & 0 & 2\\
		0 & 0 & 2\\
		\tfrac38 & \tfrac38 & 0
	\end{pmatrix},
	\qquad
	\det(\lambda I-B)=\lambda\left(\lambda^2-\tfrac32\right).
	\]
	Therefore, \(r=\rho(D^{-1}B)=\sqrt{3/2}>1\), so \(A\) is not an \( H_+\)-matrix.
	
	Let \(q\in\mathbb{R}^3\) be arbitrary. For \(x\in\mathbb{R}_+^3\),
	\eqref{eq:projected-splitting-map} gives
	\(T_1(x)=(t_1(x_3),t_2(x_3),t_3(x_3))^T\), where
	\[
	\begin{aligned}
		t_1(s)&=[-2s-q_1]_+,\\
		t_2(s)&=[-2s-q_2]_+,\\
		t_3(s)&=\left[-\tfrac38 t_1(s)+\tfrac38 t_2(s)-q_3\right]_+,
		\qquad s\geq 0.
	\end{aligned}
	\]
	For \(x,y\in\mathbb{R}_+^3\), interchange \(x\) and \(y\) if needed
	so that \(\delta=x_3-y_3\geq 0\). Since \(t_1\) and \(t_2\) are
	non-increasing and \(2\)-Lipschitz,
	\[
	0\leq d_i:=t_i(y_3)-t_i(x_3)\leq 2\delta,
	\qquad i=1,2.
	\]
	Both differences lie in \([0,2\delta]\), so
	\(|d_1-d_2|\leq 2\delta\). By the non-expansiveness of the scalar
	positive-part mapping,
	\[
	|t_3(x_3)-t_3(y_3)|
	\leq \tfrac38 |d_1-d_2|
	\leq \tfrac34\delta.
	\]
	Consequently, for \(\zeta=(4,4,1)^T\),
	\[
	\begin{aligned}
		\|T_1(x)-T_1(y)\|_{\infty,\zeta}
		&=\max\left\{\frac{d_1}{4},\frac{d_2}{4},
		|t_3(x_3)-t_3(y_3)|\right\}\\
		&\leq \max\left\{\tfrac12\delta,\tfrac34\delta\right\}\\
		&=\tfrac34|x_3-y_3|\\
		&\leq \tfrac34\|x-y\|_{\infty,\zeta}.
	\end{aligned}
	\]
	Thus, \eqref{eq:weighted-contraction} holds with \(\kappa_1=3/4\)
	for every \(q\in\mathbb{R}^3\). The convergence estimates in
	Theorem~\ref{thm:contraction-global-convergence} therefore apply to
	SA-PGS with the weighted fixed-point residual as the safeguarding
	functional.
\end{example}

\subsection{Convergence for symmetric positive definite matrices}
\label{subsec:SPD-convergence}

For symmetric positive definite \(A\) and \(0<\alpha<2\),
Algorithm~\ref{alg:saps} uses the quadratic functional \(\varphi\)
as the safeguarding functional. Since \(a_{ii}>0\) for every \(i\),
the diagonal matrix \(D\) defines the norm
\[
\|x\|_D=(x^TDx)^{1/2},
\qquad x\in\mathbb{R}^n.
\]
The decrease in \(\varphi\) over one projected sweep can be bounded
in terms of the change in the iterate measured in this norm.

\begin{lemma}\label{lem:quadratic-descent}
	Let \(A\) be symmetric positive definite and let \(0<\alpha<2\).
	Then, for every \(z\in\mathbb{R}_+^n\),
	\begin{equation}\label{eq:quadratic-descent}
		\varphi(T_\alpha(z))
		\leq \varphi(z)
		-\frac{2-\alpha}{2\alpha}\|T_\alpha(z)-z\|_D^2.
	\end{equation}
\end{lemma}

\begin{proof}
	Let \(y^{(i)}\) denote the vector obtained after the first \(i\)
	components have been updated in the projected sweep at \(z\).
	Then \(y^{(0)}=z\) and \(y^{(n)}=T_\alpha(z)\). At the \(i\)th
	component update, set
	\[
	g_i=(Ay^{(i-1)}+q)_i,
	\qquad d_i=y_i^{(i)}-y_i^{(i-1)}.
	\]
	The components of \(y^{(i-1)}\) with indices \(j<i\) have already
	been updated, and those with indices \(j\geq i\) retain their
	values from \(z\). Hence \eqref{eq:projected-splitting-map} gives
	\[
	y_i^{(i)}
	=\left[y_i^{(i-1)}-\frac{\alpha}{a_{ii}}g_i\right]_+.
	\]
	
	For a scalar \(b\), its projection \(p=[b]_+\) satisfies
	\((p-b)(t-p)\geq 0\) for every \(t\geq 0\).
	Apply this characterization with
	\(b=y_i^{(i-1)}-\alpha g_i/a_{ii}\), \(p=y_i^{(i)}\), and
	\(t=y_i^{(i-1)}\). Since \(t-p=-d_i\), we obtain
	\[
	-\left(d_i+\frac{\alpha}{a_{ii}}g_i\right)d_i\geq 0,
	\qquad\text{and hence}\qquad
	g_i d_i\leq -\frac{a_{ii}}{\alpha}d_i^2.
	\]
	
	Only the \(i\)th component changes at this update, so
	\(y^{(i)}=y^{(i-1)}+d_i e_i\), where \(e_i\) is the \(i\)th
	coordinate vector. Expanding the quadratic functional and using
	the symmetry of \(A\) gives
	\[
	\begin{aligned}
		\varphi(y^{(i)})-\varphi(y^{(i-1)})
		&=g_i d_i+\tfrac12 a_{ii}d_i^2\\
		&\leq -\frac{2-\alpha}{2\alpha}a_{ii}d_i^2.
	\end{aligned}
	\]
	Summing these inequalities over \(i=1,\ldots,n\) yields
	\[
	\varphi(T_\alpha(z))-\varphi(z)
	\leq -\frac{2-\alpha}{2\alpha}
	\sum_{i=1}^n a_{ii}d_i^2.
	\]
	Each component is updated exactly once during the sweep, so
	\(d_i=(T_\alpha(z))_i-z_i\). Thus
	\[\sum_{i=1}^n a_{ii}d_i^2=\|T_\alpha(z)-z\|_D^2,\] which gives
	\eqref{eq:quadratic-descent}.
\end{proof}

Lemma~\ref{lem:quadratic-descent} applies to the projected sweep
that produces either the first projected image or the accelerated
candidate. In the accepted branch, \textup{(S1)} bounds the
quadratic functional at the trial point by its value at the current
iterate.

\begin{theorem}\label{thm:SPD-convergence}
	Let \(A\) be symmetric positive definite and let \(0<\alpha<2\).
	Suppose that Algorithm~\ref{alg:saps} uses
	\(\mathcal V_\alpha=\varphi\). Let \(z^*\) be the unique solution
	of \(\operatorname{LCP}(A,q)\), and define
	\[
	\Delta(z)=\varphi(z)-\varphi(z^*).
	\]
	Set
	\[
	m=\lambda_{\min}(A),\qquad
	c_\alpha=\frac{2-\alpha}{2\alpha},\qquad
	b_\alpha=\frac{\|N_\alpha D^{-1/2}\|_2^2}{2m},
	\]
	where \(N_\alpha\) is given by \eqref{eq:sor-splitting}.
	Then, for any initial point \(z^0\in\mathbb{R}_+^n\), the sequence
	generated by \eqref{eq:saps-update} satisfies
	\[
	\Delta(z^{k+1})\leq\eta_\alpha\Delta(z^k),
	\qquad
	\eta_\alpha=\frac{b_\alpha}{b_\alpha+c_\alpha}\in[0,1),
	\qquad k\geq 0.
	\]
	Consequently, the iterates converge \(R\)-linearly to \(z^*\).
\end{theorem}

\begin{proof}
	Since \(m>0\), the quadratic functional \(\varphi\) is strictly
	convex and satisfies
	\[
	\varphi(z)\geq \tfrac{m}{2}\|z\|_2^2-\|q\|_2\|z\|_2.
	\]
	The right-hand side tends to \(+\infty\) as \(\|z\|_2\to\infty\).
	Thus the sub-level set
	\(\{z\in\mathbb{R}_+^n:\varphi(z)\leq\varphi(0)\}\)
	is nonempty and compact. By continuity, \(\varphi\) attains its
	minimum on this set and hence on \(\mathbb{R}_+^n\).
	Strict convexity ensures that the minimizer is unique. The first-order optimality conditions for this minimizer are the conditions of \(\operatorname{LCP}(A,q)\),
	so the minimizer is \(z^*\).
	
	Fix \(x\in\mathbb{R}_+^n\), and set \(y=T_\alpha(x)\) and \(d=y-x\).
	By \eqref{eq:projected-inner-lcp} and
	\(A=M_\alpha-N_\alpha\), the vector
	\[
	w=M_\alpha y+q-N_\alpha x=Ay+q+N_\alpha d
	\]
	satisfies \(w\geq 0\) and \(w^Ty=0\). Since \(z^*\geq 0\), it
	follows that \(w^T(z^*-y)\geq 0\), which gives
	\[
	(Ay+q)^T(z^*-y)\geq -(N_\alpha d)^T(z^*-y).
	\]
	Expanding \(\varphi\) about \(y\) and using \(A\succeq mI\), we
	obtain
	\[
	\begin{aligned}
		\Delta(y)
		&=-(Ay+q)^T(z^*-y)
		-\tfrac12(z^*-y)^TA(z^*-y)\\
		&\leq (N_\alpha d)^T(z^*-y)
		-\tfrac m2\|z^*-y\|_2^2\\
		&\leq \frac{\|N_\alpha d\|_2^2}{2m}
		\leq b_\alpha\|d\|_D^2.
	\end{aligned}
	\]
	The penultimate inequality follows from the Cauchy-Schwarz and
	Young inequalities. The last follows from
	\(N_\alpha d=N_\alpha D^{-1/2}D^{1/2}d\).
	On the other hand, \eqref{eq:quadratic-descent} gives
	\[
	\Delta(x)-\Delta(y)\geq c_\alpha\|d\|_D^2.
	\]
	Combining the two estimates yields
	\[
	(b_\alpha+c_\alpha)\Delta(y)\leq b_\alpha\Delta(x),
	\]
	and hence \(\Delta(T_\alpha(x))\leq\eta_\alpha\Delta(x)\).
	
	If the accelerated candidate is accepted, then
	\(z^{k+1}=T_\alpha(v^k)\). Applying the one-sweep estimate at \(v^k\)
	and using \textup{(S1)} in \eqref{eq:accelerated-acceptance} gives
	\[
	\Delta(z^{k+1})
	\leq \eta_\alpha\Delta(v^k)
	\leq \eta_\alpha\Delta(z^k).
	\]
	If the accelerated candidate is rejected, then
	\(z^{k+1}=T_\alpha(z^k)\), and the one-sweep estimate at \(z^k\)
	gives the same bound. Thus
	\(\Delta(z^k)\leq\eta_\alpha^k\Delta(z^0)\) for \(k\geq 1\).
	
	Finally, the optimality of \(z^*\) gives
	\((Az^*+q)^T(z-z^*)\geq 0\) for all \(z\in\mathbb{R}_+^n\).
	Expanding \(\varphi\) about \(z^*\) therefore gives
	\(\Delta(z)\geq \tfrac m2\|z-z^*\|_2^2\). Consequently,
	\[
	\|z^k-z^*\|_2
	\leq \left(\frac{2\Delta(z^0)}{m}\right)^{1/2}
	\eta_\alpha^{k/2},
	\qquad k\geq 1.
	\]
	This proves \(R\)-linear convergence when \(0<\eta_\alpha<1\).
	If \(\eta_\alpha=0\), then \(z^1=z^*\).
\end{proof}

\begin{remark}
	Theorem~\ref{thm:SPD-convergence} covers SA-PSOR for
	\(0<\alpha<1\) and \(1<\alpha<2\), with SA-PGS obtained at
	\(\alpha=1\). The objective-gap bound with factor \(\eta_\alpha\)
	holds at every iteration.
	
	If all candidates from iteration \(k_0\) through iteration \(k-1\)
	are accepted, repeated application of \textup{(S3)} in
	\eqref{eq:accelerated-acceptance} gives
	\[
	\mathcal R(z^k)
	\leq \theta^{k-k_0}\mathcal R(z^{k_0}).
	\]
	Thus, \(\theta\) controls the decrease of the natural residual
	over consecutive accepted updates.
\end{remark}

\subsection{Local effect of the spectral extrapolation}
\label{subsec:local-acceleration}

The global convergence results ensure that the iterates approach the
LCP solution. Under strict complementarity, the signs of the arguments
of the positive-part operator are fixed near the solution, which
determines the local form of the projected sweep.

Let \(z^*\) be the LCP solution and set \(w^*=Az^*+q\). The solution
satisfies strict complementarity if
$
z_i^*+w_i^*>0,~ i=1,\ldots,n.
$
Define the free and active index sets by
\[
\mathcal F=\{i:z_i^*>0\},
\qquad
\mathcal A=\{i:z_i^*=0\}.
\]
The complementarity conditions then give \(w_i^*=0\) for
\(i\in\mathcal F\) and \(w_i^*>0\) for \(i\in\mathcal A\).
Subscripts on vectors denote subvectors, and \(D_{\mathcal F}\),
\(L_{\mathcal F}\), and \(U_{\mathcal F}\) denote the corresponding
principal submatrices, with the original ordering retained.

\begin{lemma}\label{lem:local-affine-map}
	Suppose that \(z^*\) satisfies strict complementarity. Then there
	exists \(\delta>0\) such that, for every
	$
	z\in\mathcal N_\delta(z^*)
	:=\{x\in\mathbb{R}_+^n:\|x-z^*\|_2<\delta\},
	$
	the projected image satisfies
	\[
	(T_\alpha(z))_i>0\quad\text{for }i\in\mathcal F,
	\qquad
	(T_\alpha(z))_i=0\quad\text{for }i\in\mathcal A.
	\]
	If \(\mathcal F\ne\varnothing\), then on the face
	$
	\mathcal N_{\delta,\mathcal F}(z^*)
	:=\{z\in\mathcal N_\delta(z^*):z_{\mathcal A}=0\},
$
	the free components satisfy
	\begin{equation}\label{eq:local-affine-map}
		(T_\alpha(z)-z^*)_{\mathcal F}
		=J_{\alpha,\mathcal F}(z-z^*)_{\mathcal F},
	\end{equation}
	where
	\[
	J_{\alpha,\mathcal F}
	=(D_{\mathcal F}-\alpha L_{\mathcal F})^{-1}
	\bigl((1-\alpha)D_{\mathcal F}+\alpha U_{\mathcal F}\bigr).
	\]
\end{lemma}

\begin{proof}
	At the fixed point \(z^*\), the argument of the positive-part
	operator in the \(i^{th}\) component of
	\eqref{eq:projected-splitting-map} is
	\[
	(1-\alpha)z_i^*
	+\frac{\alpha}{a_{ii}}
	\left(
	\sum_{j=1}^{i-1}l_{ij}z_j^*
	+\sum_{j=i+1}^{n}u_{ij}z_j^*-q_i
	\right).
	\]
	Since \(w^*=Az^*+q\) and \(A=D-L-U\),
	\[
	\sum_{j=1}^{i-1}l_{ij}z_j^*
	+\sum_{j=i+1}^{n}u_{ij}z_j^*-q_i
	=a_{ii}z_i^*-w_i^*.
	\]
	Thus, the projection argument at \(z^*\) equals
	\(z_i^*-\alpha w_i^*/a_{ii}\). If \(i\in\mathcal F\), then
	\(w_i^*=0\) and this value is \(z_i^*>0\). If
	\(i\in\mathcal A\), then \(z_i^*=0\) and strict complementarity
	gives \(-\alpha w_i^*/a_{ii}<0\).
	
	For \(i=1,\ldots,n\), define
	\[
	h_i(z)=(1-\alpha)z_i
	+\frac{\alpha}{a_{ii}}
	\left(
	\sum_{j=1}^{i-1}l_{ij}(T_\alpha(z))_j
	+\sum_{j=i+1}^{n}u_{ij}z_j-q_i
	\right),
	\]
	so that \((T_\alpha(z))_i=[h_i(z)]_+\). The function \(h_1\) is
	affine and therefore continuous. If \((T_\alpha(z))_j\) is
	continuous for every \(j<i\), then \(h_i\) is continuous by its
	definition and so is \([h_i]_+\). Hence every \(h_i\) is continuous
	by induction.
	
	Since \(h_i(z^*)\ne 0\), there exists \(\delta_i>0\) such that
	\[
	\|z-z^*\|_2<\delta_i
	\quad\Longrightarrow\quad
	|h_i(z)-h_i(z^*)|<\tfrac12|h_i(z^*)|.
	\]
	Set \(\delta=\min_{1\leq i\leq n}\delta_i>0\). For every
	\(z\in\mathcal N_\delta(z^*)\), the signs of \(h_i(z)\) agree
	with those of \(h_i(z^*)\). Consequently,
	\[
	(T_\alpha(z))_{\mathcal F}>0,
	\qquad
	(T_\alpha(z))_{\mathcal A}=0.
	\]
	
	If \(\mathcal F=\varnothing\), this gives \(T_\alpha(z)=z^*=0\)
	throughout \(\mathcal N_\delta(z^*)\). Otherwise, let
	\(z\in\mathcal N_{\delta,\mathcal F}(z^*)\). The active components
	of both \(z\) and \(T_\alpha(z)\) vanish, and the positive-part
	operator acts as the identity on the free components. Restricting
	\eqref{eq:projected-splitting-map} to \(\mathcal F\) gives
	\[
	(D_{\mathcal F}-\alpha L_{\mathcal F})(T_\alpha(z))_{\mathcal F}
	=\bigl((1-\alpha)D_{\mathcal F}+\alpha U_{\mathcal F}\bigr)
	z_{\mathcal F}-\alpha q_{\mathcal F}.
	\]
	At \(z=z^*\), the fixed-point identity \(T_\alpha(z^*)=z^*\)
	gives
	\[
	(D_{\mathcal F}-\alpha L_{\mathcal F})z_{\mathcal F}^*
	=\bigl((1-\alpha)D_{\mathcal F}+\alpha U_{\mathcal F}\bigr)
	z_{\mathcal F}^*-\alpha q_{\mathcal F}.
	\]
	Subtracting the second equation from the first yields
	\[
	\begin{aligned}
		&(D_{\mathcal F}-\alpha L_{\mathcal F})
		\bigl((T_\alpha(z))_{\mathcal F}-z_{\mathcal F}^*\bigr)\\
		&\qquad=
		\bigl((1-\alpha)D_{\mathcal F}+\alpha U_{\mathcal F}\bigr)
		(z_{\mathcal F}-z_{\mathcal F}^*).
	\end{aligned}
	\]
	The matrix \(D_{\mathcal F}-\alpha L_{\mathcal F}\) is lower
	triangular with positive diagonal entries, so it is non-singular.
	Multiplying by its inverse gives \eqref{eq:local-affine-map}.
\end{proof}

Under the assumptions of
Theorem~\ref{thm:contraction-global-convergence} or
Theorem~\ref{thm:SPD-convergence}, we have \(z^k\to z^*\).
Since \(T_\alpha\) is continuous and \(T_\alpha(z^*)=z^*\),
the first projected images satisfy \(u^k=T_\alpha(z^k)\to z^*\).
By \(0\leq\gamma_k\leq\bar\gamma\),
\[
\begin{aligned}
	\|u^k+\gamma_k(u^k-z^k)-z^*\|_2
	&\leq \|u^k-z^*\|_2+\bar\gamma\|u^k-z^k\|_2\\
	&\leq (1+\bar\gamma)\|u^k-z^*\|_2
	+\bar\gamma\|z^k-z^*\|_2.
\end{aligned}
\]
The right-hand side tends to zero. By continuity of the
positive-part operator, \eqref{eq:extrapolated-point} then gives
\(v^k\to z^*\). It follows that \(\widehat u^{\,k}=T_\alpha(v^k)\to z^*\).

Let \(\delta>0\) be given by Lemma~\ref{lem:local-affine-map}.
Choose \(k_0\) such that \(z^k,u^k,v^k,\widehat u^{\,k}\) all lie
in \(\mathcal N_\delta(z^*)\) for \(k\geq k_0\). Applying the
lemma at \(z^k\) and \(v^k\) gives
\[
(u^k)_{\mathcal A}=0,
\qquad
(\widehat u^{\,k})_{\mathcal A}=0,
\qquad k\geq k_0.
\]
Since \eqref{eq:saps-update} selects one of these projected images,
\((z^{k+1})_{\mathcal A}=0\) for \(k\geq k_0\). Moreover,
\eqref{eq:extrapolated-point} gives
\[
(v^k)_{\mathcal A}
=[-\gamma_k(z^k)_{\mathcal A}]_+
=0,\qquad k\geq k_0,
\]
because \(\gamma_k\geq 0\) and \(z^k\geq 0\).

If \(\mathcal F=\varnothing\), then \(z^{k_0+1}=z^*=0\).
Otherwise, it follows that
\[
z^{k-1},\ z^k,\ u^k,\ v^k,\ \widehat u^{\,k}
\in\mathcal N_{\delta,\mathcal F}(z^*),
\qquad k\geq k_0+2.
\]
Finally, the unprojected trial vector
\(u^k+\gamma_k(u^k-z^k)\) converges to \(z^*\). Since
\(z_i^*>0\) for every \(i\in\mathcal F\), its free components
are strictly positive for all sufficiently large \(k\).
For those indices, \eqref{eq:extrapolated-point} reduces on
\(\mathcal F\) to
\[
(v^k)_{\mathcal F}
=(u^k)_{\mathcal F}
+\gamma_k\bigl((u^k)_{\mathcal F}-(z^k)_{\mathcal F}\bigr).
\]

After active-set identification, both projected sweeps act on the
free-component errors through \(J_{\alpha,\mathcal F}\). The
extrapolation between these sweeps gives a quadratic polynomial in
\(J_{\alpha,\mathcal F}\) for the accelerated candidate.

\begin{theorem}\label{thm:local-spectral-effect}
	Let \(\mathcal F\ne\varnothing\), and consider an iteration \(k\)
	such that \(z^k,v^k\in\mathcal N_{\delta,\mathcal F}(z^*)\) and
	the positive-part operator in \eqref{eq:extrapolated-point} acts as
	the identity on the free components. Set
	\(e_{\mathcal F}^k=(z^k-z^*)_{\mathcal F}\). Then
	\[
	(\widehat u^{\,k}-z^*)_{\mathcal F}
	=P_{\gamma_k}(J_{\alpha,\mathcal F})e_{\mathcal F}^k,
	\]
	where
	\begin{equation}\label{eq:local-spectral-polynomial}
		P_\gamma(t)=t\bigl((1+\gamma)t-\gamma\bigr).
	\end{equation}
\end{theorem}

\begin{proof}
	Applying the local affine relation \eqref{eq:local-affine-map} at
	\(z^k\) and using \(u^k=T_\alpha(z^k)\), we obtain
	\[
	(u^k-z^*)_{\mathcal F}
	=J_{\alpha,\mathcal F}e_{\mathcal F}^k.
	\]
	Subtracting \((z^k-z^*)_{\mathcal F}=e_{\mathcal F}^k\) from this
	identity gives
	\[
	(u^k-z^k)_{\mathcal F}
	=(J_{\alpha,\mathcal F}-I)e_{\mathcal F}^k,
	\]
	where \(I\) is the identity matrix on the free variables.
	
	Since the positive-part operator in \eqref{eq:extrapolated-point}
	leaves the free components unchanged, the trial-point error satisfies
	\[
	\begin{aligned}
		(v^k-z^*)_{\mathcal F}
		&=(u^k-z^*)_{\mathcal F}
		+\gamma_k(u^k-z^k)_{\mathcal F}\\
		&=\bigl[J_{\alpha,\mathcal F}
		+\gamma_k(J_{\alpha,\mathcal F}-I)\bigr]e_{\mathcal F}^k\\
		&=\bigl[(1+\gamma_k)J_{\alpha,\mathcal F}
		-\gamma_k I\bigr]e_{\mathcal F}^k.
	\end{aligned}
	\]
	Now \(v^k\in\mathcal N_{\delta,\mathcal F}(z^*)\), so
	\eqref{eq:local-affine-map} also applies at \(v^k\). Using
	\eqref{eq:accelerated-candidate}, we conclude that
	\[
	\begin{aligned}
		(\widehat u^{\,k}-z^*)_{\mathcal F}
		&=J_{\alpha,\mathcal F}(v^k-z^*)_{\mathcal F}\\
		&=J_{\alpha,\mathcal F}
		\bigl[(1+\gamma_k)J_{\alpha,\mathcal F}
		-\gamma_k I\bigr]e_{\mathcal F}^k\\
		&=P_{\gamma_k}(J_{\alpha,\mathcal F})e_{\mathcal F}^k,
	\end{aligned}
	\]
	where the last equality follows from
	\eqref{eq:local-spectral-polynomial}.
\end{proof}

By \eqref{eq:saps-update}, the next free-component error is
\(P_{\gamma_k}(J_{\alpha,\mathcal F})e_{\mathcal F}^k\) if the
accelerated candidate is accepted and
\(J_{\alpha,\mathcal F}e_{\mathcal F}^k\) if it is rejected.

On the identified face, the change between two consecutive first
projected images is obtained by applying \(J_{\alpha,\mathcal F}\)
to the change between the corresponding iterates. This relation
determines the spectral estimate when the secant direction is an
eigenvector.

\begin{corollary}\label{cor:local-eigenspace-cancellation}
	Under the assumptions of Theorem~\ref{thm:local-spectral-effect},
	suppose also that \(z^{k-1}\in\mathcal N_{\delta,\mathcal F}(z^*)\)
	and that \(s_{\mathcal F}^k\ne 0\) satisfies
	\[
	J_{\alpha,\mathcal F}s_{\mathcal F}^k
	=\lambda s_{\mathcal F}^k
	\]
	for a real eigenvalue \(\lambda\in(0,1)\). If
	\[
	\underline\gamma\leq\frac{\lambda}{1-\lambda}
	\leq\bar\gamma,
	\]
	then \(\mu_k=\lambda\) and \(\gamma_k=\lambda/(1-\lambda)\).
	Moreover, \(P_{\gamma_k}(J_{\alpha,\mathcal F})\xi=0\) for every
	\(\xi\) satisfying \(J_{\alpha,\mathcal F}\xi=\lambda\xi\).
\end{corollary}

\begin{proof}
	By \eqref{eq:secant-differences},
	\(s^k=z^k-z^{k-1}\) and \(p^k=u^k-u^{k-1}\). Both iterates
	and both first projected images vanish on \(\mathcal A\), so
	\(s_{\mathcal A}^k=p_{\mathcal A}^k=0\).
	Applying \eqref{eq:local-affine-map} at \(z^k\) and \(z^{k-1}\)
	and subtracting gives
	\[
	\begin{aligned}
		p_{\mathcal F}^k
		&=(u^k-z^*)_{\mathcal F}-(u^{k-1}-z^*)_{\mathcal F}\\
		&=J_{\alpha,\mathcal F}
		\bigl((z^k-z^*)_{\mathcal F}-(z^{k-1}-z^*)_{\mathcal F}\bigr)\\
		&=J_{\alpha,\mathcal F}s_{\mathcal F}^k
		=\lambda s_{\mathcal F}^k.
	\end{aligned}
	\]
	Since \(s_{\mathcal F}^k\ne 0\), the quotient in
	\eqref{eq:spectral-quotient} is well defined and satisfies
	\[
	\mu_k
	=\frac{(s_{\mathcal F}^k)^Tp_{\mathcal F}^k}
	{(s_{\mathcal F}^k)^Ts_{\mathcal F}^k}
	=\frac{\lambda(s_{\mathcal F}^k)^Ts_{\mathcal F}^k}
	{(s_{\mathcal F}^k)^Ts_{\mathcal F}^k}
	=\lambda.
	\]
	
	Since \(\lambda\in(0,1)\) and \(\lambda/(1-\lambda)\) lies within
	the prescribed bounds, \eqref{eq:tentative-gamma} and
	\eqref{eq:spectral-parameter} give
	\(\gamma_k=\lambda/(1-\lambda)\). Substituting this value into
	\eqref{eq:local-spectral-polynomial} gives
	\[
	P_{\gamma_k}(\lambda)
	=\lambda\bigl[\lambda-\gamma_k(1-\lambda)\bigr]
	=0.
	\]
	If \(J_{\alpha,\mathcal F}\xi=\lambda\xi\), then
	\(J_{\alpha,\mathcal F}^2\xi=\lambda^2\xi\). It follows that
	\[
	P_{\gamma_k}(J_{\alpha,\mathcal F})\xi
	=\bigl((1+\gamma_k)\lambda^2-\gamma_k\lambda\bigr)\xi
	=P_{\gamma_k}(\lambda)\xi
	=0.
	\]
	Thus, if \(e_{\mathcal F}^k=\xi+r\) with
	\(J_{\alpha,\mathcal F}\xi=\lambda\xi\), the free-component error
	of the accelerated candidate is \(P_{\gamma_k}(J_{\alpha,\mathcal F})r\).
	In particular, if the entire free-component error lies in this
	eigenspace, then \(\widehat u^{\,k}=z^*\).
\end{proof}

When the current free-component error lies in a single eigenspace,
the scalar factors governing the trial point and the accelerated
candidate also determine whether the safeguards are satisfied.
They allow a direct comparison with two ordinary projected sweeps.

\begin{proposition}\label{prop:local-two-sweep-comparison}
	Suppose that \(z^k\to z^*\), that \(z^*\) satisfies strict
	complementarity, and that \(\mathcal F\ne\varnothing\).
	At a sufficiently large iteration \(k\), suppose that
	\(e_{\mathcal F}^k\ne 0\) and
	\[
	J_{\alpha,\mathcal F}e_{\mathcal F}^k
	=\lambda e_{\mathcal F}^k,
	\qquad 0<\lambda<1.
	\]
	Set \(\beta_k=\lambda-\gamma_k(1-\lambda)\).
	The accelerated candidate satisfies all three safeguards in
	\eqref{eq:accelerated-acceptance} if and only if
	\[
	|\beta_k|\leq 1
	\qquad\text{and}\qquad
	\lambda|\beta_k|\leq\theta.
	\]
	The candidate is accepted and has a strictly smaller natural
	residual than \(T_\alpha^2(z^k)=T_\alpha(T_\alpha(z^k))\)
	if and only if
	\[
	|\beta_k|<\lambda
	\qquad\text{and}\qquad
	\lambda|\beta_k|\leq\theta.
	\]
	Under these conditions, the candidate also has a strictly smaller
	Euclidean error than \(T_\alpha^2(z^k)\).
\end{proposition}

\begin{proof}
	By strict complementarity and continuity, for \(x\) sufficiently
	close to \(z^*\) we have \((Ax+q)_i>0\) for \(i\in\mathcal A\)
	and \((Ax+q)_i<x_i\) for \(i\in\mathcal F\). If, in addition,
	\(x_{\mathcal A}=0\), the active entries of \(\min\{x,Ax+q\}\)
	are zero, and the free entries are those of \(Ax+q\).
	Since \((Az^*+q)_{\mathcal F}=0\), it follows from
	\eqref{eq:natural-residual} that
	\[
	\mathcal R(x)
	=\|A_{\mathcal F}(x-z^*)_{\mathcal F}\|_2,
	\]
	where \(A_{\mathcal F}\) is the principal submatrix on the free
	indices. This formula applies to \(z^k\), \(u^k\), and
	\(\widehat u^{\,k}\) for all sufficiently large \(k\).
	It also applies to \(T_\alpha(u^k)\), since \(u^k\to z^*\),
	\(T_\alpha\) is continuous, and Lemma~\ref{lem:local-affine-map}
	gives \((T_\alpha(u^k))_{\mathcal A}=0\) eventually.
	
	By \eqref{eq:local-affine-map}, the free-component error of the
	first projected image is \(\lambda e_{\mathcal F}^k\).
	The extrapolation gives the trial-point error
	\(\beta_k e_{\mathcal F}^k\), and the second sweep gives
	\[
	(\widehat u^{\,k}-z^*)_{\mathcal F}
	=\lambda\beta_k e_{\mathcal F}^k,
	\qquad
	(T_\alpha^2(z^k)-z^*)_{\mathcal F}
	=\lambda^2 e_{\mathcal F}^k.
	\]
	Write \(R_k=\mathcal R(z^k)\). The identity
	\[
	\alpha A_{\mathcal F}
	=(D_{\mathcal F}-\alpha L_{\mathcal F})
	(I-J_{\alpha,\mathcal F})
	\]
	shows that \(A_{\mathcal F}e_{\mathcal F}^k\ne 0\), since
	\(D_{\mathcal F}-\alpha L_{\mathcal F}\) is non-singular,
	\(1-\lambda>0\), and \(e_{\mathcal F}^k\ne 0\). Thus \(R_k>0\),
	and the residual formula gives
	\[
	\mathcal R(u^k)=\lambda R_k,\qquad
	\mathcal R(\widehat u^{\,k})=\lambda|\beta_k|R_k,\qquad
	\mathcal R(T_\alpha^2(z^k))=\lambda^2R_k.
	\]
	Hence \textup{(S2)} holds exactly when \(|\beta_k|\leq 1\), and
	\textup{(S3)} holds exactly when \(\lambda|\beta_k|\leq\theta\).
	
	For the weighted fixed-point safeguard, the vectors
	\(z^k-T_\alpha(z^k)\) and \(v^k-T_\alpha(v^k)\) vanish on
	\(\mathcal A\). Their free components are
	\((1-\lambda)e_{\mathcal F}^k\) and
	\(\beta_k(1-\lambda)e_{\mathcal F}^k\), respectively. Therefore,
	\[
	\Psi_{\alpha,\zeta}(v^k)
	=|\beta_k|\Psi_{\alpha,\zeta}(z^k).
	\]
	For the quadratic safeguard, the linear term in the expansion of
	\(\varphi\) about \(z^*\) vanishes for displacements on the
	identified face, since \((Az^*+q)_{\mathcal F}=0\). Hence
	\[
	\varphi(v^k)-\varphi(z^*)
	=\beta_k^2\bigl(\varphi(z^k)-\varphi(z^*)\bigr).
	\]
	Thus \textup{(S1)} holds whenever \(|\beta_k|\leq 1\) for either
	choice of safeguarding functional. Together with \textup{(S2)}
	and \textup{(S3)}, this proves the acceptance criterion.
	
	Finally, the residual factors \(\lambda|\beta_k|\) and
	\(\lambda^2\) show that strict improvement over two ordinary
	sweeps is equivalent to \(|\beta_k|<\lambda\). Since
	\(\lambda<1\), this inequality also implies \textup{(S1)} and
	\textup{(S2)}. The same factors multiply the Euclidean errors,
	because both outputs vanish on \(\mathcal A\).
\end{proof}

In particular, under the secant-direction and coefficient
conditions of Corollary~\ref{cor:local-eigenspace-cancellation},
\(\beta_k=0\) for the eigenvalue \(\lambda\) identified by the
secant direction. If the current nonzero free-component error
lies in the same eigenspace, the candidate equals \(z^*\), passes
all three safeguards, and strictly improves on two ordinary sweeps.

\begin{remark}
	When \(\gamma_k=\lambda/(1-\lambda)\), an eigenvector associated
	with another eigenvalue \(\nu\) of \(J_{\alpha,\mathcal F}\) is
	multiplied by
	\[
	P_{\gamma_k}(\nu)=\frac{\nu(\nu-\lambda)}{1-\lambda}.
	\]
	Its magnitude can exceed the corresponding two-sweep factor
	\(|\nu|^2\). The safeguards in \eqref{eq:accelerated-acceptance}
	therefore assess the trial point and the accelerated candidate
	with all error components present.
	
	For approximate alignment, let
	\(d^k=s_{\mathcal F}^k/\|s_{\mathcal F}^k\|_2\) whenever
	\(s_{\mathcal F}^k\ne 0\). After active-set identification,
	\(\mu_k=(d^k)^TJ_{\alpha,\mathcal F}d^k\), so
	\[
	|\mu_k-\lambda|
	=\bigl|(d^k)^T(J_{\alpha,\mathcal F}-\lambda I)d^k\bigr|
	\leq \|(J_{\alpha,\mathcal F}-\lambda I)d^k\|_2.
	\]
	Thus \(\mu_k\to\lambda\) as the normalized secant direction
	approaches the \(\lambda\)-eigenspace. If \(0<\lambda<1\) and
	\(\underline\gamma<\lambda/(1-\lambda)<\bar\gamma\), then for
	sufficiently accurate alignment the coefficient is
	\(\gamma_k=\mu_k/(1-\mu_k)\). Consequently,
	\[
	P_{\gamma_k}(\lambda)
	=\frac{\lambda(\lambda-\mu_k)}{1-\mu_k}
	\longrightarrow 0.
	\]
	If the current nonzero free-component error also lies in the
	\(\lambda\)-eigenspace, sufficiently accurate secant alignment
	ensures acceptance and strict improvement over two ordinary
	sweeps by Proposition~\ref{prop:local-two-sweep-comparison}.
\end{remark}

\section{Numerical experiments}
\label{sec:numerics}

We compare SA-PGS and SA-PSOR with their PGS and PSOR baselines
and with other projected and modulus-based splitting methods on
five test problems. These comprise symmetric, non-symmetric, and
\(H_+\)-matrix test problems, a porous-dam free-boundary problem,
and an American put-option pricing problem. The comparisons report
outer iteration counts, CPU times, and final natural residuals.
Additional experiments on the LCP benchmark families considered by
Alcantara and Lee~\cite{AlcantaraLee2025} and
Xiao et al.~\cite{XiaoZhangZhong2026} compare the proposed methods
with recent projection-based and safeguarded projection methods.
	
\subsection{Computational setting and compared methods}
\label{subsec:computational-setting}

All experiments were performed in MATLAB R2025b using
double-precision arithmetic on a laptop equipped with an Intel
Core i7-13700HX processor and 16~GB of RAM. The implementations
use sparse matrix storage throughout. Inverse operations in the
iteration formulas are implemented by solving the corresponding
sparse linear systems.

Table~\ref{tab:compared-methods} lists the methods used in the
numerical comparisons. For Examples~\ref{Ex1}--\ref{Ex5}, we
compare SA-PGS and SA-PSOR with PGS, PSOR, and the modulus-based
splitting methods. Comparisons with the MAP-type methods, EGA,
and PGDN are presented in
Subsection~\ref{subsec:recent-projection-comparison} for the sparse
LCP benchmark and the American put-option problem.

	\begin{table}[H]
		\centering
	\caption{Method abbreviations, full names, and references for the
		numerical comparisons.}
		\label{tab:compared-methods}
		\footnotesize
		\setlength{\tabcolsep}{6pt}
		\renewcommand{\arraystretch}{1.15}
		\begin{tabular}{@{}c p{0.6\textwidth}@{}}
			\hline
			Method & Full name and reference\\
			\hline
			
			MGS
			& Modulus-based Gauss-Seidel method \cite{Bai2010}\\
			
			MSOR
			& Modulus-based SOR method \cite{Bai2010}\\
			\hline
			
			GTMMGS
			& General two-sweep modulus-based Gauss-Seidel method
			\cite{RenWangTangWang2019}\\
			
			GTMMSOR
			& General two-sweep modulus-based SOR method
			\cite{RenWangTangWang2019}\\
			\hline
			
			DRTMGS
			& Double-relaxation two-sweep Gauss-Seidel method
			\cite{HuangCui2023}\\
			
			DRTMSOR
			& Double-relaxation two-sweep SOR method
			\cite{HuangCui2023}\\
			\hline
			
			PGS
			& Projected Gauss-Seidel method \cite{Ahn1981}\\
			
			PSOR
			& Projected successive overrelaxation method \cite{Ahn1981}\\
			\hline
			
			MAP
			& Method of alternating projections \cite{AlcantaraLee2025}\\
			
			AMAP
			& Accelerated method of alternating projections
			\cite{AlcantaraLee2025}\\
			
			MAP\(^{+}\)
			& Enhanced MAP method \cite{AlcantaraLee2025}\\
			
			AMAP\(^{+}\)
			& Enhanced AMAP method \cite{AlcantaraLee2025}\\
			
			EGA
			& Extrapolated gradient algorithm \cite{AlcantaraLee2025}\\
			\hline
			
			PGDN
			& Safeguarded projected-gradient method
			\cite{XiaoZhangZhong2026}\\
			\hline
			
			\textbf{SA-PGS}
			& Safeguarded spectrally accelerated PGS method\\
			
			\textbf{SA-PSOR}
			& Safeguarded spectrally accelerated PSOR method\\
			\hline
		\end{tabular}
	\end{table}
	
	By Proposition~\ref{prop:iteration-equivalence},
	\(\mathrm{MB\text{-}DS}_{L}\) of Fang and Zhu
	\cite{FangZhu2019} and Algorithm~2 of Fang \cite{Fang2021}, with the
	corresponding parameter choices, generate the same LCP iterates as PGS
	and PSOR, respectively. These equivalent formulations are therefore
	not treated as separate methods.

	In Examples~\ref{Ex1}--\ref{Ex5}, each LCP solve terminates when
	the natural residual in \eqref{eq:natural-residual} satisfies
	\[
	\mathcal{R}(z^k)
	=
	\bigl\|\min\{z^k,Az^k+q\}\bigr\|_2
	\leq\varepsilon,
	\qquad
	\varepsilon=10^{-7},
	\]
	or when the prescribed iteration limit is reached. The limit is
	\(5{,}000\) outer iterations in Examples~\ref{Ex1}--\ref{Ex4}.
	In Example~\ref{Ex5}, a separate LCP is solved at each of the
	\(M\) time levels, with a limit of \(1{,}200\) outer iterations
	per LCP.
	
	The initial point is \(z^0=0\) in Examples~\ref{Ex1}--\ref{Ex4}.
	In Example~\ref{Ex5}, let \(\boldsymbol u^{\,\ell}\) denote the
	transformed option value at time level \(\tau_\ell\) and
	\(\boldsymbol g^{\,\ell+1}\) the transformed payoff at the next
	time level. The LCP at \(\tau_{\ell+1}\) starts from
	\[
	\boldsymbol z^{\,\ell+1,0}
	=\bigl[\boldsymbol u^{\,\ell}
	-\boldsymbol g^{\,\ell+1}\bigr]_+,
	\qquad \ell=0,\ldots,M-1.
	\]
	This gives the zero vector for the first LCP. At subsequent levels,
	it gives a warm start based on the preceding option value and the
	current obstacle. All methods use the same initialization rule.

	The numerical tables report the number of outer iterations
	\((\mathrm{IT})\), the elapsed computing time in seconds
	\((\mathrm{CPU})\), and the natural residual at termination
	\((\mathrm{RES})\). Each timing experiment uses one unrecorded
	warm-up run followed by at least five timed runs in a rotating
	method order. We report the median of the recorded times.
	
	For the American put-option problem in Example~\ref{Ex5},
	\(\mathrm{CPU}\) is the time for the full time march. If \(k_\ell\)
	is the number of outer iterations at time level \(\tau_\ell\) and
	\(\boldsymbol z^{\,\ell,k_\ell}\) is the corresponding final
	iterate, we report
	\[
	\mathrm{IT}=\sum_{\ell=1}^{M}k_\ell,
	\qquad
	\mathrm{RES}=\max_{1\leq\ell\leq M}
	\mathcal R_\ell\bigl(\boldsymbol z^{\,\ell,k_\ell}\bigr),
	\]
	where \(\mathcal R_\ell\) is the natural residual of the LCP at
	time level \(\tau_\ell\).
	
	The separate comparison with \(\gamma_k=0\) also reports
	\(\mathrm{SWP}\), the actual number of projected sweeps. An outer
	iteration counts two sweeps when it evaluates the accelerated
	candidate, including when that candidate is rejected. If the
	stopping criterion is met at the first projected image, the final
	outer iteration counts one sweep. With \(\gamma_k=0\), the trial
	point is \(v^k=u^k\), so the second sweep, when performed, is
	\(T_\alpha(u^k)\). For Example~\ref{Ex5}, \(\mathrm{SWP}\) is summed
	over all time levels.

	When a nonzero exact solution \(z^*\) is available, we report the
	relative solution error
	\[
	\mathrm{ERR}_z
	=\frac{\|z^k-z^*\|_2}{\|z^*\|_2},
	\]
	where \(z^k\) is the computed solution at termination.
	
	For the American put-option problem in Example~\ref{Ex5}, we
	report the absolute pricing error
	\[
	\mathrm{ERR}_V
	=\bigl|V(S_0,0)-V_{\mathrm{ref}}(S_0,0)\bigr|,
	\]
	where \(V(S_0,0)\) is the computed option value and
	\(V_{\mathrm{ref}}(S_0,0)\) is the reference value at the initial
	asset price \(S_0\).

	The fixed matrix scalings and scalar parameters are chosen in accordance
	with the numerical specifications of the respective papers. For the MGS
	and MSOR methods of Bai \cite{Bai2010}, \(\gamma=2\) is used, with
	\(\Omega=D/2\) for MGS and \(\Omega=D/(2\alpha)\) for MSOR. For the
	GTMMS methods of Ren et al.\ \cite{RenWangTangWang2019}, the choices
	$
	\Omega_1=0.6I,
	~
	\Omega_2=\frac{1}{2\alpha}D
	$
	are adopted; the Gauss-Seidel variant corresponds to \(\alpha=1\).
	For the DRTMMS methods of Huang and Cui \cite{HuangCui2023}, we take
	$
	\Omega_1=I,~
	\Omega_2=D,~
	P=\vartheta I,~
	\omega_2=0,
	$
	as in their numerical experiments.
	
	For the proposed methods, the lower spectral threshold and the
	residual-reduction parameter in Algorithm~\ref{alg:saps} are fixed at
	$
	\underline{\gamma}=0.05,
	~
	\theta=0.99,
	$
	respectively. The secant quotient is evaluated only when
	$
	(s^k)^Ts^k
	>
	100\varepsilon_{\mathrm{mach}}
	\max\{1,\|z^k\|_2^2\},
	$
	where \(\varepsilon_{\mathrm{mach}}\) denotes machine precision;
	otherwise, the spectral parameter is set to zero. The quadratic
	safeguarding functional is employed for symmetric positive definite
	problems, while the projected fixed-point safeguarding functional is
	used when the corresponding contraction condition is satisfied.
	
	All problem-dependent parameters, including the SOR parameter
	\(\alpha\), the DRTMMS parameters \(\vartheta\) and \(\omega_1\), and
	the spectral upper bound \(\bar{\gamma}\), are selected as described in
	Subsection~\ref{subsec:parameter-selection} and fixed before the final
	runs. Their values are displayed in the numerical tables.

	\subsection{Test problems}
	\label{subsec:test-problems}
	
	Five problems are considered. The first two are standard symmetric and
	non-symmetric benchmark LCPs, the third arises from a porous-dam
	free-boundary discretization, the fourth is a strictly complementary
	mixed-active \(H_+\)-matrix problem, and the fifth arises from American
	put-option pricing.
	
	For every positive integer \(r\), let \(I_r\) denote the identity
	matrix of order \(r\). For Examples~\ref{Ex1}--\ref{Ex3}, the right-hand side is constructed as
	\[
	q=-Az^*,
	\qquad
	z_i^*=
	\begin{cases}
		1, & i \text{ odd},\\
		2, & i \text{ even},
	\end{cases}
	\qquad i=1,2,\ldots,n.
	\]
	Consequently, \(Az^*+q=0\), and \(z^*\) is an exact solution of each
	corresponding LCP.
	
	\begin{example}[\cite{Bai2010}]
		\label{Ex1}
		Consider \(\operatorname{LCP}(A,q)\) with \(A=\widehat A+\mu I_n\), where
		\begin{equation*}
			\widehat A=
			\begin{pmatrix}
				S & -I_m &        &        &   \\
				-I_m & S & -I_m   &        &   \\
				& -I_m & S   & \ddots &   \\
				&      & \ddots & \ddots & -I_m \\
				&      &        & -I_m & S
			\end{pmatrix},
			\qquad
			S=\operatorname{tridiag}(-1,4,-1).
		\end{equation*}
		The matrix \(A\) is symmetric positive
		definite.
	\end{example}

	\begin{example}[\cite{Bai2010}]
		\label{Ex2}
		Consider \(\operatorname{LCP}(A,q)\)  \(A=\widehat A+\mu I_n\), where
		\begin{equation*}
			\widehat A=
			\begin{pmatrix}
				S & -0.5I_m &        &        &   \\
				-1.5I_m & S & -0.5I_m   &        &   \\
				& -1.5I_m & S   & \ddots &   \\
				&      & \ddots & \ddots & -0.5I_m \\
				&      &        & -1.5I_m & S
			\end{pmatrix},
			\qquad
			S=\operatorname{tridiag}(-1.5,4,-0.5).
		\end{equation*}
		This problem has a non-symmetric \(H_+\) coefficient matrix. 
	\end{example}

\begin{figure}[t]
		\centering
		\begin{tikzpicture}[xscale=0.4,yscale=0.17,>=stealth]
			
			\draw[thick] (0,0) rectangle (16,24);
			
			\fill[blue!30,opacity=0.75]
			(0,0) -- (16,0) -- (16,2.2)
			.. controls (14.5,2.0) and (12.5,2.4) .. (11.1,3.5)
			.. controls (9.8,5.8) and (8.4,7.9) .. (6.2,9.2)
			.. controls (3.8,10.6) and (1.7,10.7) .. (0,11.5)
			-- cycle;
			
			\draw[thick,blue!75!black]
			(0,11.5)
			.. controls (1.7,10.7) and (3.8,10.6) .. (6.2,9.2)
			.. controls (8.4,7.9) and (9.8,5.8) .. (11.1,3.5)
			.. controls (12.5,2.4) and (14.5,2.0) .. (16,2.2);
			
			\draw[->,thick,blue!70!black]
			(1.0,8.0) .. controls (4.0,7.7) and (7.0,6.6) .. (10.6,4.0);
			\draw[->,thick,blue!70!black]
			(1.0,5.4) .. controls (4.0,5.3) and (7.4,4.6) .. (11.5,2.6);
			
			\node at (8,22) {\(\mathrm{porous~dam~domain}\)};
			\node[blue!75!black] at (4.2,13.1) {\(\mathrm{free~surface}\)};
			\draw[->,thick,blue!75!black] (4.4,12) -- (5.4,10.0);
			\node at (4.1,3.2) {\(\mathrm{saturated~region}\)};
			\node at (12.3,14.5) {\(\mathrm{dry~region}\)};
			
			\node[left] at (-0.8,17.5) {\(\frac{(24-b)^2}{2}\)};
			\node[right] at (16,1.4) {\(\frac{(4-b)^2}{2}\)};
			\node[below] at (8,-1.3) {\(\frac{24^2(16-a)+4^2a}{32}\)};
			\node[above] at (8,24) {\(u=0\)};
			
			\draw[->] (0,-1.4) -- (16.8,-1.4);
			\draw[->] (-0.8,0) -- (-0.8,24.8);
			\node[right] at (16.8,-3.3) {\(a\)};
			\node[above] at (-1.3,23) {\(b\)};
			
			\node[below left] at (0,0) {\((0,0)\)};
			\node[below right] at (16.4,0) {\((16,0)\)};
			\node[above left] at (0,24.9) {\((0,24)\)};
			\node[above right] at (16,24.9) {\((16,24)\)};
			
		\end{tikzpicture}
		\caption{\(\mathrm{Porous~dam~domain~for~Example~\ref{Ex3}.}\)}
		\label{fig:dam-domain}
	\end{figure}
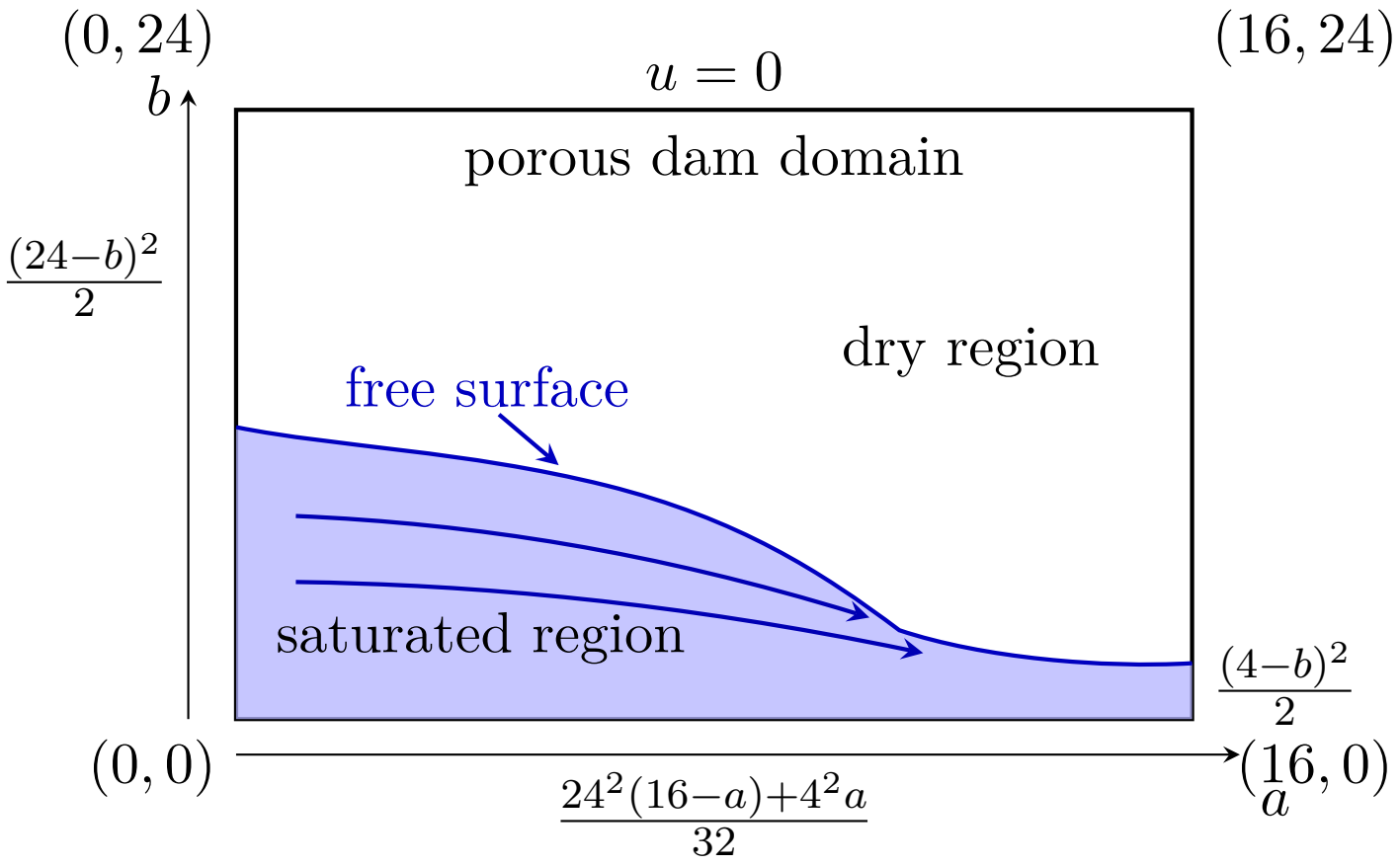

	\begin{example}[\cite{HuangCui2023,LinCryer1985}]\label{Ex3}
		Consider \(\operatorname{LCP}(A,q)\) whose coefficient matrix is obtained
		from a finite-difference discretization of a porous-dam free-boundary
		problem. for the unknown function \(u=u(a,b)\), which describes the flow of water through a porous dam. In this model, the whole rectangle represents the porous dam domain, and the free surface separates the saturated region from the dry region. The geometry of the problem is illustrated in Fig.~\ref{fig:dam-domain}. The problem is posed on the rectangle \([0,16]\times[0,24]\) and satisfies
		\begin{equation*}
			u\ge0,\qquad \nabla^2 u\le1,\qquad
			u(\nabla^2u-1)=0,
			\quad \text{where } \nabla^2u=u_{aa}+u_{bb}.
		\end{equation*}
		The boundary data are given by
		\begin{equation*}
			u=
			\begin{cases}
				(24-b)^2/2, & a=0,\quad 0<b\le24,\\
				(4-b)^2/2, & a=16,\quad 0<b\le4,\\
				\big(24^2(16-a)+4^2a\big)/32, & 0\le a\le16,\quad b=0,\\
				0, & \text{otherwise}.
			\end{cases}
		\end{equation*}
		After applying a nine-point finite-difference discretization on a uniform grid with mesh size \(h=\frac{16}{2^\tau}\), the coefficient matrix is
		\begin{equation*}
			A=
			\begin{pmatrix}
				B & C &        &        &   \\
				C & B & C      &        &   \\
				& C & B      & \ddots &   \\
				&   & \ddots & \ddots & C \\
				&   &        & C      & B
			\end{pmatrix}
			\in\mathbb{R}^{n\times n},
		\end{equation*}
		where
		\begin{equation*}
			B=\operatorname{tridiag}(-4,20,-4)\in\mathbb{R}^{n_s\times n_s},
			\qquad
			C=\operatorname{tridiag}(-1,-4,-1)\in\mathbb{R}^{n_s\times n_s}.
		\end{equation*}
		Here \(n_s=2^\tau-1\), \(n_t=3\cdot2^{\tau-1}-1\), and \(n=n_sn_t\).
	\end{example}
	
	\begin{example}
		\label{Ex4}
		Consider the \(\operatorname{LCP}(A,q)\) be given by \(A=\widehat A+\mu I_n\), where
		\begin{equation*}
			\widehat A=
			\begin{pmatrix}
				S         & -0.2I_m &           &           &          \\
				-0.8I_m   & S       & -0.2I_m   &           &          \\
				& -0.8I_m& S         & \ddots    &          \\
				&         & \ddots    & \ddots    & -0.2I_m \\
				&         &           & -0.8I_m   & S
			\end{pmatrix},
			\qquad
			S=\operatorname{tridiag}(-0.2,4,-0.8).
		\end{equation*}
		This coefficient matrix is adapted from the orientation used in
		Example~5.5 of \cite{HuangCui2023}. The solution is chosen to contain both zero and positive components. More precisely, the components of \(z^*\) and \(w^*\) are defined by
		\begin{equation*}
			z_i^*
			=
			\begin{cases}
				\displaystyle
				1+\frac14\left(\frac{i-1}{2}\bmod 4\right),
				& i \text{ odd},\\[2mm]
				0,
				& i \text{ even},
			\end{cases}
			\qquad i=1,2,\ldots,n,
		\end{equation*}
		and
		\begin{equation*}
			w_i^*
			=
			\begin{cases}
				0,
				& i \text{ odd},\\[1mm]
				\displaystyle
				1+\frac15\left(\left(\frac{i}{2}-1\right)\bmod 5\right),
				& i \text{ even},
			\end{cases}
			\qquad i=1,2,\ldots,n.
		\end{equation*}
		The vector \(q\) is then defined by
		$
		q=w^*-Az^*.
		$
		Consequently, \(z^*\geq0\), \(w^*=Az^*+q\geq0\), and
		\((z^*)^Tw^*=0\). Moreover, strict complementarity holds at every
		component. The matrix \(A\) is a non-symmetric \(H_+\)-matrix.
	\end{example}

	\begin{example}[American put-option pricing problem \cite{ShiYangHuang2016}]
		\label{Ex5}
		Let \(V(S,t)\) denote the value of an American put option with
		underlying asset price \(S>0\), strike price \(K\), and maturity
		\(T\). Its payoff is
		$
		\Phi(S)=[K-S]_+.
		$
		Under the Black-Scholes model, the option value satisfies
		\begin{equation*}
			\mathcal{L}V\leq0,\qquad
			V-\Phi\geq0,\qquad
			(\mathcal{L}V)(V-\Phi)=0,
		\end{equation*}
		with \(V(S,T)=\Phi(S)\), where
		\[
		\mathcal{L}V
		=
		\frac{\partial V}{\partial t}
		+\frac{1}{2}\sigma^2S^2
		\frac{\partial^2V}{\partial S^2}
		+(r-\delta)S\frac{\partial V}{\partial S}
		-rV.
		\]
		Here, \(r\), \(\delta\), and \(\sigma\) denote the risk-free interest
		rate, dividend yield, and volatility, respectively.
		
		Following the transformation in \cite{ShiYangHuang2016}, let
		\[
		x=\log(S/K),\qquad
		\tau=\frac{\sigma^2}{2}(T-t),\qquad
		h=\frac{2r}{\sigma^2},\qquad
		\widehat{h}=\frac{2(r-\delta)}{\sigma^2},
		\]
		and define
		$
		\beta=\frac{(\widehat{h}-1)^2}{4}+h.
		$
		The transformed option value \(u(x,\tau)\) is defined by
		\[
		V(S,t)
		=
		K\exp\left\{
		-\frac{\widehat{h}-1}{2}x-\beta\tau
		\right\}u(x,\tau).
		\]
		Under this transformation, the Black-Scholes complementarity problem
		becomes the heat-equation obstacle problem
		\begin{equation*}
			u_\tau-u_{xx}\geq0,\qquad
			u-g\geq0,\qquad
			(u_\tau-u_{xx})(u-g)=0,
		\end{equation*}
		where \(g(x,\tau)\) is the transformed payoff function
		\[
		g(x,\tau)
		=
		e^{\beta\tau}
		\left[
		e^{(\widehat{h}-1)x/2}
		-e^{(\widehat{h}+1)x/2}
		\right]_+.
		\]
		The initial and boundary conditions are
		\[
		\begin{cases}
			u(x,0)=g(x,0), & x\in[a,b],\\
			u(a,\tau)=g(a,\tau), & 0\leq\tau\leq\sigma^2T/2,\\
			u(b,\tau)=g(b,\tau), & 0\leq\tau\leq\sigma^2T/2.
		\end{cases}
		\]
		
		For the present experiments, \([a,b]\) is divided into \(N\) uniform
		subintervals and \([0,\sigma^2T/2]\) into \(M\) uniform time intervals.
		Let
		$
		\Delta x=\frac{b-a}{N},~
		\Delta\tau=\frac{\sigma^2T}{2M},~
		\lambda=\frac{\Delta\tau}{(\Delta x)^2},
		$
		and define the grid points
		$
		x_i=a+i\Delta x,~ i=0,1,\ldots,N,
		~
		\tau_\ell=\ell\Delta\tau,~
		\ell=0,1,\ldots,M.
		$
		Applying the Crank-Nicolson discretization at the interior spatial
		points \(x_i\), \(i=1,2,\ldots,N-1\), gives the matrices
		\[
		A
		=
		\operatorname{tridiag}
		\left(
		-\frac{\lambda}{2},\,1+\lambda,\,
		-\frac{\lambda}{2}
		\right),
		\qquad
		B
		=
		\operatorname{tridiag}
		\left(
		\frac{\lambda}{2},\,1-\lambda,\,
		\frac{\lambda}{2}
		\right),
		\]
		where \(A,B\in\mathbb{R}^{(N-1)\times(N-1)}\).
		
		For \(\ell=0,1,\ldots,M\), let
		$
		\boldsymbol{u}^{\,\ell}
		=
		\bigl(u_1^\ell,u_2^\ell,\ldots,u_{N-1}^\ell\bigr)^T
		$
		denote the numerical approximation to the transformed option values at
		the interior grid points \(x_1,x_2,\ldots,x_{N-1}\), and define
		$
		\boldsymbol{g}^{\,\ell}
		=
		\bigl(
		g(x_1,\tau_\ell),g(x_2,\tau_\ell),\ldots,
		g(x_{N-1},\tau_\ell)
		\bigr)^T.
		$
		Let \(\boldsymbol{b}^{\,\ell+1}\in\mathbb{R}^{N-1}\) contain the
		known boundary contributions, and set
		$
		\boldsymbol{f}^{\,\ell+1}
		=
		B\boldsymbol{u}^{\,\ell}
		+\boldsymbol{b}^{\,\ell+1}.
		$
		
		Introducing
		\[
		\boldsymbol{z}^{\,\ell+1}
		=
		\boldsymbol{u}^{\,\ell+1}
		-\boldsymbol{g}^{\,\ell+1},
		\qquad
		\boldsymbol{q}^{\,\ell+1}
		=
		A\boldsymbol{g}^{\,\ell+1}
		-\boldsymbol{f}^{\,\ell+1},
		\]
		the discrete obstacle problem at the \((\ell+1)\)st time level becomes
		\begin{equation*}
			\boldsymbol{w}^{\,\ell+1}
			=
			A\boldsymbol{z}^{\,\ell+1}
			+\boldsymbol{q}^{\,\ell+1}\geq0,\qquad
			\boldsymbol{z}^{\,\ell+1}\geq0,\qquad
			(\boldsymbol{z}^{\,\ell+1})^T
			\boldsymbol{w}^{\,\ell+1}=0,
		\end{equation*}
		for \(\ell=0,1,\ldots,M-1\). Thus, an LCP of dimension
		\(n=N-1\) is solved at every time level.
		
		The financial parameters corresponding to Case~1 of
		\cite{ShiYangHuang2016} are
		\[
		S_0=K=100,\qquad
		T=0.5,\qquad
		r=0.05,\qquad
		\delta=0,\qquad
		\sigma=0.2,
		\]
		where \(S_0\) is the asset price at which the option is valued. The
		transformed spatial interval is
		$
		[a,b]=[-1.5,1.5].
		$

		The option value is recovered at \(S=S_0\) and \(t=0\), and the
		reference value is
		$
		V_{\mathrm{ref}}(S_0,0)=4.655561.
		$
	\end{example}

\subsection{Parameter selection and sensitivity}
\label{subsec:parameter-selection}

For Examples~\ref{Ex1}, \ref{Ex2}, and \ref{Ex4}, the parameters
were selected at \(m=100\) for each value of \(\mu\) and reused at
the other tested sizes. Separate selections were made for each
value of \(\tau\) in Example~\ref{Ex3} and for each space-time
grid in Example~\ref{Ex5}. Among candidates that reached the
prescribed tolerance, we selected the one with the smallest outer
iteration count. Ties were resolved by the median computing time
from repeated runs, followed by the final natural residual. The
selected values were fixed before the final experiments and are
reported in the performance tables.

For PSOR and SA-PSOR, the search was restricted to
\(0<\alpha<2\) for symmetric positive definite problems by
Theorem~\ref{thm:SPD-convergence} and to
\(0<\alpha<2/(1+r)\) for \(H_+\)-matrix problems by
Theorem~\ref{thm:Hplus-convergence}, where
\(r=\rho(D^{-1}(|L|+|U|))\). The selected values satisfy these
bounds at all tested sizes.

In the sensitivity experiments, only \(\alpha\) was varied.
Appendix~\ref{app:parameter-selection} gives the search details,
the parameter verification in
Table~\ref{tab:projected-parameter-verification}, and the
sensitivity figures.

\subsection{Performance comparisons}
\label{subsec:performance-comparisons}

Tables~\ref{tab:ex1-comparison}--\ref{tab:ex5-comparison}
report the results for the five test problems. On each problem,
all methods use the common stopping criterion and initialization
rule described in Subsection~\ref{subsec:computational-setting}.

	\begingroup
	\footnotesize
	\setlength{\tabcolsep}{2pt}
	\renewcommand{\arraystretch}{0.78}
	\setlength{\LTleft}{0pt}
	\setlength{\LTright}{0pt}
	
	\begin{longtable}{@{}cllccccc@{}}
		
		\caption{Performance comparison of the tested methods for
			Example~\ref{Ex1}.}
		\label{tab:ex1-comparison}\\
		
		\toprule
		& \(\mathrm{Method}\)
		& & \(m=100\) & \(m=200\) & \(m=300\) & \(m=400\) & \(m=500\) \\
		\midrule
		\endfirsthead
		
		\multicolumn{8}{c}
		{\textbf{\tablename~\thetable}\ (continued)}\\
		\toprule
		& \(\mathrm{Method}\)
		& & \(m=100\) & \(m=200\) & \(m=300\) & \(m=400\) & \(m=500\) \\
		\midrule
		\endhead
		
		\midrule
		\multicolumn{8}{r}{(continued on next page)}\\
		\endfoot
		
		\bottomrule
		\endlastfoot
		
		
		\(\mu=1\)
		& \multirow{4}{*}{\(\mathrm{MGS}\)}
		& \(\mathrm{IT}\)
		& \(157\) & \(161\) & \(163\) & \(164\) & \(165\) \\*
		& & \(\mathrm{CPU}\)
		& \(0.0422\) & \(0.2128\) & \(0.4339\) & \(0.8703\) & \(1.3552\) \\*
		& & \(\mathrm{RES}\)
		& \(9.0172\mathrm{e}{-08}\) & \(9.271\mathrm{e}{-08}\)
		& \(9.415\mathrm{e}{-08}\) & \(9.8925\mathrm{e}{-08}\)
		& \(9.9872\mathrm{e}{-08}\) \\*
		& & \(\mathrm{ERR}_z\)
		& \(6.3563\mathrm{e}{-11}\) & \(3.2642\mathrm{e}{-11}\)
		& \(2.2094\mathrm{e}{-11}\) & \(1.7409\mathrm{e}{-11}\)
		& \(1.4059\mathrm{e}{-11}\) \\
		\addlinespace
		
		& \multirow{4}{*}{\makecell[l]{\(\mathrm{MSOR}\)\\
				\((\alpha=0.92)\)}}
		& \(\mathrm{IT}\)
		& \(58\) & \(59\) & \(60\) & \(61\) & \(62\) \\*
		& & \(\mathrm{CPU}\)
		& \(0.0155\) & \(0.0743\) & \(0.1642\) & \(0.3279\) & \(0.5249\) \\*
		& & \(\mathrm{RES}\)
		& \(8.2085\mathrm{e}{-08}\) & \(9.8506\mathrm{e}{-08}\)
		& \(9.556\mathrm{e}{-08}\) & \(8.4786\mathrm{e}{-08}\)
		& \(7.1524\mathrm{e}{-08}\) \\*
		& & \(\mathrm{ERR}_z\)
		& \(2.6888\mathrm{e}{-10}\) & \(1.995\mathrm{e}{-10}\)
		& \(1.4044\mathrm{e}{-10}\) & \(9.7646\mathrm{e}{-11}\)
		& \(6.7564\mathrm{e}{-11}\) \\
		\addlinespace
		
		& \multirow{4}{*}{\(\mathrm{GTMMGS}\)}
		& \(\mathrm{IT}\)
		& \(105\) & \(109\) & \(111\) & \(112\) & \(113\) \\*
		& & \(\mathrm{CPU}\)
		& \(0.0295\) & \(0.1474\) & \(0.3072\) & \(0.7085\) & \(1.178\) \\*
		& & \(\mathrm{RES}\)
		& \(8.6454\mathrm{e}{-08}\) & \(8.3944\mathrm{e}{-08}\)
		& \(8.6547\mathrm{e}{-08}\) & \(9.5666\mathrm{e}{-08}\)
		& \(9.8636\mathrm{e}{-08}\) \\*
		& & \(\mathrm{ERR}_z\)
		& \(5.446\mathrm{e}{-10}\) & \(2.6497\mathrm{e}{-10}\)
		& \(1.8224\mathrm{e}{-10}\) & \(1.5113\mathrm{e}{-10}\)
		& \(1.2468\mathrm{e}{-10}\) \\
		\addlinespace
		
		& \multirow{4}{*}{\makecell[l]{\(\mathrm{GTMMSOR}\)\\
				\((\alpha=1.23)\)}}
		& \(\mathrm{IT}\)
		& \(79\) & \(82\) & \(83\) & \(85\) & \(85\) \\*
		& & \(\mathrm{CPU}\)
		& \(0.0226\) & \(0.1122\) & \(0.237\) & \(0.5474\) & \(0.8454\) \\*
		& & \(\mathrm{RES}\)
		& \(8.8363\mathrm{e}{-08}\) & \(8.339\mathrm{e}{-08}\)
		& \(9.7423\mathrm{e}{-08}\) & \(7.6967\mathrm{e}{-08}\)
		& \(9.6647\mathrm{e}{-08}\) \\*
		& & \(\mathrm{ERR}_z\)
		& \(5.2365\mathrm{e}{-10}\) & \(2.5578\mathrm{e}{-10}\)
		& \(2.013\mathrm{e}{-10}\) & \(1.1979\mathrm{e}{-10}\)
		& \(1.2075\mathrm{e}{-10}\) \\
		\addlinespace
		
		& \multirow{4}{*}{\makecell[l]{\(\mathrm{DRTMGS}\)\\
				\((\vartheta=1.15,\omega_1=0.95)\)}}
		& \(\mathrm{IT}\)
		& \(63\) & \(66\) & \(67\) & \(68\) & \(69\) \\*
		& & \(\mathrm{CPU}\)
		& \(0.0179\) & \(0.0916\) & \(0.1866\) & \(0.4273\) & \(0.6469\) \\*
		& & \(\mathrm{RES}\)
		& \(9.9746\mathrm{e}{-08}\) & \(7.9883\mathrm{e}{-08}\)
		& \(8.8287\mathrm{e}{-08}\) & \(8.5607\mathrm{e}{-08}\)
		& \(7.7424\mathrm{e}{-08}\) \\*
		& & \(\mathrm{ERR}_z\)
		& \(6.2818\mathrm{e}{-10}\) & \(2.5213\mathrm{e}{-10}\)
		& \(1.8589\mathrm{e}{-10}\) & \(1.3523\mathrm{e}{-10}\)
		& \(9.7865\mathrm{e}{-11}\) \\
		\addlinespace
		
		& \multirow{4}{*}{\makecell[l]{\(\mathrm{DRTMSOR}\)\\
				\((\alpha=2.25,\vartheta=1.15,\omega_1=0.55)\)}}
		& \(\mathrm{IT}\)
		& \(30\) & \(31\) & \(31\) & \(31\) & \(32\) \\*
		& & \(\mathrm{CPU}\)
		& \(0.0087\) & \(0.0458\) & \(0.0903\) & \(0.2012\) & \(0.3078\) \\*
		& & \(\mathrm{RES}\)
		& \(8.1663\mathrm{e}{-08}\) & \(5.9498\mathrm{e}{-08}\)
		& \(7.5175\mathrm{e}{-08}\) & \(8.9328\mathrm{e}{-08}\)
		& \(5.0736\mathrm{e}{-08}\) \\*
		& & \(\mathrm{ERR}_z\)
		& \(1.1717\mathrm{e}{-10}\) & \(5.8661\mathrm{e}{-11}\)
		& \(5.98\mathrm{e}{-11}\) & \(6.0423\mathrm{e}{-11}\)
		& \(2.8906\mathrm{e}{-11}\) \\
		\addlinespace
		
		& \multirow{4}{*}{\(\mathrm{PGS}\)}
		& \(\mathrm{IT}\)
		& \(52\) & \(54\) & \(55\) & \(56\) & \(56\) \\*
		& & \(\mathrm{CPU}\)
		& \(0.3977\) & \(1.6399\) & \(3.6693\) & \(6.6207\) & \(10.3446\) \\*
		& & \(\mathrm{RES}\)
		& \(8.8414\mathrm{e}{-08}\) & \(8.5569\mathrm{e}{-08}\)
		& \(8.796\mathrm{e}{-08}\) & \(7.9249\mathrm{e}{-08}\)
		& \(9.9902\mathrm{e}{-08}\) \\*
		& & \(\mathrm{ERR}_z\)
		& \(5.5553\mathrm{e}{-10}\) & \(2.6979\mathrm{e}{-10}\)
		& \(1.8508\mathrm{e}{-10}\) & \(1.2513\mathrm{e}{-10}\)
		& \(1.2623\mathrm{e}{-10}\) \\
		\addlinespace
		
		& \multirow{4}{*}{\makecell[l]{\(\mathrm{PSOR}\)\\
				\((\alpha=1.26)\)}}
		& \(\mathrm{IT}\)
		& \(30\) & \(31\) & \(32\) & \(32\) & \(33\) \\*
		& & \(\mathrm{CPU}\)
		& \(0.23\) & \(0.9439\) & \(2.1282\) & \(3.7941\) & \(6.1348\) \\*
		& & \(\mathrm{RES}\)
		& \(7.3626\mathrm{e}{-08}\) & \(7.8212\mathrm{e}{-08}\)
		& \(5.916\mathrm{e}{-08}\) & \(7.991\mathrm{e}{-08}\)
		& \(4.9492\mathrm{e}{-08}\) \\*
		& & \(\mathrm{ERR}_z\)
		& \(4.3309\mathrm{e}{-10}\) & \(2.392\mathrm{e}{-10}\)
		& \(1.2196\mathrm{e}{-10}\) & \(1.2429\mathrm{e}{-10}\)
		& \(6.1756\mathrm{e}{-11}\) \\
		\addlinespace
		
		& \multirow{4}{*}{\makecell[l]{\(\mathbf{SA\mbox{-}PGS}\)\\
				\((\bar{\gamma}=0.85)\)}}
		& \(\mathrm{IT}\)
		& \(18\) & \(19\) & \(20\) & \(20\) & \(23\) \\*
		& & \(\mathrm{CPU}\)
		& \(0.2946\) & \(1.1776\) & \(2.6236\) & \(4.8491\) & \(8.4894\) \\*
		& & \(\mathrm{RES}\)
		& \(7.3944\mathrm{e}{-08}\) & \(7.2572\mathrm{e}{-08}\)
		& \(7.4907\mathrm{e}{-08}\) & \(6.7621\mathrm{e}{-08}\)
		& \(9.8996\mathrm{e}{-08}\) \\*
		& & \(\mathrm{ERR}_z\)
		& \(4.6461\mathrm{e}{-10}\) & \(2.2882\mathrm{e}{-10}\)
		& \(1.5762\mathrm{e}{-10}\) & \(1.0677\mathrm{e}{-10}\)
		& \(1.2508\mathrm{e}{-10}\) \\
		\addlinespace
		
		& \multirow{4}{*}{\makecell[l]{\(\mathbf{SA\mbox{-}PSOR}\)\\
				\((\alpha=1.2,\bar{\gamma}=1.5)\)}}
		& \(\mathrm{IT}\)
		& \(15\) & \(15\) & \(16\) & \(16\) & \(18\) \\*
		& & \(\mathrm{CPU}\)
		& \(0.2413\) & \(0.915\) & \(2.0803\) & \(3.8459\) & \(6.6567\) \\*
		& & \(\mathrm{RES}\)
		& \(5.5846\mathrm{e}{-08}\) & \(8.088\mathrm{e}{-08}\)
		& \(4.7962\mathrm{e}{-08}\) & \(5.5904\mathrm{e}{-08}\)
		& \(6.3051\mathrm{e}{-08}\) \\*
		& &\(\mathrm{ERR}_z\)
		& \(1.8089\mathrm{e}{-10}\) & \(1.3411\mathrm{e}{-10}\)
		& \(5.9098\mathrm{e}{-11}\) & \(5.1773\mathrm{e}{-11}\)
		& \(4.6735\mathrm{e}{-11}\) \\
		
		\midrule
		
		
		\(\mu=4\)
		& \multirow{4}{*}{\(\mathrm{MGS}\)}
		& \(\mathrm{IT}\)
		& \(53\) & \(54\) & \(55\) & \(56\) & \(56\) \\*
		& & \(\mathrm{CPU}\)
		& \(0.0136\) & \(0.0794\) & \(0.1534\) & \(0.2972\) & \(0.4411\) \\*
		& & \(\mathrm{RES}\)
		& \(9.6356\mathrm{e}{-08}\) & \(9.9657\mathrm{e}{-08}\)
		& \(8.7547\mathrm{e}{-08}\) & \(7.2179\mathrm{e}{-08}\)
		& \(8.0933\mathrm{e}{-08}\) \\*
		& & \(\mathrm{ERR}_z\)
		& \(5.102\mathrm{e}{-11}\) & \(2.6371\mathrm{e}{-11}\)
		& \(1.5441\mathrm{e}{-11}\) & \(9.5468\mathrm{e}{-12}\)
		& \(8.5635\mathrm{e}{-12}\) \\
		\addlinespace
		
		& \multirow{4}{*}{\makecell[l]{\(\mathrm{MSOR}\)\\
				\((\alpha=0.87)\)}}
		& \(\mathrm{IT}\)
		& \(23\) & \(24\) & \(24\) & \(24\) & \(24\) \\*
		& & \(\mathrm{CPU}\)
		& \(0.0064\) & \(0.0361\) & \(0.0668\) & \(0.1299\) & \(0.203\) \\*
		& & \(\mathrm{RES}\)
		& \(8.0493\mathrm{e}{-08}\) & \(5.3475\mathrm{e}{-08}\)
		& \(6.9299\mathrm{e}{-08}\) & \(8.4034\mathrm{e}{-08}\)
		& \(9.8173\mathrm{e}{-08}\) \\*
		& & \(\mathrm{ERR}_z\)
		& \(6.3937\mathrm{e}{-11}\) & \(2.2831\mathrm{e}{-11}\)
		& \(2.192\mathrm{e}{-11}\) & \(2.1441\mathrm{e}{-11}\)
		& \(2.1146\mathrm{e}{-11}\) \\
		\addlinespace
		
		& \multirow{4}{*}{\(\mathrm{GTMMGS}\)}
		& \(\mathrm{IT}\)
		& \(37\) & \(38\) & \(39\) & \(39\) & \(40\) \\*
		& & \(\mathrm{CPU}\)
		& \(0.0103\) & \(0.0529\) & \(0.1097\) & \(0.2503\) & \(0.3757\) \\*
		& & \(\mathrm{RES}\)
		& \(7.6393\mathrm{e}{-08}\) & \(8.6775\mathrm{e}{-08}\)
		& \(7.1873\mathrm{e}{-08}\) & \(9.6516\mathrm{e}{-08}\)
		& \(6.5954\mathrm{e}{-08}\) \\*
		& & \(\mathrm{ERR}_z\)
		& \(1.2048\mathrm{e}{-10}\) & \(6.8534\mathrm{e}{-11}\)
		& \(3.7851\mathrm{e}{-11}\) & \(3.8129\mathrm{e}{-11}\)
		& \(2.0848\mathrm{e}{-11}\) \\
		\addlinespace
		
		& \multirow{4}{*}{\makecell[l]{\(\mathrm{GTMMSOR}\)\\
				\((\alpha=1.05)\)}}
		& \(\mathrm{IT}\)
		& \(35\) & \(36\) & \(36\) & \(37\) & \(37\) \\*
		& & \(\mathrm{CPU}\)
		& \(0.0101\) & \(0.0498\) & \(0.1052\) & \(0.2417\) & \(0.3534\) \\*
		& & \(\mathrm{RES}\)
		& \(7.3159\mathrm{e}{-08}\) & \(6.948\mathrm{e}{-08}\)
		& \(9.2857\mathrm{e}{-08}\) & \(5.7984\mathrm{e}{-08}\)
		& \(6.9331\mathrm{e}{-08}\) \\*
		& & \(\mathrm{ERR}_z\)
		& \(6.8692\mathrm{e}{-11}\) & \(3.5557\mathrm{e}{-11}\)
		& \(3.4936\mathrm{e}{-11}\) & \(1.7789\mathrm{e}{-11}\)
		& \(1.7703\mathrm{e}{-11}\) \\
		\addlinespace
		
		& \multirow{4}{*}{\makecell[l]{\(\mathrm{DRTMGS}\)\\
				\((\vartheta=1.1,\omega_1=0.95)\)}}
		& \(\mathrm{IT}\)
		& \(24\) & \(25\) & \(25\) & \(25\) & \(26\) \\*
		& & \(\mathrm{CPU}\)
		& \(0.0067\) & \(0.0338\) & \(0.0684\) & \(0.1578\) & \(0.2407\) \\*
		& & \(\mathrm{RES}\)
		& \(5.8992\mathrm{e}{-08}\) & \(4.6555\mathrm{e}{-08}\)
		& \(7.0192\mathrm{e}{-08}\) & \(9.3829\mathrm{e}{-08}\)
		& \(4.5252\mathrm{e}{-08}\) \\*
		& & \(\mathrm{ERR}_z\)
		& \(8.9412\mathrm{e}{-11}\) & \(3.5841\mathrm{e}{-11}\)
		& \(3.6351\mathrm{e}{-11}\) & \(3.6606\mathrm{e}{-11}\)
		& \(1.4116\mathrm{e}{-11}\) \\
		\addlinespace
		
		& \multirow{4}{*}{\makecell[l]{\(\mathrm{DRTMSOR}\)\\
				\((\alpha=1.85,\vartheta=0.9,\omega_1=0.8)\)}}
		& \(\mathrm{IT}\)
		& \(16\) & \(16\) & \(17\) & \(17\) & \(17\) \\*
		& & \(\mathrm{CPU}\)
		& \(0.0044\) & \(0.0231\) & \(0.0485\) & \(0.1134\) & \(0.1644\) \\*
		& & \(\mathrm{RES}\)
		& \(6.2974\mathrm{e}{-08}\) & \(8.427\mathrm{e}{-08}\)
		& \(3.4516\mathrm{e}{-08}\) & \(4.1992\mathrm{e}{-08}\)
		& \(4.9368\mathrm{e}{-08}\) \\*
		& & \(\mathrm{ERR}_z\)
		& \(5.3966\mathrm{e}{-11}\) & \(3.5604\mathrm{e}{-11}\)
		& \(9.3112\mathrm{e}{-12}\) & \(8.4524\mathrm{e}{-12}\)
		& \(7.9238\mathrm{e}{-12}\) \\
		\addlinespace
		
		& \multirow{4}{*}{\(\mathrm{PGS}\)}
		& \(\mathrm{IT}\)
		& \(21\) & \(22\) & \(22\) & \(22\) & \(22\) \\*
		& & \(\mathrm{CPU}\)
		& \(0.1655\) & \(0.6584\) & \(1.4579\) & \(2.6079\) & \(4.0512\) \\*
		& & \(\mathrm{RES}\)
		& \(5.1964\mathrm{e}{-08}\) & \(3.6369\mathrm{e}{-08}\)
		& \(5.5489\mathrm{e}{-08}\) & \(7.4609\mathrm{e}{-08}\)
		& \(9.3729\mathrm{e}{-08}\) \\*
		& & \(\mathrm{ERR}_z\)
		& \(8.1876\mathrm{e}{-11}\) & \(2.8705\mathrm{e}{-11}\)
		& \(2.9214\mathrm{e}{-11}\) & \(2.9468\mathrm{e}{-11}\)
		& \(2.9621\mathrm{e}{-11}\) \\
		\addlinespace
		
		& \multirow{4}{*}{\makecell[l]{\(\mathrm{PSOR}\)\\
				\((\alpha=1.11)\)}}
		& \(\mathrm{IT}\)
		& \(16\) & \(17\) & \(17\) & \(17\) & \(17\) \\*
		& & \(\mathrm{CPU}\)
		& \(0.1217\) & \(0.5074\) & \(1.1241\) & \(2.014\) & \(3.135\) \\*
		& & \(\mathrm{RES}\)
		& \(9.8341\mathrm{e}{-08}\) & \(4.308\mathrm{e}{-08}\)
		& \(5.5545\mathrm{e}{-08}\) & \(6.7099\mathrm{e}{-08}\)
		& \(7.8147\mathrm{e}{-08}\) \\*
		& & \(\mathrm{ERR}_z\)
		& \(7.5964\mathrm{e}{-11}\) & \(1.7749\mathrm{e}{-11}\)
		& \(1.6987\mathrm{e}{-11}\) & \(1.6589\mathrm{e}{-11}\)
		& \(1.6344\mathrm{e}{-11}\) \\
		\addlinespace
		
		& \multirow{4}{*}{\makecell[l]{\(\mathbf{SA\mbox{-}PGS}\)\\
				\((\bar{\gamma}=0.6)\)}}
		& \(\mathrm{IT}\)
		& \(8\) & \(8\) & \(8\) & \(8\) & \(8\) \\*
		& & \(\mathrm{CPU}\)
		& \(0.1271\) & \(0.4851\) & \(1.073\) & \(1.9247\) & \(2.9969\) \\*
		& & \(\mathrm{RES}\)
		& \(7.383\mathrm{e}{-08}\) & \(2.3843\mathrm{e}{-08}\)
		& \(2.8998\mathrm{e}{-08}\) & \(3.3364\mathrm{e}{-08}\)
		& \(3.7221\mathrm{e}{-08}\) \\*
		& & \(\mathrm{ERR}_z\)
		& \(6.533\mathrm{e}{-11}\) & \(1.2315\mathrm{e}{-11}\)
		& \(9.9371\mathrm{e}{-12}\) & \(8.5538\mathrm{e}{-12}\)
		& \(7.6226\mathrm{e}{-12}\) \\
		\addlinespace
		
		& \multirow{4}{*}{\makecell[l]{\(\mathbf{SA\mbox{-}PSOR}\)\\
				\((\alpha=0.99,\bar{\gamma}=1.05)\)}}
		& \(\mathrm{IT}\)
		& \(8\) & \(8\) & \(8\) & \(8\) & \(8\) \\*
		& & \(\mathrm{CPU}\)
		& \(0.1214\) & \(0.4562\) & \(1.0727\) & \(1.9307\) & \(2.9916\) \\*
		& & \(\mathrm{RES}\)
		& \(6.4108\mathrm{e}{-08}\) & \(8.7975\mathrm{e}{-08}\)
		& \(2.7085\mathrm{e}{-08}\) & \(3.1025\mathrm{e}{-08}\)
		& \(3.4517\mathrm{e}{-08}\) \\*
		& &\(\mathrm{ERR}_z\)
		& \(6.91\mathrm{e}{-11}\) & \(4.7033\mathrm{e}{-11}\)
		& \(1.1081\mathrm{e}{-11}\) & \(9.5267\mathrm{e}{-12}\)
		& \(8.4832\mathrm{e}{-12}\) \\
		
	\end{longtable}
	\endgroup

	The numerical results for Example~\ref{Ex1}, reported in
	Table~\ref{tab:ex1-comparison}, show that all the tested methods attain
	the prescribed accuracy and that their iteration counts vary only mildly
	as \(m\) increases. The proposed acceleration considerably improves
	the underlying projected iterations: SA-PGS reduces the iteration count
	of PGS by approximately \(59\%\)-\(65\%\), while SA-PSOR reduces that
	of PSOR by approximately \(45\%\)-\(53\%\). The proposed methods also
	require the fewest iterations among all the tested methods. Although the
	modulus-based implementations benefit from inexpensive sparse algebraic
	updates, the CPU times of the accelerated projected methods remain
	comparable to, and in several cases improve upon, those of their classical
	counterparts. These results confirm that the spectral correction provides
	an effective acceleration of both PGS and PSOR.

	\begingroup
	\footnotesize
	\setlength{\tabcolsep}{2pt}
	\renewcommand{\arraystretch}{0.78}
	\setlength{\LTleft}{0pt}
	\setlength{\LTright}{0pt}
	
	\begin{longtable}{@{}cllccccc@{}}
		
		\caption{Performance comparison of the tested methods for
			Example~\ref{Ex2}.}
		\label{tab:ex2-comparison}\\
		
		\toprule
		& \(\mathrm{Method}\)
		& & \(m=100\) & \(m=200\) & \(m=300\) & \(m=400\) & \(m=500\) \\
		\midrule
		\endfirsthead
		
		\multicolumn{8}{c}
		{\textbf{\tablename~\thetable}\ (continued)}\\
		\toprule
		& \(\mathrm{Method}\)
		& & \(m=100\) & \(m=200\) & \(m=300\) & \(m=400\) & \(m=500\) \\
		\midrule
		\endhead
		
		\midrule
		\multicolumn{8}{r}{(continued on next page)}\\
		\endfoot
		
		\bottomrule
		\endlastfoot
		
		
		\(\mu=1\)
		& \multirow{4}{*}{\(\mathrm{MGS}\)}
		& \(\mathrm{IT}\)
		& \(51\) & \(52\) & \(52\) & \(53\) & \(53\) \\*
		& & \(\mathrm{CPU}\)
		& \(0.0139\) & \(0.0751\) & \(0.1423\) & \(0.2886\) & \(0.4225\) \\*
		& & \(\mathrm{RES}\)
		& \(7.3668\mathrm{e}{-08}\) & \(7.5286\mathrm{e}{-08}\)
		& \(9.2794\mathrm{e}{-08}\) & \(7.6215\mathrm{e}{-08}\)
		& \(8.5373\mathrm{e}{-08}\) \\*
		& & \(\mathrm{ERR}_z\)
		& \(5.2201\mathrm{e}{-11}\) & \(2.666\mathrm{e}{-11}\)
		& \(2.1905\mathrm{e}{-11}\) & \(1.349\mathrm{e}{-11}\)
		& \(1.2089\mathrm{e}{-11}\) \\
		\addlinespace
		
		& \multirow{4}{*}{\makecell[l]{\(\mathrm{MSOR}\)\\
				\((\alpha=0.96)\)}}
		& \(\mathrm{IT}\)
		& \(41\) & \(42\) & \(43\) & \(44\) & \(44\) \\*
		& & \(\mathrm{CPU}\)
		& \(0.012\) & \(0.0603\) & \(0.1183\) & \(0.2379\) & \(0.3547\) \\*
		& & \(\mathrm{RES}\)
		& \(7.1023\mathrm{e}{-08}\) & \(8.8017\mathrm{e}{-08}\)
		& \(7.9735\mathrm{e}{-08}\) & \(6.375\mathrm{e}{-08}\)
		& \(7.9693\mathrm{e}{-08}\) \\*
		& & \(\mathrm{ERR}_z\)
		& \(3.6121\mathrm{e}{-10}\) & \(2.4967\mathrm{e}{-10}\)
		& \(1.5519\mathrm{e}{-10}\) & \(9.4194\mathrm{e}{-11}\)
		& \(9.5538\mathrm{e}{-11}\) \\
		\addlinespace
		
		& \multirow{4}{*}{\(\mathrm{GTMMGS}\)}
		& \(\mathrm{IT}\)
		& \(95\) & \(98\) & \(100\) & \(102\) & \(103\) \\*
		& & \(\mathrm{CPU}\)
		& \(0.0259\) & \(0.1307\) & \(0.2777\) & \(0.666\) & \(0.9819\) \\*
		& & \(\mathrm{RES}\)
		& \(8.1234\mathrm{e}{-08}\) & \(9.7543\mathrm{e}{-08}\)
		& \(9.865\mathrm{e}{-08}\) & \(8.6578\mathrm{e}{-08}\)
		& \(8.8023\mathrm{e}{-08}\) \\*
		& &\(\mathrm{ERR}_z\)
		& \(5.0651\mathrm{e}{-10}\) & \(3.0659\mathrm{e}{-10}\)
		& \(2.0717\mathrm{e}{-10}\) & \(1.365\mathrm{e}{-10}\)
		& \(1.1109\mathrm{e}{-10}\) \\
		\addlinespace
		
		& \multirow{4}{*}{\makecell[l]{\(\mathrm{GTMMSOR}\)\\
				\((\alpha=1.28)\)}}
		& \(\mathrm{IT}\)
		& \(65\) & \(65\) & \(67\) & \(67\) & \(67\) \\*
		& & \(\mathrm{CPU}\)
		& \(0.018\) & \(0.0897\) & \(0.1902\) & \(0.4551\) & \(0.6518\) \\*
		& & \(\mathrm{RES}\)
		& \(5.9029\mathrm{e}{-08}\) & \(8.9151\mathrm{e}{-08}\)
		& \(6.5888\mathrm{e}{-08}\) & \(8.1663\mathrm{e}{-08}\)
		& \(9.7118\mathrm{e}{-08}\) \\*
		& & \(\mathrm{ERR_z}\)
		& \(1.6737\mathrm{e}{-10}\) & \(1.5234\mathrm{e}{-10}\)
		& \(9.5114\mathrm{e}{-11}\) & \(9.4745\mathrm{e}{-11}\)
		& \(9.4499\mathrm{e}{-11}\) \\
		\addlinespace
		
		& \multirow{4}{*}{\makecell[l]{\(\mathrm{DRTMGS}\)\\
				\((\vartheta=1.25,\omega_1=0.95)\)}}
		& \(\mathrm{IT}\)
		& \(50\) & \(52\) & \(52\) & \(53\) & \(53\) \\*
		& & \(\mathrm{CPU}\)
		& \(0.0136\) & \(0.07\) & \(0.1456\) & \(0.3491\) & \(0.4983\) \\*
		& & \(\mathrm{RES}\)
		& \(9.0175\mathrm{e}{-08}\) & \(6.9663\mathrm{e}{-08}\)
		& \(9.2937\mathrm{e}{-08}\) & \(7.8547\mathrm{e}{-08}\)
		& \(9.2941\mathrm{e}{-08}\) \\*
		& & \(\mathrm{ERR_z}\)
		& \(2.3774\mathrm{e}{-10}\) & \(1.1561\mathrm{e}{-10}\)
		& \(1.2098\mathrm{e}{-10}\) & \(8.0129\mathrm{e}{-11}\)
		& \(8.1178\mathrm{e}{-11}\) \\
		\addlinespace
		
		& \multirow{4}{*}{\makecell[l]{\(\mathrm{DRTMSOR}\)\\
				\((\alpha=2.25,\vartheta=0.95,\omega_1=0.7)\)}}
		& \(\mathrm{IT}\)
		& \(22\) & \(23\) & \(23\) & \(23\) & \(23\) \\*
		& & \(\mathrm{CPU}\)
		& \(0.0064\) & \(0.0331\) & \(0.0662\) & \(0.1582\) & \(0.2246\) \\*
		& & \(\mathrm{RES}\)
		& \(8.7037\mathrm{e}{-08}\) & \(4.9739\mathrm{e}{-08}\)
		& \(6.0941\mathrm{e}{-08}\) & \(7.049\mathrm{e}{-08}\)
		& \(7.8988\mathrm{e}{-08}\) \\*
		& & \(\mathrm{ERR_z}\)
		& \(4.2311\mathrm{e}{-10}\) & \(1.2094\mathrm{e}{-10}\)
		& \(9.8794\mathrm{e}{-11}\) & \(8.559\mathrm{e}{-11}\)
		& \(7.6578\mathrm{e}{-11}\) \\
		\addlinespace
		
		& \multirow{4}{*}{\(\mathrm{PGS}\)}
		& \(\mathrm{IT}\)
		& \(31\) & \(32\) & \(32\) & \(33\) & \(33\) \\*
		& & \(\mathrm{CPU}\)
		& \(0.2362\) & \(0.9556\) & \(2.1249\) & \(3.9073\) & \(6.0622\) \\*
		& & \(\mathrm{RES}\)
		& \(5.9065\mathrm{e}{-08}\) & \(6.4331\mathrm{e}{-08}\)
		& \(9.9254\mathrm{e}{-08}\) & \(6.7028\mathrm{e}{-08}\)
		& \(8.4491\mathrm{e}{-08}\) \\*
		& & \(\mathrm{ERR_z}\)
		& \(3.7079\mathrm{e}{-10}\) & \(2.0274\mathrm{e}{-10}\)
		& \(2.0878\mathrm{e}{-10}\) & \(1.0581\mathrm{e}{-10}\)
		& \(1.0674\mathrm{e}{-10}\) \\
		\addlinespace
		
		& \multirow{4}{*}{\makecell[l]{\(\mathrm{PSOR}\)\\
				\((\alpha=1.18)\)}}
		& \(\mathrm{IT}\)
		& \(14\) & \(15\) & \(15\) & \(15\) & \(15\) \\*
		& & \(\mathrm{CPU}\)
		& \(0.1071\) & \(0.4482\) & \(0.9943\) & \(1.782\) & \(2.7717\) \\*
		& & \(\mathrm{RES}\)
		& \(8.9911\mathrm{e}{-08}\) & \(3.1149\mathrm{e}{-08}\)
		& \(3.8624\mathrm{e}{-08}\) & \(4.5087\mathrm{e}{-08}\)
		& \(5.0924\mathrm{e}{-08}\) \\*
		& & \(\mathrm{ERR_z}\)
		& \(9.8387\mathrm{e}{-11}\) & \(1.8939\mathrm{e}{-11}\)
		& \(1.8207\mathrm{e}{-11}\) & \(1.7836\mathrm{e}{-11}\)
		& \(1.7612\mathrm{e}{-11}\) \\
		\addlinespace
		
		& \multirow{4}{*}{\makecell[l]{\(\mathbf{SA\mbox{-}PGS}\)\\
				\((\bar{\gamma}=1.2)\)}}
		& \(\mathrm{IT}\)
		& \(8\) & \(9\) & \(9\) & \(9\) & \(9\) \\*
		& & \(\mathrm{CPU}\)
		& \(0.127\) & \(0.5127\) & \(1.1275\) & \(2.043\) & \(3.1638\) \\*
		& & \(\mathrm{RES}\)
		& \(6.5903\mathrm{e}{-08}\) & \(4.9865\mathrm{e}{-08}\)
		& \(6.3817\mathrm{e}{-08}\) & \(7.5375\mathrm{e}{-08}\)
		& \(8.5438\mathrm{e}{-08}\) \\*
		& & \(\mathrm{ERR_z}\)
		& \(3.8127\mathrm{e}{-10}\) & \(1.4606\mathrm{e}{-10}\)
		& \(1.247\mathrm{e}{-10}\) & \(1.105\mathrm{e}{-10}\)
		& \(1.0023\mathrm{e}{-10}\) \\
		\addlinespace
		
		& \multirow{4}{*}{\makecell[l]{\(\mathbf{SA\mbox{-}PSOR}\)\\
				\((\alpha=1.09,\bar{\gamma}=0.8)\)}}
		& \(\mathrm{IT}\)
		& \(8\) & \(8\) & \(8\) & \(8\) & \(8\) \\*
		& & \(\mathrm{CPU}\)
		& \(0.1182\) & \(0.4545\) & \(0.9977\) & \(1.7963\) & \(2.7861\) \\*
		& & \(\mathrm{RES}\)
		& \(3.2801\mathrm{e}{-08}\) & \(4.1829\mathrm{e}{-08}\)
		& \(4.034\mathrm{e}{-08}\) & \(4.6909\mathrm{e}{-08}\)
		& \(5.2669\mathrm{e}{-08}\) \\*
		& & \(\mathrm{ERR_z}\)
		& \(4.795\mathrm{e}{-11}\) & \(3.7288\mathrm{e}{-11}\)
		& \(3.4179\mathrm{e}{-11}\) & \(2.9852\mathrm{e}{-11}\)
		& \(2.6839\mathrm{e}{-11}\) \\
		
		\midrule
		
		
		\(\mu=4\)
		& \multirow{4}{*}{\(\mathrm{MGS}\)}
		& \(\mathrm{IT}\)
		& \(34\) & \(35\) & \(35\) & \(36\) & \(36\) \\*
		& & \(\mathrm{CPU}\)
		& \(0.0091\) & \(0.0494\) & \(0.0972\) & \(0.1932\) & \(0.2886\) \\*
		& & \(\mathrm{RES}\)
		& \(8.9463\mathrm{e}{-08}\) & \(7.5545\mathrm{e}{-08}\)
		& \(9.2914\mathrm{e}{-08}\) & \(6.3436\mathrm{e}{-08}\)
		& \(7.1014\mathrm{e}{-08}\) \\*
		& & \(\mathrm{ERR_z}\)
		& \(4.7908\mathrm{e}{-11}\) & \(2.0212\mathrm{e}{-11}\)
		& \(1.6571\mathrm{e}{-11}\) & \(8.4806\mathrm{e}{-12}\)
		& \(7.5948\mathrm{e}{-12}\) \\
		\addlinespace
		
		& \multirow{4}{*}{\makecell[l]{\(\mathrm{MSOR}\)\\
				\((\alpha=0.88)\)}}
		& \(\mathrm{IT}\)
		& \(19\) & \(20\) & \(20\) & \(20\) & \(20\) \\*
		& & \(\mathrm{CPU}\)
		& \(0.0055\) & \(0.0281\) & \(0.0555\) & \(0.1108\) & \(0.1731\) \\*
		& & \(\mathrm{RES}\)
		& \(6.2642\mathrm{e}{-08}\) & \(3.4876\mathrm{e}{-08}\)
		& \(4.6266\mathrm{e}{-08}\) & \(5.7175\mathrm{e}{-08}\)
		& \(6.7835\mathrm{e}{-08}\) \\*
		& & \(\mathrm{ERR_z}\)
		& \(5.7602\mathrm{e}{-11}\) & \(1.7052\mathrm{e}{-11}\)
		& \(1.6706\mathrm{e}{-11}\) & \(1.6529\mathrm{e}{-11}\)
		& \(1.6421\mathrm{e}{-11}\) \\
		\addlinespace
		
		& \multirow{4}{*}{\(\mathrm{GTMMGS}\)}
		& \(\mathrm{IT}\)
		& \(35\) & \(36\) & \(36\) & \(37\) & \(37\) \\*
		& & \(\mathrm{CPU}\)
		& \(0.0105\) & \(0.0512\) & \(0.1049\) & \(0.2349\) & \(0.3739\) \\*
		& & \(\mathrm{RES}\)
		& \(5.8737\mathrm{e}{-08}\) & \(6.4787\mathrm{e}{-08}\)
		& \(9.8985\mathrm{e}{-08}\) & \(6.958\mathrm{e}{-08}\)
		& \(8.7447\mathrm{e}{-08}\) \\*
		& & \(\mathrm{ERR_z}\)
		& \(9.2343\mathrm{e}{-11}\) & \(5.1131\mathrm{e}{-11}\)
		& \(5.2112\mathrm{e}{-11}\) & \(2.7467\mathrm{e}{-11}\)
		& \(2.7624\mathrm{e}{-11}\) \\
		\addlinespace
		
		& \multirow{4}{*}{\makecell[l]{\(\mathrm{GTMMSOR}\)\\
				\((\alpha=1.05)\)}}
		& \(\mathrm{IT}\)
		& \(33\) & \(34\) & \(34\) & \(35\) & \(35\) \\*
		& & \(\mathrm{CPU}\)
		& \(0.0091\) & \(0.0478\) & \(0.0972\) & \(0.2229\) & \(0.3515\) \\*
		& & \(\mathrm{RES}\)
		& \(6.5222\mathrm{e}{-08}\) & \(6.7192\mathrm{e}{-08}\)
		& \(8.6662\mathrm{e}{-08}\) & \(4.4743\mathrm{e}{-08}\)
		& \(5.2762\mathrm{e}{-08}\) \\*
		& & \(\mathrm{ERR_z}\)
		& \(5.3692\mathrm{e}{-11}\) & \(2.8084\mathrm{e}{-11}\)
		& \(2.6869\mathrm{e}{-11}\) & \(1.2335\mathrm{e}{-11}\)
		& \(1.223\mathrm{e}{-11}\) \\
		\addlinespace
		
		& \multirow{4}{*}{\makecell[l]{\(\mathrm{DRTMGS}\)\\
				\((\vartheta=1.1,\omega_1=1)\)}}
		& \(\mathrm{IT}\)
		& \(20\) & \(21\) & \(21\) & \(22\) & \(22\) \\*
		& & \(\mathrm{CPU}\)
		& \(0.0058\) & \(0.0332\) & \(0.061\) & \(0.1389\) & \(0.217\) \\*
		& & \(\mathrm{RES}\)
		& \(8.5268\mathrm{e}{-08}\) & \(5.7424\mathrm{e}{-08}\)
		& \(8.7175\mathrm{e}{-08}\) & \(3.7848\mathrm{e}{-08}\)
		& \(4.7461\mathrm{e}{-08}\) \\*
		& & \(\mathrm{ERR_z}\)
		& \(1.3152\mathrm{e}{-10}\) & \(4.4707\mathrm{e}{-11}\)
		& \(4.5487\mathrm{e}{-11}\) & \(1.4813\mathrm{e}{-11}\)
		& \(1.4891\mathrm{e}{-11}\) \\
		\addlinespace
		
		& \multirow{4}{*}{\makecell[l]{\(\mathrm{DRTMSOR}\)\\
				\((\alpha=2,\vartheta=0.85,\omega_1=0.9)\)}}
		& \(\mathrm{IT}\)
		& \(13\) & \(14\) & \(14\) & \(14\) & \(14\) \\*
		& & \(\mathrm{CPU}\)
		& \(0.0037\) & \(0.02\) & \(0.0411\) & \(0.0926\) & \(0.1365\) \\*
		& & \(\mathrm{RES}\)
		& \(5.5005\mathrm{e}{-08}\) & \(7.076\mathrm{e}{-09}\)
		& \(9.1399\mathrm{e}{-09}\) & \(1.107\mathrm{e}{-08}\)
		& \(1.2927\mathrm{e}{-08}\) \\*
		& & \(\mathrm{ERR_z}\)
		& \(6.7726\mathrm{e}{-11}\) & \(4.7734\mathrm{e}{-12}\)
		& \(4.0623\mathrm{e}{-12}\) & \(3.654\mathrm{e}{-12}\)
		& \(3.3849\mathrm{e}{-12}\) \\
		\addlinespace
		
		& \multirow{4}{*}{\(\mathrm{PGS}\)}
		& \(\mathrm{IT}\)
		& \(14\) & \(15\) & \(15\) & \(15\) & \(15\) \\*
		& & \(\mathrm{CPU}\)
		& \(0.1076\) & \(0.4518\) & \(1.0045\) & \(1.7841\) & \(2.7662\) \\*
		& & \(\mathrm{RES}\)
		& \(9.1867\mathrm{e}{-08}\) & \(3.7972\mathrm{e}{-08}\)
		& \(5.7633\mathrm{e}{-08}\) & \(7.7294\mathrm{e}{-08}\)
		& \(9.6955\mathrm{e}{-08}\) \\*
		& & \(\mathrm{ERR_z}\)
		& \(1.4488\mathrm{e}{-10}\) & \(2.9983\mathrm{e}{-11}\)
		& \(3.0351\mathrm{e}{-11}\) & \(3.0535\mathrm{e}{-11}\)
		& \(3.0645\mathrm{e}{-11}\) \\
		\addlinespace
		
		& \multirow{4}{*}{\makecell[l]{\(\mathrm{PSOR}\)\\
				\((\alpha=1.07)\)}}
		& \(\mathrm{IT}\)
		& \(11\) & \(11\) & \(11\) & \(11\) & \(11\) \\*
		& & \(\mathrm{CPU}\)
		& \(0.0852\) & \(0.3291\) & \(0.7312\) & \(1.3011\) & \(2.0297\) \\*
		& & \(\mathrm{RES}\)
		& \(1.8564\mathrm{e}{-08}\) & \(3.1269\mathrm{e}{-08}\)
		& \(4.3555\mathrm{e}{-08}\) & \(5.5699\mathrm{e}{-08}\)
		& \(6.7778\mathrm{e}{-08}\) \\*
		& & \(\mathrm{ERR_z}\)
		& \(1.8911\mathrm{e}{-11}\) & \(1.889\mathrm{e}{-11}\)
		& \(1.8892\mathrm{e}{-11}\) & \(1.8895\mathrm{e}{-11}\)
		& \(1.8897\mathrm{e}{-11}\) \\
		\addlinespace
		
		& \multirow{4}{*}{\makecell[l]{\(\mathbf{SA\mbox{-}PGS}\)\\
				\((\bar{\gamma}=0.2)\)}}
		& \(\mathrm{IT}\)
		& \(6\) & \(6\) & \(6\) & \(6\) & \(6\) \\*
		& & \(\mathrm{CPU}\)
		& \(0.0887\) & \(0.3326\) & \(0.7368\) & \(1.312\) & \(2.0445\) \\*
		& & \(\mathrm{RES}\)
		& \(1.9446\mathrm{e}{-08}\) & \(3.904\mathrm{e}{-08}\)
		& \(5.8679\mathrm{e}{-08}\) & \(7.8328\mathrm{e}{-08}\)
		& \(9.7983\mathrm{e}{-08}\) \\*
		& & \(\mathrm{ERR_z}\)
		& \(2.8084\mathrm{e}{-11}\) & \(2.9566\mathrm{e}{-11}\)
		& \(3.0069\mathrm{e}{-11}\) & \(3.0322\mathrm{e}{-11}\)
		& \(3.0474\mathrm{e}{-11}\) \\
		\addlinespace
		
		& \multirow{4}{*}{\makecell[l]{\(\mathbf{SA\mbox{-}PSOR}\)\\
				\((\alpha=0.99,\bar{\gamma}=1)\)}}
		& \(\mathrm{IT}\)
		& \(5\) & \(6\) & \(6\) & \(6\) & \(6\) \\*
		& & \(\mathrm{CPU}\)
		& \(0.0791\) & \(0.3319\) & \(0.7335\) & \(1.3094\) & \(2.0499\) \\*
		& & \(\mathrm{RES}\)
		& \(8.4412\mathrm{e}{-08}\) & \(1.1844\mathrm{e}{-08}\)
		& \(1.4484\mathrm{e}{-08}\) & \(1.6711\mathrm{e}{-08}\)
		& \(1.8675\mathrm{e}{-08}\) \\*
		& & \(\mathrm{ERR_z}\)
		& \(6.2752\mathrm{e}{-11}\) & \(5.4688\mathrm{e}{-12}\)
		& \(4.4632\mathrm{e}{-12}\) & \(3.8645\mathrm{e}{-12}\)
		& \(3.4562\mathrm{e}{-12}\) \\
		
	\end{longtable}
	\endgroup
	
	The results for the non-symmetric problem in Example~\ref{Ex2} are
	presented in Table~\ref{tab:ex2-comparison}. The iteration counts remain
	nearly unchanged as \(m\) increases, and all the methods attain the
	prescribed accuracy. Depending on \(\mu\) and \(m\), SA-PGS reduces the
	iteration count of PGS by approximately \(57\%\)-\(74\%\), while SA-PSOR
	reduces that of PSOR by approximately \(43\%\)-\(55\%\). The proposed
	methods also require fewer iterations than the tested modulus-based
	methods. Moreover, SA-PGS improves the CPU time of PGS, while SA-PSOR and
	PSOR have comparable CPU times. These results demonstrate that the
	spectral acceleration remains effective for the non-symmetric case.

	\begingroup
	\footnotesize
	\setlength{\tabcolsep}{3pt}
	\renewcommand{\arraystretch}{0.8}
	\setlength{\LTleft}{0pt}
	\setlength{\LTright}{0pt}
	
	\begin{longtable}{@{}
			>{\centering\arraybackslash}p{0.19\textwidth}
			>{\centering\arraybackslash}p{0.10\textwidth}
			*{4}{>{\centering\arraybackslash}p{0.16\textwidth}}
			@{}}
		
		\caption{Performance comparison of the tested methods for the
			porous-dam problem in Example~\ref{Ex3}.}
		\label{tab:ex3-comparison}\\
		
		\toprule
		\(\mathrm{Method}\)
		& & \(\tau=2\) & \(\tau=3\) & \(\tau=4\) & \(\tau=5\) \\
		\midrule
		\endfirsthead
		
		\multicolumn{6}{c}
		{\textbf{\tablename~\thetable}\ (continued)}\\
		\toprule
		\(\mathrm{Method}\)
		& & \(\tau=2\) & \(\tau=3\) & \(\tau=4\) & \(\tau=5\) \\
		\midrule
		\endhead
		
		\midrule
		\multicolumn{6}{r}{(continued on next page)}\\
		\endfoot
		
		\bottomrule
		\endlastfoot
		
		\multirow{4}{*}{\(\mathrm{MGS}\)}
		& \(\mathrm{IT}\)
		& \(41\) & \(136\) & \(528\) & \(2033\) \\*
		& \(\mathrm{CPU}\)
		& \(0.0001\) & \(0.0004\) & \(0.0039\) & \(0.058\) \\*
		& \(\mathrm{RES}\)
		& \(5.9936\mathrm{e}{-08}\) & \(9.0174\mathrm{e}{-08}\)
		& \(9.8216\mathrm{e}{-08}\) & \(9.9983\mathrm{e}{-08}\) \\*
		& \(\mathrm{ERR_z}\)
		& \(3.7682\mathrm{e}{-10}\) & \(4.9173\mathrm{e}{-09}\)
		& \(1.0033\mathrm{e}{-08}\) & \(1.9843\mathrm{e}{-08}\) \\
		\addlinespace
		
		\multirow{5}{*}{\(\mathrm{MSOR}\)}
		& \(\alpha\)
		& \(0.97\) & \(1.11\) & \(1.15\) & \(1.14\) \\*
		& \(\mathrm{IT}\)
		& \(36\) & \(109\) & \(354\) & \(1343\) \\*
		& \(\mathrm{CPU}\)
		& \(0.0001\) & \(0.0003\) & \(0.0027\) & \(0.0386\) \\*
		& \(\mathrm{RES}\)
		& \(6.173\mathrm{e}{-08}\) & \(8.5492\mathrm{e}{-08}\)
		& \(9.667\mathrm{e}{-08}\) & \(9.9693\mathrm{e}{-08}\) \\*
		& \(\mathrm{ERR_z}\)
		& \(1.7812\mathrm{e}{-09}\) & \(4.3257\mathrm{e}{-09}\)
		& \(9.8503\mathrm{e}{-09}\) & \(1.9774\mathrm{e}{-08}\) \\
		\addlinespace
		
		\multirow{4}{*}{\(\mathrm{GTMMGS}\)}
		& \(\mathrm{IT}\)
		& \(76\) & \(297\) & \(1144\) & \(4395\) \\*
		& \(\mathrm{CPU}\)
		& \(0.0002\) & \(0.001\) & \(0.0089\) & \(0.1308\) \\*
		& \(\mathrm{RES}\)
		& \(7.877\mathrm{e}{-08}\) & \(9.7746\mathrm{e}{-08}\)
		& \(9.9278\mathrm{e}{-08}\) & \(9.9932\mathrm{e}{-08}\) \\*
		& \(\mathrm{ERR_z}\)
		& \(2.6294\mathrm{e}{-09}\) & \(5.3786\mathrm{e}{-09}\)
		& \(1.0166\mathrm{e}{-08}\) & \(1.9846\mathrm{e}{-08}\) \\
		\addlinespace
		
		\multirow{5}{*}{\(\mathrm{GTMMSOR}\)}
		& \(\alpha\)
		& \(1.24\) & \(1.55\) & \(1.74\) & \(1.77\) \\*
		& \(\mathrm{IT}\)
		& \(57\) & \(164\) & \(540\) & \(1990\) \\*
		& \(\mathrm{CPU}\)
		& \(0.0001\) & \(0.0006\) & \(0.0045\) & \(0.0614\) \\*
		& \(\mathrm{RES}\)
		& \(6.5093\mathrm{e}{-08}\) & \(9.5727\mathrm{e}{-08}\)
		& \(9.6062\mathrm{e}{-08}\) & \(9.9627\mathrm{e}{-08}\) \\*
		& \(\mathrm{ERR_z}\)
		& \(1.6718\mathrm{e}{-09}\) & \(4.9539\mathrm{e}{-09}\)
		& \(8.5339\mathrm{e}{-09}\) & \(1.9773\mathrm{e}{-08}\) \\
		\addlinespace
		
		\multirow{6}{*}{\(\mathrm{DRTMGS}\)}
		& \(\vartheta\)
		& \(1.25\) & \(1.4\) & \(1.45\) & \(1.45\) \\*
		& \(\omega_1\)
		& \(0.95\) & \(1\) & \(1\) & \(1\) \\*
		& \(\mathrm{IT}\)
		& \(41\) & \(141\) & \(528\) & \(1962\) \\*
		& \(\mathrm{CPU}\)
		& \(0.0001\) & \(0.0005\) & \(0.0044\) & \(0.0601\) \\*
		& \(\mathrm{RES}\)
		& \(8.2558\mathrm{e}{-08}\) & \(9.783\mathrm{e}{-08}\)
		& \(9.8198\mathrm{e}{-08}\) & \(9.9644\mathrm{e}{-08}\) \\*
		& \(\mathrm{ERR_z}\)
		& \(2.3277\mathrm{e}{-09}\) & \(5.1661\mathrm{e}{-09}\)
		& \(1.0048\mathrm{e}{-08}\) & \(1.9785\mathrm{e}{-08}\) \\
		\addlinespace
		
		\multirow{7}{*}{\(\mathrm{DRTMSOR}\)}
		& \(\alpha\)
		& \(2.25\) & \(2.2\) & \(2.2\) & \(2.25\) \\*
		& \(\vartheta\)
		& \(1.05\) & \(1.2\) & \(1.2\) & \(1.2\) \\*
		& \(\omega_1\)
		& \(0.7\) & \(0.55\) & \(0\) & \(0.05\) \\*
		& \(\mathrm{IT}\)
		& \(21\) & \(50\) & \(283\) & \(1053\) \\*
		& \(\mathrm{CPU}\)
		& \(0.0001\) & \(0.0002\) & \(0.0024\) & \(0.0318\) \\*
		& \(\mathrm{RES}\)
		& \(7.2959\mathrm{e}{-08}\) & \(9.2324\mathrm{e}{-08}\)
		& \(9.5755\mathrm{e}{-08}\) & \(9.9218\mathrm{e}{-08}\) \\*
		& \(\mathrm{ERR_z}\)
		& \(9.3277\mathrm{e}{-10}\) & \(4.9836\mathrm{e}{-09}\)
		& \(9.6175\mathrm{e}{-09}\) & \(1.9612\mathrm{e}{-08}\) \\
		\addlinespace
		
		\multirow{4}{*}{\(\mathrm{PGS}\)}
		& \(\mathrm{IT}\)
		& \(36\) & \(139\) & \(533\) & \(2047\) \\*
		& \(\mathrm{CPU}\)
		& \(0.0004\) & \(0.0079\) & \(0.134\) & \(2.1756\) \\*
		& \(\mathrm{RES}\)
		& \(6.2419\mathrm{e}{-08}\) & \(9.1135\mathrm{e}{-08}\)
		& \(9.9069\mathrm{e}{-08}\) & \(9.9952\mathrm{e}{-08}\) \\*
		& \(\mathrm{ERR_z}\)
		& \(1.8194\mathrm{e}{-09}\) & \(4.7993\mathrm{e}{-09}\)
		& \(1.0024\mathrm{e}{-08}\) & \(1.9789\mathrm{e}{-08}\) \\
		\addlinespace
		
		\multirow{5}{*}{\(\mathrm{PSOR}\)}
		& \(\alpha\)
		& \(1.23\) & \(1.5\) & \(1.7\) & \(1.84\) \\*
		& \(\mathrm{IT}\)
		& \(15\) & \(34\) & \(70\) & \(145\) \\*
		& \(\mathrm{CPU}\)
		& \(0.0002\) & \(0.0019\) & \(0.0178\) & \(0.1548\) \\*
		& \(\mathrm{RES}\)
		& \(8.4109\mathrm{e}{-08}\) & \(9.3661\mathrm{e}{-08}\)
		& \(8.791\mathrm{e}{-08}\) & \(9.3614\mathrm{e}{-08}\) \\*
		& \(\mathrm{ERR_z}\)
		& \(7.2709\mathrm{e}{-10}\) & \(3.7845\mathrm{e}{-10}\)
		& \(2.5841\mathrm{e}{-09}\) & \(3.3949\mathrm{e}{-10}\) \\
		\addlinespace
		
		\multirow{5}{*}{\(\mathbf{SA\mbox{-}PGS}\)}
		& \(\bar{\gamma}\)
		& \(1.5\) & \(6\) & \(4\) & \(4.5\) \\*
		& \(\mathrm{IT}\)
		& \(8\) & \(26\) & \(134\) & \(538\) \\*
		& \(\mathrm{CPU}\)
		& \(0.0003\) & \(0.0031\) & \(0.068\) & \(1.1495\) \\*
		& \(\mathrm{RES}\)
		& \(5.3496\mathrm{e}{-08}\) & \(9.1718\mathrm{e}{-08}\)
		& \(9.6953\mathrm{e}{-08}\) & \(9.9771\mathrm{e}{-08}\) \\*
		& \(\mathrm{ERR_z}\)
		& \(1.2177\mathrm{e}{-09}\) & \(4.8324\mathrm{e}{-09}\)
		& \(9.8102\mathrm{e}{-09}\) & \(1.9753\mathrm{e}{-08}\) \\
		\addlinespace
		
		\multirow{6}{*}{\(\mathbf{SA\mbox{-}PSOR}\)}
		& \(\alpha\)
		& \(1.2\) & \(1.49\) & \(1.7\) & \(1.84\) \\*
		& \(\bar{\gamma}\)
		& \(0.45\) & \(0.05\) & \(0.05\) & \(0.05\) \\*
		& \(\mathrm{IT}\)
		& \(8\) & \(18\) & \(37\) & \(75\) \\*
		& \(\mathrm{CPU}\)
		& \(0.0003\) & \(0.002\) & \(0.0188\) & \(0.159\) \\*
		& \(\mathrm{RES}\)
		& \(4.9976\mathrm{e}{-08}\) & \(7.9731\mathrm{e}{-08}\)
		& \(7.3842\mathrm{e}{-08}\) & \(9.6371\mathrm{e}{-08}\) \\*
		& \(\mathrm{ERR_z}\)
		& \(3.6052\mathrm{e}{-10}\) & \(7.3125\mathrm{e}{-10}\)
		& \(6.4889\mathrm{e}{-10}\) & \(1.5888\mathrm{e}{-10}\) \\
		
	\end{longtable}
	\endgroup
	
	As \(\tau\) increases, the porous-dam problem in Example~\ref{Ex3} becomes progressively more
	difficult, as reflected by the rapid growth in the iteration counts in
	Table~\ref{tab:ex3-comparison}. Nevertheless, SA-PGS reduces the iteration
	count of PGS by approximately \(74\%\)-\(81\%\), while SA-PSOR reduces
	that of PSOR by approximately \(47\%\)-\(48\%\). SA-PSOR also requires
	the fewest iterations among all the tested methods, and its advantage
	becomes more pronounced for the finer discretizations. Although the
	modulus-based methods retain smaller CPU times because of their cheaper
	algebraic updates, SA-PSOR remains comparable to PSOR in CPU time while
	requiring substantially fewer iterations. These results demonstrate the
	effectiveness of the proposed acceleration for the porous-dam
	free-boundary problem.

	\begingroup
	\footnotesize
	\setlength{\tabcolsep}{2pt}
	\renewcommand{\arraystretch}{0.78}
	\setlength{\LTleft}{0pt}
	\setlength{\LTright}{0pt}
	
	\begin{longtable}{@{}cllccccc@{}}
		
		\caption{Performance comparison of the tested methods for
			Example~\ref{Ex4}.}
		\label{tab:ex4-comparison}\\
		
		\toprule
		& \(\mathrm{Method}\)
		& & \(m=100\) & \(m=200\) & \(m=300\) & \(m=400\) & \(m=500\) \\
		\midrule
		\endfirsthead
		
		\multicolumn{8}{c}
		{\textbf{\tablename~\thetable}\ (continued)}\\
		\toprule
		& \(\mathrm{Method}\)
		& & \(m=100\) & \(m=200\) & \(m=300\) & \(m=400\) & \(m=500\) \\
		\midrule
		\endhead
		
		\midrule
		\multicolumn{8}{r}{(continued on next page)}\\
		\endfoot
		
		\bottomrule
		\endlastfoot
		
		
		\(\mu=1\)
		& \multirow{4}{*}{\(\mathrm{MGS}\)}
		& \(\mathrm{IT}\)
		& \(26\) & \(22\) & \(27\) & \(22\) & \(28\) \\*
		& & \(\mathrm{CPU}\)
		& \(0.007\) & \(0.0336\) & \(0.0778\) & \(0.1252\) & \(0.2258\) \\*
		& & \(\mathrm{RES}\)
		& \(4.9649\mathrm{e}{-08}\) & \(6.2486\mathrm{e}{-08}\)
		& \(6.5681\mathrm{e}{-08}\) & \(8.8211\mathrm{e}{-08}\)
		& \(4.7964\mathrm{e}{-08}\) \\*
		& & \(\mathrm{ERR_z}\)
		& \(8.3436\mathrm{e}{-11}\) & \(5.3605\mathrm{e}{-11}\)
		& \(3.6783\mathrm{e}{-11}\) & \(3.7836\mathrm{e}{-11}\)
		& \(1.6115\mathrm{e}{-11}\) \\
		\addlinespace
		
		& \multirow{4}{*}{\makecell[l]{\(\mathrm{MSOR}\)\\
				\((\alpha=0.85)\)}}
		& \(\mathrm{IT}\)
		& \(14\) & \(13\) & \(15\) & \(13\) & \(16\) \\*
		& & \(\mathrm{CPU}\)
		& \(0.0037\) & \(0.0205\) & \(0.0413\) & \(0.0785\) & \(0.1336\) \\*
		& & \(\mathrm{RES}\)
		& \(7.8628\mathrm{e}{-08}\) & \(3.8258\mathrm{e}{-08}\)
		& \(7.8711\mathrm{e}{-08}\) & \(5.5273\mathrm{e}{-08}\)
		& \(3.9993\mathrm{e}{-08}\) \\*
		& & \(\mathrm{ERR_z}\)
		& \(1.3233\mathrm{e}{-10}\) & \(3.4967\mathrm{e}{-11}\)
		& \(4.4098\mathrm{e}{-11}\) & \(2.5719\mathrm{e}{-11}\)
		& \(1.3441\mathrm{e}{-11}\) \\
		\addlinespace
		
		& \multirow{4}{*}{\(\mathrm{GTMMGS}\)}
		& \(\mathrm{IT}\)
		& \(24\) & \(22\) & \(26\) & \(23\) & \(26\) \\*
		& & \(\mathrm{CPU}\)
		& \(0.0073\) & \(0.0333\) & \(0.0736\) & \(0.156\) & \(0.2641\) \\*
		& & \(\mathrm{RES}\)
		& \(6.2806\mathrm{e}{-08}\) & \(6.6397\mathrm{e}{-08}\)
		& \(3.2443\mathrm{e}{-08}\) & \(2.6588\mathrm{e}{-08}\)
		& \(5.4274\mathrm{e}{-08}\) \\*
		& & \(\mathrm{ERR_z}\)
		& \(1.0562\mathrm{e}{-10}\) & \(8.1798\mathrm{e}{-11}\)
		& \(1.8195\mathrm{e}{-11}\) & \(1.6259\mathrm{e}{-11}\)
		& \(1.8261\mathrm{e}{-11}\) \\
		\addlinespace
		
		& \multirow{4}{*}{\makecell[l]{\(\mathrm{GTMMSOR}\)\\
				\((\alpha=0.89)\)}}
		& \(\mathrm{IT}\)
		& \(20\) & \(20\) & \(21\) & \(21\) & \(21\) \\*
		& & \(\mathrm{CPU}\)
		& \(0.0058\) & \(0.0298\) & \(0.0624\) & \(0.1428\) & \(0.2145\) \\*
		& & \(\mathrm{RES}\)
		& \(4.512\mathrm{e}{-08}\) & \(6.9526\mathrm{e}{-08}\)
		& \(4.5076\mathrm{e}{-08}\) & \(4.4206\mathrm{e}{-08}\)
		& \(7.4463\mathrm{e}{-08}\) \\*
		& & \(\mathrm{ERR_z}\)
		& \(1.0022\mathrm{e}{-10}\) & \(8.5803\mathrm{e}{-11}\)
		& \(3.2183\mathrm{e}{-11}\) & \(2.7675\mathrm{e}{-11}\)
		& \(3.184\mathrm{e}{-11}\) \\
		\addlinespace
		
		& \multirow{4}{*}{\makecell[l]{\(\mathrm{DRTMGS}\)\\
				\((\vartheta=1.05,\omega_1=1)\)}}
		& \(\mathrm{IT}\)
		& \(11\) & \(10\) & \(12\) & \(11\) & \(12\) \\*
		& & \(\mathrm{CPU}\)
		& \(0.0035\) & \(0.0152\) & \(0.0345\) & \(0.0726\) & \(0.1172\) \\*
		& & \(\mathrm{RES}\)
		& \(9.1591\mathrm{e}{-08}\) & \(6.8182\mathrm{e}{-08}\)
		& \(3.9496\mathrm{e}{-08}\) & \(1.6013\mathrm{e}{-08}\)
		& \(6.5062\mathrm{e}{-08}\) \\*
		& & \(\mathrm{ERR_z}\)
		& \(1.5407\mathrm{e}{-10}\) & \(7.9882\mathrm{e}{-11}\)
		& \(2.2132\mathrm{e}{-11}\) & \(9.5994\mathrm{e}{-12}\)
		& \(2.1874\mathrm{e}{-11}\) \\
		\addlinespace
		
		& \multirow{4}{*}{\makecell[l]{\(\mathrm{DRTMSOR}\)\\
				\((\alpha=1.75,\vartheta=0.8,\omega_1=1)\)}}
		& \(\mathrm{IT}\)
		& \(10\) & \(10\) & \(10\) & \(10\) & \(10\) \\*
		& & \(\mathrm{CPU}\)
		& \(0.0031\) & \(0.0151\) & \(0.0302\) & \(0.0654\) & \(0.1005\) \\*
		& & \(\mathrm{RES}\)
		& \(1.1897\mathrm{e}{-08}\) & \(2.1767\mathrm{e}{-08}\)
		& \(3.3581\mathrm{e}{-08}\) & \(4.2975\mathrm{e}{-08}\)
		& \(5.5201\mathrm{e}{-08}\) \\*
		& & \(\mathrm{ERR_z}\)
		& \(2.825\mathrm{e}{-11}\) & \(2.7081\mathrm{e}{-11}\)
		& \(2.7284\mathrm{e}{-11}\) & \(2.6898\mathrm{e}{-11}\)
		& \(2.7073\mathrm{e}{-11}\) \\
		\addlinespace
		
		& \multirow{4}{*}{\(\mathrm{PGS}\)}
		& \(\mathrm{IT}\)
		& \(8\) & \(8\) & \(8\) & \(8\) & \(8\) \\*
		& & \(\mathrm{CPU}\)
		& \(0.0605\) & \(0.2458\) & \(0.5365\) & \(0.9467\) & \(1.4787\) \\*
		& & \(\mathrm{RES}\)
		& \(9.9388\mathrm{e}{-09}\) & \(2.0595\mathrm{e}{-08}\)
		& \(3.0598\mathrm{e}{-08}\) & \(4.1582\mathrm{e}{-08}\)
		& \(5.1252\mathrm{e}{-08}\) \\*
		& & \(\mathrm{ERR_z}\)
		& \(2.5005\mathrm{e}{-11}\) & \(2.5929\mathrm{e}{-11}\)
		& \(2.5685\mathrm{e}{-11}\) & \(2.6185\mathrm{e}{-11}\)
		& \(2.5819\mathrm{e}{-11}\) \\
		\addlinespace
		
		& \multirow{4}{*}{\makecell[l]{\(\mathrm{PSOR}\)\\
				\((\alpha=1.01)\)}}
		& \(\mathrm{IT}\)
		& \(7\) & \(7\) & \(8\) & \(8\) & \(8\) \\*
		& & \(\mathrm{CPU}\)
		& \(0.0556\) & \(0.2113\) & \(0.5328\) & \(0.9441\) & \(1.4775\) \\*
		& & \(\mathrm{RES}\)
		& \(4.3307\mathrm{e}{-08}\) & \(6.4769\mathrm{e}{-08}\)
		& \(5.2602\mathrm{e}{-09}\) & \(4.7222\mathrm{e}{-09}\)
		& \(8.8022\mathrm{e}{-09}\) \\*
		& & \(\mathrm{ERR_z}\)
		& \(9.3125\mathrm{e}{-11}\) & \(8.1159\mathrm{e}{-11}\)
		& \(3.6531\mathrm{e}{-12}\) & \(2.9642\mathrm{e}{-12}\)
		& \(3.6699\mathrm{e}{-12}\) \\
		\addlinespace
		
		& \multirow{4}{*}{\makecell[l]{\(\mathbf{SA\mbox{-}PGS}\)\\
				\((\bar{\gamma}=0.55)\)}}
		& \(\mathrm{IT}\)
		& \(4\) & \(4\) & \(4\) & \(4\) & \(4\) \\*
		& & \(\mathrm{CPU}\)
		& \(0.0625\) & \(0.2466\) & \(0.5375\) & \(0.9518\) & \(1.4944\) \\*
		& & \(\mathrm{RES}\)
		& \(9.9388\mathrm{e}{-09}\) & \(2.0595\mathrm{e}{-08}\)
		& \(3.0598\mathrm{e}{-08}\) & \(4.1582\mathrm{e}{-08}\)
		& \(5.1252\mathrm{e}{-08}\) \\*
		& & \(\mathrm{ERR_z}\)
		& \(2.5005\mathrm{e}{-11}\) & \(2.5929\mathrm{e}{-11}\)
		& \(2.5685\mathrm{e}{-11}\) & \(2.6185\mathrm{e}{-11}\)
		& \(2.5819\mathrm{e}{-11}\) \\
		\addlinespace
		
		& \multirow{4}{*}{\makecell[l]{\(\mathbf{SA\mbox{-}PSOR}\)\\
				\((\alpha=0.96,\bar{\gamma}=0.5)\)}}
		& \(\mathrm{IT}\)
		& \(4\) & \(4\) & \(4\) & \(4\) & \(4\) \\*
		& & \(\mathrm{CPU}\)
		& \(0.0559\) & \(0.246\) & \(0.5333\) & \(0.9642\) & \(1.4925\) \\*
		& & \(\mathrm{RES}\)
		& \(9.1959\mathrm{e}{-08}\) & \(4.2613\mathrm{e}{-09}\)
		& \(5.8824\mathrm{e}{-09}\) & \(6.0427\mathrm{e}{-09}\)
		& \(7.6674\mathrm{e}{-09}\) \\*
		& & \(\mathrm{ERR_z}\)
		& \(2.0962\mathrm{e}{-10}\) & \(4.6471\mathrm{e}{-12}\)
		& \(4.2599\mathrm{e}{-12}\) & \(3.2956\mathrm{e}{-12}\)
		& \(3.3322\mathrm{e}{-12}\) \\
		
		\midrule
		
		
		\(\mu=4\)
		& \multirow{4}{*}{\(\mathrm{MGS}\)}
		& \(\mathrm{IT}\)
		& \(24\) & \(21\) & \(25\) & \(21\) & \(26\) \\*
		& & \(\mathrm{CPU}\)
		& \(0.0064\) & \(0.0309\) & \(0.0755\) & \(0.12\) & \(0.2093\) \\*
		& & \(\mathrm{RES}\)
		& \(5.2093\mathrm{e}{-08}\) & \(4.9689\mathrm{e}{-08}\)
		& \(6.3551\mathrm{e}{-08}\) & \(7.0223\mathrm{e}{-08}\)
		& \(4.2707\mathrm{e}{-08}\) \\*
		& & \(\mathrm{ERR_z}\)
		& \(5.8359\mathrm{e}{-11}\) & \(2.8433\mathrm{e}{-11}\)
		& \(2.3726\mathrm{e}{-11}\) & \(2.0092\mathrm{e}{-11}\)
		& \(9.566\mathrm{e}{-12}\) \\
		\addlinespace
		
		& \multirow{4}{*}{\makecell[l]{\(\mathrm{MSOR}\)\\
				\((\alpha=0.79)\)}}
		& \(\mathrm{IT}\)
		& \(13\) & \(13\) & \(14\) & \(13\) & \(14\) \\*
		& & \(\mathrm{CPU}\)
		& \(0.0035\) & \(0.0204\) & \(0.041\) & \(0.0734\) & \(0.1168\) \\*
		& & \(\mathrm{RES}\)
		& \(3.9817\mathrm{e}{-08}\) & \(4.7561\mathrm{e}{-08}\)
		& \(2.7797\mathrm{e}{-08}\) & \(9.4718\mathrm{e}{-08}\)
		& \(4.6364\mathrm{e}{-08}\) \\*
		& & \(\mathrm{ERR_z}\)
		& \(4.9217\mathrm{e}{-11}\) & \(3.4081\mathrm{e}{-11}\)
		& \(1.0963\mathrm{e}{-11}\) & \(3.4016\mathrm{e}{-11}\)
		& \(1.097\mathrm{e}{-11}\) \\
		\addlinespace
		
		& \multirow{4}{*}{\(\mathrm{GTMMGS}\)}
		& \(\mathrm{IT}\)
		& \(22\) & \(19\) & \(23\) & \(19\) & \(24\) \\*
		& & \(\mathrm{CPU}\)
		& \(0.0067\) & \(0.0304\) & \(0.0692\) & \(0.127\) & \(0.2365\) \\*
		& & \(\mathrm{RES}\)
		& \(8.6712\mathrm{e}{-08}\) & \(5.2923\mathrm{e}{-08}\)
		& \(9.2478\mathrm{e}{-08}\) & \(7.433\mathrm{e}{-08}\)
		& \(6.2436\mathrm{e}{-08}\) \\*
		& & \(\mathrm{ERR_z}\)
		& \(9.7158\mathrm{e}{-11}\) & \(3\mathrm{e}{-11}\)
		& \(3.4526\mathrm{e}{-11}\) & \(2.1074\mathrm{e}{-11}\)
		& \(1.3986\mathrm{e}{-11}\) \\
		\addlinespace
		
		& \multirow{4}{*}{\makecell[l]{\(\mathrm{GTMMSOR}\)\\
				\((\alpha=0.85)\)}}
		& \(\mathrm{IT}\)
		& \(17\) & \(18\) & \(18\) & \(18\) & \(18\) \\*
		& & \(\mathrm{CPU}\)
		& \(0.0056\) & \(0.0299\) & \(0.0533\) & \(0.1236\) & \(0.1878\) \\*
		& & \(\mathrm{RES}\)
		& \(6.3978\mathrm{e}{-08}\) & \(3.9679\mathrm{e}{-08}\)
		& \(5.3782\mathrm{e}{-08}\) & \(7.77\mathrm{e}{-08}\)
		& \(8.8349\mathrm{e}{-08}\) \\*
		& & \(\mathrm{ERR_z}\)
		& \(9.1275\mathrm{e}{-11}\) & \(2.8502\mathrm{e}{-11}\)
		& \(2.5694\mathrm{e}{-11}\) & \(2.7936\mathrm{e}{-11}\)
		& \(2.534\mathrm{e}{-11}\) \\
		\addlinespace
		
		& \multirow{4}{*}{\makecell[l]{\(\mathrm{DRTMGS}\)\\
				\((\vartheta=1,\omega_1=1)\)}}
		& \(\mathrm{IT}\)
		& \(9\) & \(9\) & \(9\) & \(9\) & \(10\) \\*
		& & \(\mathrm{CPU}\)
		& \(0.0023\) & \(0.0143\) & \(0.0271\) & \(0.0626\) & \(0.0987\) \\*
		& & \(\mathrm{RES}\)
		& \(2.1986\mathrm{e}{-08}\) & \(4.2604\mathrm{e}{-08}\)
		& \(6.3324\mathrm{e}{-08}\) & \(8.4622\mathrm{e}{-08}\)
		& \(7.0226\mathrm{e}{-09}\) \\*
		& & \(\mathrm{ERR_z}\)
		& \(3.1589\mathrm{e}{-11}\) & \(3.0666\mathrm{e}{-11}\)
		& \(3.0339\mathrm{e}{-11}\) & \(3.0458\mathrm{e}{-11}\)
		& \(2.0195\mathrm{e}{-12}\) \\
		\addlinespace
		
		& \multirow{4}{*}{\makecell[l]{\(\mathrm{DRTMSOR}\)\\
				\((\alpha=1.05,\vartheta=1,\omega_1=0.95)\)}}
		& \(\mathrm{IT}\)
		& \(9\) & \(9\) & \(9\) & \(9\) & \(10\) \\*
		& & \(\mathrm{CPU}\)
		& \(0.0025\) & \(0.014\) & \(0.0268\) & \(0.0609\) & \(0.1008\) \\*
		& & \(\mathrm{RES}\)
		& \(2.3362\mathrm{e}{-08}\) & \(4.2224\mathrm{e}{-08}\)
		& \(7.0362\mathrm{e}{-08}\) & \(8.4454\mathrm{e}{-08}\)
		& \(7.1087\mathrm{e}{-09}\) \\*
		& & \(\mathrm{ERR_z}\)
		& \(3.1963\mathrm{e}{-11}\) & \(3.0263\mathrm{e}{-11}\)
		& \(3.225\mathrm{e}{-11}\) & \(3.0332\mathrm{e}{-11}\)
		& \(1.909\mathrm{e}{-12}\) \\
		\addlinespace
		
		& \multirow{4}{*}{\(\mathrm{PGS}\)}
		& \(\mathrm{IT}\)
		& \(7\) & \(7\) & \(7\) & \(7\) & \(7\) \\*
		& & \(\mathrm{CPU}\)
		& \(0.0544\) & \(0.2122\) & \(0.4713\) & \(0.84\) & \(1.2865\) \\*
		& & \(\mathrm{RES}\)
		& \(8.4353\mathrm{e}{-09}\) & \(1.7423\mathrm{e}{-08}\)
		& \(2.5909\mathrm{e}{-08}\) & \(3.515\mathrm{e}{-08}\)
		& \(4.3379\mathrm{e}{-08}\) \\*
		& & \(\mathrm{ERR_z}\)
		& \(1.2126\mathrm{e}{-11}\) & \(1.2538\mathrm{e}{-11}\)
		& \(1.2423\mathrm{e}{-11}\) & \(1.265\mathrm{e}{-11}\)
		& \(1.2482\mathrm{e}{-11}\) \\
		\addlinespace
		
		& \multirow{4}{*}{\makecell[l]{\(\mathrm{PSOR}\)\\
				\((\alpha=1.01)\)}}
		& \(\mathrm{IT}\)
		& \(7\) & \(6\) & \(7\) & \(6\) & \(7\) \\*
		& & \(\mathrm{CPU}\)
		& \(0.0519\) & \(0.1852\) & \(0.4662\) & \(0.7204\) & \(1.288\) \\*
		& & \(\mathrm{RES}\)
		& \(5.401\mathrm{e}{-09}\) & \(5.2864\mathrm{e}{-08}\)
		& \(1.6386\mathrm{e}{-08}\) & \(8.8204\mathrm{e}{-08}\)
		& \(2.7372\mathrm{e}{-08}\) \\*
		& & \(\mathrm{ERR_z}\)
		& \(6.0634\mathrm{e}{-12}\) & \(3.3625\mathrm{e}{-11}\)
		& \(6.1251\mathrm{e}{-12}\) & \(2.9141\mathrm{e}{-11}\)
		& \(6.1377\mathrm{e}{-12}\) \\
		\addlinespace
		
		& \multirow{4}{*}{\makecell[l]{\(\mathbf{SA\mbox{-}PGS}\)\\
				\((\bar{\gamma}=0.5)\)}}
		& \(\mathrm{IT}\)
		& \(4\) & \(4\) & \(4\) & \(4\) & \(4\) \\*
		& & \(\mathrm{CPU}\)
		& \(0.0535\) & \(0.2216\) & \(0.4705\) & \(0.8467\) & \(1.2881\) \\*
		& & \(\mathrm{RES}\)
		& \(8.4353\mathrm{e}{-09}\) & \(1.7423\mathrm{e}{-08}\)
		& \(2.5909\mathrm{e}{-08}\) & \(3.515\mathrm{e}{-08}\)
		& \(4.3379\mathrm{e}{-08}\) \\*
		& & \(\mathrm{ERR_z}\)
		& \(1.2126\mathrm{e}{-11}\) & \(1.2538\mathrm{e}{-11}\)
		& \(1.2423\mathrm{e}{-11}\) & \(1.265\mathrm{e}{-11}\)
		& \(1.2482\mathrm{e}{-11}\) \\
		\addlinespace
		
		& \multirow{4}{*}{\makecell[l]{\(\mathbf{SA\mbox{-}PSOR}\)\\
				\((\alpha=1.01,\bar{\gamma}=0.7)\)}}
		& \(\mathrm{IT}\)
		& \(4\) & \(3\) & \(4\) & \(3\) & \(4\) \\*
		& & \(\mathrm{CPU}\)
		& \(0.0537\) & \(0.1923\) & \(0.471\) & \(0.7161\) & \(1.2986\) \\*
		& & \(\mathrm{RES}\)
		& \(5.401\mathrm{e}{-09}\) & \(5.2864\mathrm{e}{-08}\)
		& \(1.6386\mathrm{e}{-08}\) & \(8.8204\mathrm{e}{-08}\)
		& \(2.7372\mathrm{e}{-08}\) \\*
		& & \(\mathrm{ERR_z}\)
		& \(6.0634\mathrm{e}{-12}\) & \(3.3625\mathrm{e}{-11}\)
		& \(6.1251\mathrm{e}{-12}\) & \(2.9141\mathrm{e}{-11}\)
		& \(6.1377\mathrm{e}{-12}\) \\
		
	\end{longtable}
	\endgroup
	
	Example~\ref{Ex4} contains both active and inactive components in its
	complementary solution. The results in Table~\ref{tab:ex4-comparison}
	show that the iteration counts remain essentially independent of the
	problem dimension. SA-PGS reduces the iteration count of PGS by
	approximately \(43\%\)-\(50\%\), while SA-PSOR reduces that of PSOR by
	approximately \(43\%\)-\(50\%\). Both proposed methods require only
	three or four iterations and produce the smallest iteration counts among
	all the tested methods. Their CPU times are also comparable to those of
	PGS and PSOR. Thus, the spectral acceleration remains effective when the
	solution has a nontrivial active-set structure.

\begingroup
\footnotesize
\setlength{\tabcolsep}{2pt}
\renewcommand{\arraystretch}{0.8}
\setlength{\LTleft}{0pt}
\setlength{\LTright}{0pt}

\begin{longtable}{@{}
		>{\centering\arraybackslash}p{0.165\textwidth}
		>{\centering\arraybackslash}p{0.075\textwidth}
		*{5}{>{\centering\arraybackslash}p{0.135\textwidth}}
		@{}}
	
	\caption{Numerical results for Example~\ref{Ex5}.}
	\label{tab:ex5-comparison}\\
	
	\toprule
	Method &
	& \((400,200)\)
	& \((600,400)\)
	& \((800,600)\)
	& \((800,800)\)
	& \((1000,1000)\)\\
	\midrule
	\endfirsthead
	
	\multicolumn{7}{c}
	{\textbf{\tablename~\thetable}\ (continued)}\\
	\toprule
	Method &
	& \((400,200)\)
	& \((600,400)\)
	& \((800,600)\)
	& \((800,800)\)
	& \((1000,1000)\)\\
	\midrule
	\endhead
	
	\midrule
	\multicolumn{7}{r}{(continued on next page)}\\
	\endfoot
	
	\bottomrule
	\endlastfoot
	
	\multirow{5}{*}{\(\mathrm{MGS}\)}
	& \(\mathrm{IT}\)
	& \(1453\) & \(2614\) & \(4202\) & \(4152\) & \(6144\) \\*
	& \(\mathrm{CPU}\)
	& \(0.0436\) & \(0.1076\) & \(0.1822\) & \(0.2248\) & \(0.3347\) \\*
	& \(\mathrm{RES}\)
	& \(9.9483\mathrm{e}{-08}\) & \(9.9903\mathrm{e}{-08}\)
	& \(9.9884\mathrm{e}{-08}\) & \(9.9555\mathrm{e}{-08}\)
	& \(9.9784\mathrm{e}{-08}\) \\*
	& \(V(S_0,0)\)
	& \(4.6534\) & \(4.6546\) & \(4.6549\) & \(4.6549\) & \(4.655\) \\*
	& \(\mathrm{ERR}_V\)
	& \(0.0021\) & \(0.001\) & \(0.0007\) & \(0.0006\) & \(0.0005\) \\
	\addlinespace
	
	\multirow{6}{*}{\(\mathrm{MSOR}\)}
	& \(\alpha\)
	& \(0.97\) & \(0.99\) & \(1.02\) & \(1\) & \(1.03\) \\*
	& \(\mathrm{IT}\)
	& \(1359\) & \(2578\) & \(4099\) & \(4152\) & \(5788\) \\*
	& \(\mathrm{CPU}\)
	& \(0.0471\) & \(0.1082\) & \(0.1901\) & \(0.2272\) & \(0.3345\) \\*
	& \(\mathrm{RES}\)
	& \(9.992\mathrm{e}{-08}\) & \(9.9364\mathrm{e}{-08}\)
	& \(9.9979\mathrm{e}{-08}\) & \(9.9555\mathrm{e}{-08}\)
	& \(9.995\mathrm{e}{-08}\) \\*
	& \(V(S_0,0)\)
	& \(4.6534\) & \(4.6545\) & \(4.6549\) & \(4.6549\) & \(4.655\) \\*
	& \(\mathrm{ERR}_V\)
	& \(0.0022\) & \(0.001\) & \(0.0006\) & \(0.0006\) & \(0.0005\) \\
	\addlinespace
	
	\multirow{5}{*}{\(\mathrm{GTMMGS}\)}
	& \(\mathrm{IT}\)
	& \(2727\) & \(5681\) & \(9275\) & \(9774\) & \(14218\) \\*
	& \(\mathrm{CPU}\)
	& \(0.0752\) & \(0.1794\) & \(0.314\) & \(0.3871\) & \(0.5563\) \\*
	& \(\mathrm{RES}\)
	& \(9.9985\mathrm{e}{-08}\) & \(9.9683\mathrm{e}{-08}\)
	& \(9.9982\mathrm{e}{-08}\) & \(9.9953\mathrm{e}{-08}\)
	& \(9.9861\mathrm{e}{-08}\) \\*
	& \(V(S_0,0)\)
	& \(4.6532\) & \(4.6544\) & \(4.6547\) & \(4.6546\) & \(4.6548\) \\*
	& \(\mathrm{ERR}_V\)
	& \(0.0023\) & \(0.0012\) & \(0.0009\) & \(0.0009\) & \(0.0008\) \\
	\addlinespace
	
	\multirow{6}{*}{\(\mathrm{GTMMSOR}\)}
	& \(\alpha\)
	& \(1.2\) & \(1.33\) & \(1.32\) & \(1.29\) & \(1.36\) \\*
	& \(\mathrm{IT}\)
	& \(2074\) & \(3935\) & \(6278\) & \(6521\) & \(8863\) \\*
	& \(\mathrm{CPU}\)
	& \(0.0697\) & \(0.16\) & \(0.2808\) & \(0.3503\) & \(0.4948\) \\*
	& \(\mathrm{RES}\)
	& \(9.8097\mathrm{e}{-08}\) & \(9.9749\mathrm{e}{-08}\)
	& \(9.8889\mathrm{e}{-08}\) & \(9.9132\mathrm{e}{-08}\)
	& \(9.9837\mathrm{e}{-08}\) \\*
	& \(V(S_0,0)\)
	& \(4.6533\) & \(4.6545\) & \(4.6549\) & \(4.6549\) & \(4.655\) \\*
	& \(\mathrm{ERR}_V\)
	& \(0.0022\) & \(0.001\) & \(0.0006\) & \(0.0006\) & \(0.0006\) \\
	\addlinespace
	
	\multirow{7}{*}{\(\mathrm{DRTMGS}\)}
	& \(\vartheta\)
	& \(1.2\) & \(1.2\) & \(1.25\) & \(1.2\) & \(1.25\) \\*
	& \(\omega_1\)
	& \(1\) & \(1\) & \(1\) & \(1\) & \(1\) \\*
	& \(\mathrm{IT}\)
	& \(1624\) & \(3234\) & \(5274\) & \(5627\) & \(7968\) \\*
	& \(\mathrm{CPU}\)
	& \(0.0541\) & \(0.1315\) & \(0.2295\) & \(0.2873\) & \(0.4174\) \\*
	& \(\mathrm{RES}\)
	& \(9.9905\mathrm{e}{-08}\) & \(9.9958\mathrm{e}{-08}\)
	& \(9.9947\mathrm{e}{-08}\) & \(9.9516\mathrm{e}{-08}\)
	& \(9.9925\mathrm{e}{-08}\) \\*
	& \(V(S_0,0)\)
	& \(4.6534\) & \(4.6545\) & \(4.6549\) & \(4.6549\) & \(4.6551\) \\*
	& \(\mathrm{ERR}_V\)
	& \(0.0022\) & \(0.0011\) & \(0.0006\) & \(0.0007\) & \(0.0005\) \\
	\addlinespace
	
	\multirow{8}{*}{\(\mathrm{DRTMSOR}\)}
	& \(\alpha\)
	& \(1.55\) & \(1.5\) & \(1.75\) & \(1.75\) & \(1.7\) \\*
	& \(\vartheta\)
	& \(1\) & \(1.05\) & \(1\) & \(0.95\) & \(1\) \\*
	& \(\omega_1\)
	& \(0.75\) & \(0.55\) & \(0.65\) & \(0.8\) & \(0.7\) \\*
	& \(\mathrm{IT}\)
	& \(1217\) & \(2329\) & \(3677\) & \(3995\) & \(5185\) \\*
	& \(\mathrm{CPU}\)
	& \(0.0507\) & \(0.1219\) & \(0.2054\) & \(0.2561\) & \(0.373\) \\*
	& \(\mathrm{RES}\)
	& \(9.9424\mathrm{e}{-08}\) & \(9.9786\mathrm{e}{-08}\)
	& \(9.833\mathrm{e}{-08}\) & \(9.9826\mathrm{e}{-08}\)
	& \(9.9875\mathrm{e}{-08}\) \\*
	& \(V(S_0,0)\)
	& \(4.6534\) & \(4.6547\) & \(4.6553\) & \(4.6553\) & \(4.6554\) \\*
	& \(\mathrm{ERR}_V\)
	& \(0.0021\) & \(0.0008\) & \(0.0002\) & \(0.0003\) & \(0.0002\) \\
	\addlinespace
	
	\multirow{5}{*}{\(\mathrm{PGS}\)}
	& \(\mathrm{IT}\)
	& \(1611\) & \(3262\) & \(5425\) & \(5724\) & \(8114\) \\*
	& \(\mathrm{CPU}\)
	& \(0.1903\) & \(0.5246\) & \(1.1002\) & \(1.2098\) & \(2.08\) \\*
	& \(\mathrm{RES}\)
	& \(9.9931\mathrm{e}{-08}\) & \(9.9848\mathrm{e}{-08}\)
	& \(9.9744\mathrm{e}{-08}\) & \(9.9953\mathrm{e}{-08}\)
	& \(9.9866\mathrm{e}{-08}\) \\*
	& \(V(S_0,0)\)
	& \(4.6533\) & \(4.6544\) & \(4.6549\) & \(4.6547\) & \(4.6548\) \\*
	& \(\mathrm{ERR}_V\)
	& \(0.0023\) & \(0.0012\) & \(0.0007\) & \(0.0009\) & \(0.0007\) \\
	\addlinespace
	
	\multirow{6}{*}{\(\mathrm{PSOR}\)}
	& \(\alpha\)
	& \(1.28\) & \(1.31\) & \(1.34\) & \(1.31\) & \(1.35\) \\*
	& \(\mathrm{IT}\)
	& \(715\) & \(1318\) & \(1920\) & \(2122\) & \(2645\) \\*
	& \(\mathrm{CPU}\)
	& \(0.1109\) & \(0.2658\) & \(0.4758\) & \(0.5579\) & \(0.8394\) \\*
	& \(\mathrm{RES}\)
	& \(9.9059\mathrm{e}{-08}\) & \(9.9296\mathrm{e}{-08}\)
	& \(9.866\mathrm{e}{-08}\) & \(9.9538\mathrm{e}{-08}\)
	& \(9.9914\mathrm{e}{-08}\) \\*
	& \(V(S_0,0)\)
	& \(4.6535\) & \(4.6547\) & \(4.6551\) & \(4.6553\) & \(4.6554\) \\*
	& \(\mathrm{ERR}_V\)
	& \(0.0021\) & \(0.0009\) & \(0.0005\) & \(0.0003\) & \(0.0002\) \\
	\addlinespace
	
	\multirow{6}{*}{\(\mathbf{SA\mbox{-}PGS}\)}
	& \(\bar{\gamma}\)
	& \(1.3\) & \(0.7\) & \(0.55\) & \(0.8\) & \(1.1\) \\*
	& \(\mathrm{IT}\)
	& \(605\) & \(1206\) & \(1807\) & \(1860\) & \(2447\) \\*
	& \(\mathrm{CPU}\)
	& \(0.1455\) & \(0.3834\) & \(0.8148\) & \(0.8379\) & \(1.2997\) \\*
	& \(\mathrm{RES}\)
	& \(9.9735\mathrm{e}{-08}\) & \(9.9832\mathrm{e}{-08}\)
	& \(9.8785\mathrm{e}{-08}\) & \(9.9631\mathrm{e}{-08}\)
	& \(9.9822\mathrm{e}{-08}\) \\*
	& \(V(S_0,0)\)
	& \(4.6534\) & \(4.6547\) & \(4.6551\) & \(4.6551\) & \(4.6553\) \\*
	& \(\mathrm{ERR}_V\)
	& \(0.0021\) & \(0.0009\) & \(0.0005\) & \(0.0005\) & \(0.0003\) \\
	\addlinespace
	
	\multirow{7}{*}{\(\mathbf{SA\mbox{-}PSOR}\)}
	& \(\alpha\)
	& \(1.23\) & \(1.29\) & \(1.33\) & \(1.31\) & \(1.35\) \\*
	& \(\bar{\gamma}\)
	& \(0.5\) & \(0.1\) & \(1\) & \(1.05\) & \(0.8\) \\*
	& \(\mathrm{IT}\)
	& \(423\) & \(825\) & \(1231\) & \(1263\) & \(1576\) \\*
	& \(\mathrm{CPU}\)
	& \(0.1243\) & \(0.2675\) & \(0.5024\) & \(0.5722\) & \(0.8466\) \\*
	& \(\mathrm{RES}\)
	& \(9.9278\mathrm{e}{-08}\) & \(9.9251\mathrm{e}{-08}\)
	& \(9.9602\mathrm{e}{-08}\) & \(9.9538\mathrm{e}{-08}\)
	& \(9.9914\mathrm{e}{-08}\) \\*
	& \(V(S_0,0)\)
	& \(4.6535\) & \(4.6546\) & \(4.655\) & \(4.6553\) & \(4.6554\) \\*
	& \(\mathrm{ERR}_V\)
	& \(0.0021\) & \(0.001\) & \(0.0006\) & \(0.0003\) & \(0.0002\) \\
	
\end{longtable}
\endgroup
	
\begin{remark}
	The accumulated iteration count can decrease under time-grid
	refinement. For example, with \(N=800\), the MGS count decreases
	from \(4202\) to \(4152\) as \(M\) increases from \(600\) to \(800\).
	The average count per time level decreases from \(7\) to \(5.19\).
	At fixed \(N\), a smaller time step reduces
	\(\lambda=\Delta\tau/(\Delta x)^2\) in the LCP coefficient matrix
	and can improve the warm start from the preceding time level.
	The resulting reduction in iterations per solve can offset the
	increase in the number of time levels.
\end{remark}	
	The numerical results for the American put-option problem in Example~\ref{Ex5} are reported in
	Table~\ref{tab:ex5-comparison}. For every tested method, the absolute pricing error is smaller on the finest grid than on the coarsest grid. SA-PGS reduces the iteration count of PGS by approximately \(62\%\)-\(70\%\), whereas SA-PSOR reduces that of PSOR by
	approximately \(36\%\)-\(41\%\). SA-PSOR also requires the fewest
	iterations among all the tested methods on every grid. Although the
	modulus-based implementations retain smaller CPU times, SA-PGS improves
	the CPU time of PGS, while SA-PSOR remains comparable to PSOR. These
	results demonstrate that the proposed acceleration remains effective
	throughout the sequence of LCPs arising in the option-pricing
	discretization.

	\begin{figure}[H]
		\centering
		\begin{subfigure}[t]{0.48\textwidth}
			\centering
			\includegraphics[width=\linewidth]
			{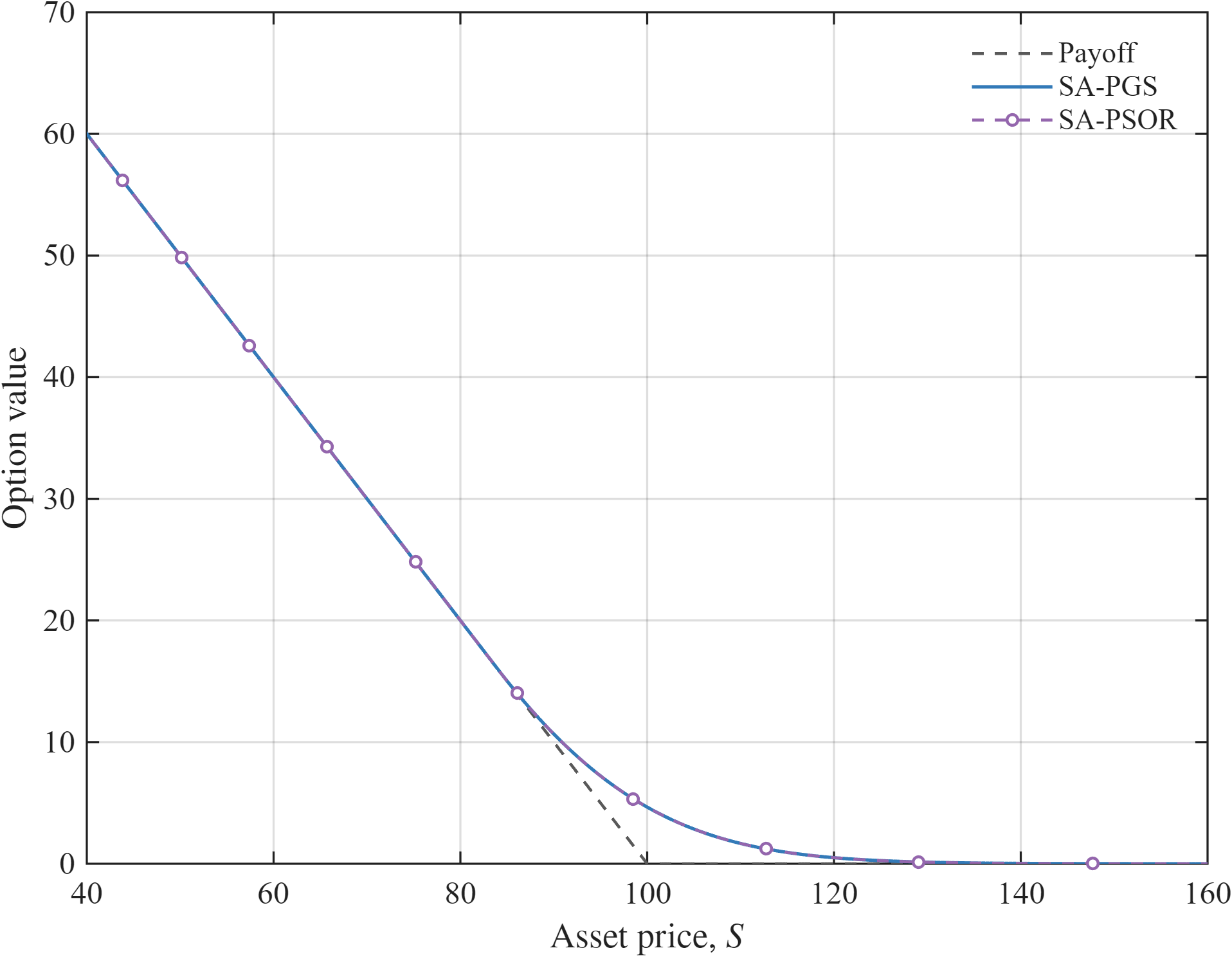}
			\caption{Option value and payoff at \(t=0\).}
			\label{fig:option-value}
		\end{subfigure}
		\hfill
		\begin{subfigure}[t]{0.48\textwidth}
			\centering
			\includegraphics[width=\linewidth]
			{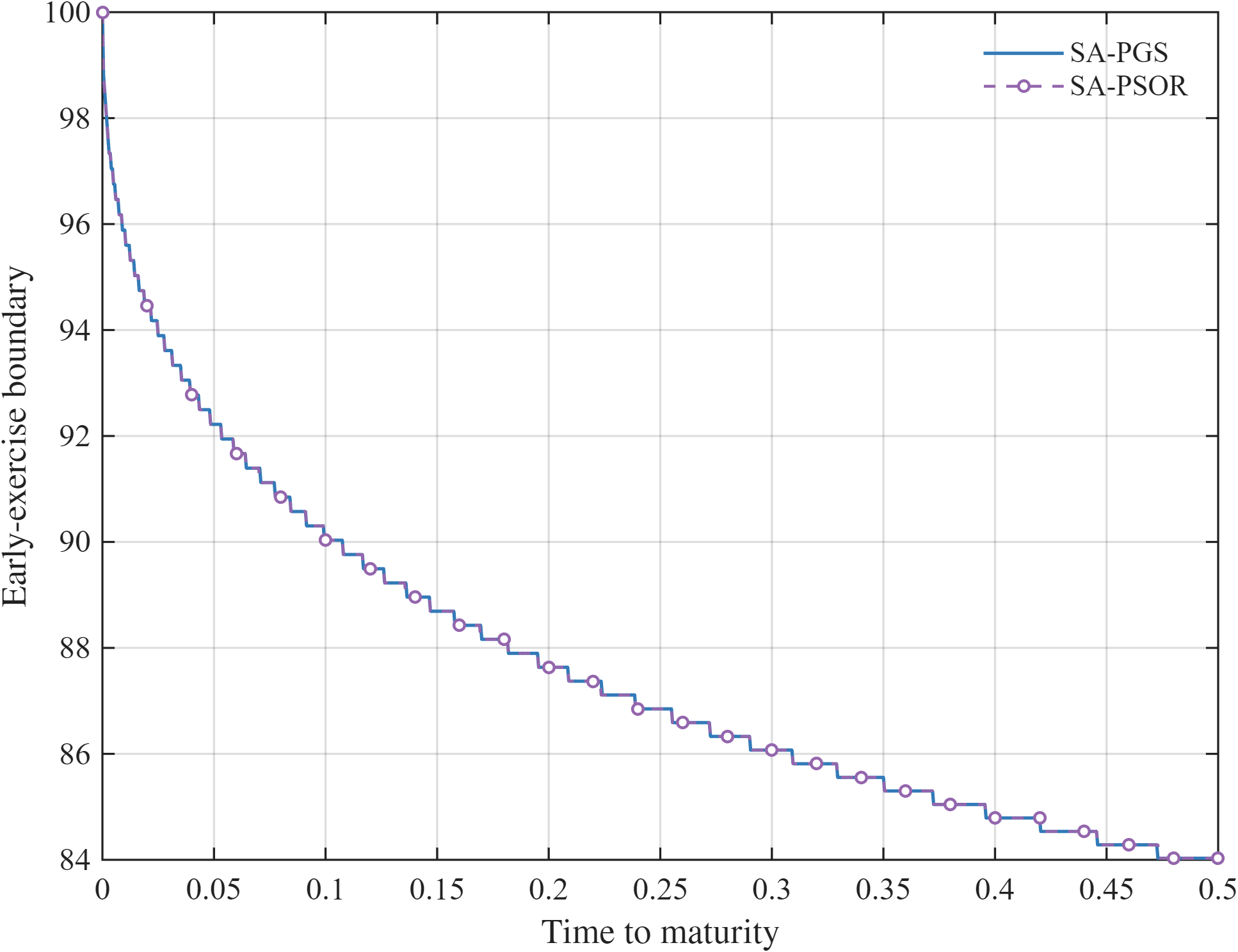}
			\caption{Early-exercise boundary.}
			\label{fig:exercise-boundary}
		\end{subfigure}
		\caption{Numerical solution of the American put-option problem obtained
			by SA-PGS and SA-PSOR on the grid
			\(N\times M=1000\times1000\):
			(a) option value together with the payoff
			\(\Phi(S)=[K-S]_+\);
			(b) early-exercise boundary.}
		\label{fig:american-solution}
	\end{figure}
	The numerical option value and the associated early-exercise boundary
	obtained on the finest grid are displayed in
	Figures~\ref{fig:american-solution}(a) and
	\ref{fig:american-solution}(b), respectively.
	Figure~\ref{fig:american-solution}(a) shows that the computed option value
	remains above the payoff and coincides with it in the exercise region, as
	required by the obstacle condition. The contact point separates the
	exercise and continuation regions. The corresponding movement of the
	critical asset price over time is displayed in
	Figure~\ref{fig:american-solution}(b). The SA-PGS and SA-PSOR curves overlap in both panels, showing that the two methods produce essentially the same option values and early-exercise
	boundary.

		\subsubsection{Effect of spectral extrapolation}
	
	Table~\ref{tab:zero-extrapolation-comparison} compares SA-PGS and
	SA-PSOR with matched runs in which \(\gamma_k=0\) throughout.
	For each pair, the relaxation parameter, safeguards, initialization
	rule, and stopping criterion are fixed. When a trial is formed,
	the zero-extrapolation run still evaluates the second projected
	sweep. The comparison therefore measures the effect of extrapolation
	within the same two-sweep framework. The table reports IT, SWP,
	CPU, and RES for one representative case from each example.

\begingroup
\footnotesize
\setlength{\tabcolsep}{2pt}
\renewcommand{\arraystretch}{0.78}
\setlength{\LTleft}{0pt}
\setlength{\LTright}{0pt}

\begin{longtable}{@{\extracolsep{\fill}}llcrrrr@{}}
\caption{Matched comparison of SA-PGS and SA-PSOR for
	Examples~\ref{Ex1}--\ref{Ex5}. For each method and test case,
	the row bearing the method name uses the spectral rule with
	the selected \(\bar\gamma\). The row immediately below it
	fixes \(\gamma_k=0\) throughout the run.}
	\label{tab:zero-extrapolation-comparison}\\
	
	\toprule
	Example & Method & \(\alpha\)
	& \(\mathrm{IT}\) & \(\mathrm{SWP}\) & \(\mathrm{CPU}\) (s)
	& \(\mathrm{RES}\) \\
	\midrule
	\endfirsthead
	
	\multicolumn{7}{c}{\textbf{\tablename~\thetable}\ (continued)}\\
	\toprule
	Example & Method & \(\alpha\)
	& \(\mathrm{IT}\) & \(\mathrm{SWP}\) & \(\mathrm{CPU}\) (s)
	& \(\mathrm{RES}\) \\
	\midrule
	\endhead

	\multicolumn{7}{r}{(continued on next page)}\\
	\endfoot
	
	\bottomrule
	\endlastfoot
	
	\multirow{4}{*}{\makecell[l]{Example~\ref{Ex1}\\\(m=200,\ \mu=1\)}}
	& \(\mathrm{SA\mbox{-}PGS}\) & \multirow{2}{*}{\(1\)}
	& \(19\) & \(38\) & \(1.2233\) & \(7.2572\mathrm{e}{-08}\) \\*
	&  &
	& \(27\) & \(54\) & \(1.7016\) & \(8.5569\mathrm{e}{-08}\) \\*
	& \(\mathrm{SA\mbox{-}PSOR}\) & \multirow{2}{*}{\(1.2\)}
	& \(15\) & \(30\) & \(0.9695\) & \(8.088\mathrm{e}{-08}\) \\*
	&  &
	& \(18\) & \(36\) & \(1.0793\) & \(5.6992\mathrm{e}{-08}\) \\
	\midrule
	
	\multirow{4}{*}{\makecell[l]{Example~\ref{Ex2}\\\(m=200,\ \mu=1\)}}
	& \(\mathrm{SA\mbox{-}PGS}\) & \multirow{2}{*}{\(1\)}
	& \(9\) & \(17\) & \(1.2332\) & \(4.9865\mathrm{e}{-08}\) \\*
	& &
	& \(16\) & \(32\) & \(2.5718\) & \(6.4331\mathrm{e}{-08}\) \\*
	& \(\mathrm{SA\mbox{-}PSOR}\) & \multirow{2}{*}{\(1.09\)}
	& \(8\) & \(15\) & \(1.0588\) & \(4.1829\mathrm{e}{-08}\) \\*
	&  &
	& \(11\) & \(22\) & \(1.656\) & \(8.8397\mathrm{e}{-08}\) \\
	\midrule
	
	\multirow{4}{*}{\makecell[l]{Example~\ref{Ex3}\\\(\tau=3\)}}
	& \(\mathrm{SA\mbox{-}PGS}\) & \multirow{2}{*}{\(1\)}
	& \(26\) & \(52\) & \(0.0034\) & \(9.1718\mathrm{e}{-08}\) \\*
	&  &
	& \(70\) & \(139\) & \(0.009\) & \(9.1135\mathrm{e}{-08}\) \\*
	& \(\mathrm{SA\mbox{-}PSOR}\) & \multirow{2}{*}{\(1.49\)}
	& \(18\) & \(35\) & \(0.0023\) & \(7.9731\mathrm{e}{-08}\) \\*
	& &
	& \(17\) & \(34\) & \(0.0028\) & \(8.0788\mathrm{e}{-08}\) \\
	\midrule
	
	\multirow{4}{*}{\makecell[l]{Example~\ref{Ex4}\\\(m=200,\ \mu=1\)}}
	& \(\mathrm{SA\mbox{-}PGS}\) & \multirow{2}{*}{\(1\)}
	& \(4\) & \(8\) & \(0.2383\) & \(2.0595\mathrm{e}{-08}\) \\*
	&  &
	& \(4\) & \(8\) & \(0.2368\) & \(2.0595\mathrm{e}{-08}\) \\*
	& \(\mathrm{SA\mbox{-}PSOR}\) & \multirow{2}{*}{\(0.96\)}
	& \(4\) & \(8\) & \(0.2378\) & \(4.2613\mathrm{e}{-09}\) \\*
	&  &
	& \(5\) & \(10\) & \(0.3023\) & \(3.6421\mathrm{e}{-08}\) \\
	\midrule
	
	\multirow{4}{*}{\makecell[l]{Example~\ref{Ex5}\\\(N=M=800\)}}
	& \(\mathrm{SA\mbox{-}PGS}\) & \multirow{2}{*}{\(1\)}
	& \(1860\) & \(3517\) & \(0.8503\) & \(9.9631\mathrm{e}{-08}\) \\*
	& &
	& \(3200\) & \(5724\) & \(1.3148\) & \(9.9953\mathrm{e}{-08}\) \\*
	& \(\mathrm{SA\mbox{-}PSOR}\) & \multirow{2}{*}{\(1.31\)}
	& \(1263\) & \(2122\) & \(0.585\) & \(9.9538\mathrm{e}{-08}\) \\*
	& &
	& \(1263\) & \(2122\) & \(0.5651\) & \(9.9538\mathrm{e}{-08}\) \\
	
\end{longtable}
\endgroup
Each pair in Table~\ref{tab:zero-extrapolation-comparison} consists
of two runs of the same method on the same test problem. The
spectral run uses the parameters reported for SA-PGS or SA-PSOR
in the corresponding row of
Tables~\ref{tab:ex1-comparison}--\ref{tab:ex5-comparison}.
The paired run sets \(\gamma_k=0\) throughout and uses the same
relaxation parameter, safeguards, initialization rule, and
stopping criterion. In that run, a trial still uses a second
projected sweep, now starting from \(v^k=u^k\). The spectral
runs reproduced the iteration counts and natural residuals
reported in the main tables. Both variants were timed afresh
using the same protocol.

All runs met the residual tolerance. Extrapolation reduced
both the sweep count and the median computing time in seven
of the ten pairs. For SA-PGS on the porous-dam problem with
\(\tau=3\), enabling extrapolation reduced the sweep count from
\(139\) to \(52\) and the median time from \(0.009\) to
\(0.0034\)~s. On the American put grid with \(N=M=800\),
it reduced the total SA-PGS sweep count from \(5724\) to
\(3517\) and the median time from \(1.3148\) to \(0.8503\)~s.

For SA-PGS in Example~\ref{Ex4} and SA-PSOR in
Example~\ref{Ex5}, the spectral rule itself gave \(\gamma_k=0\)
at every iteration. The paired runs therefore had identical
iteration counts, sweep counts, and residuals, with small
differences in the median times. For SA-PSOR on the porous-dam
problem, the run with extrapolation used \(35\) sweeps and
the paired run with \(\gamma_k=0\) used \(34\). Their median
times were \(0.0023\) and \(0.0028\)~s, respectively.

\begin{figure}[H]
		\centering
		\includegraphics[width=0.6\textwidth]
		{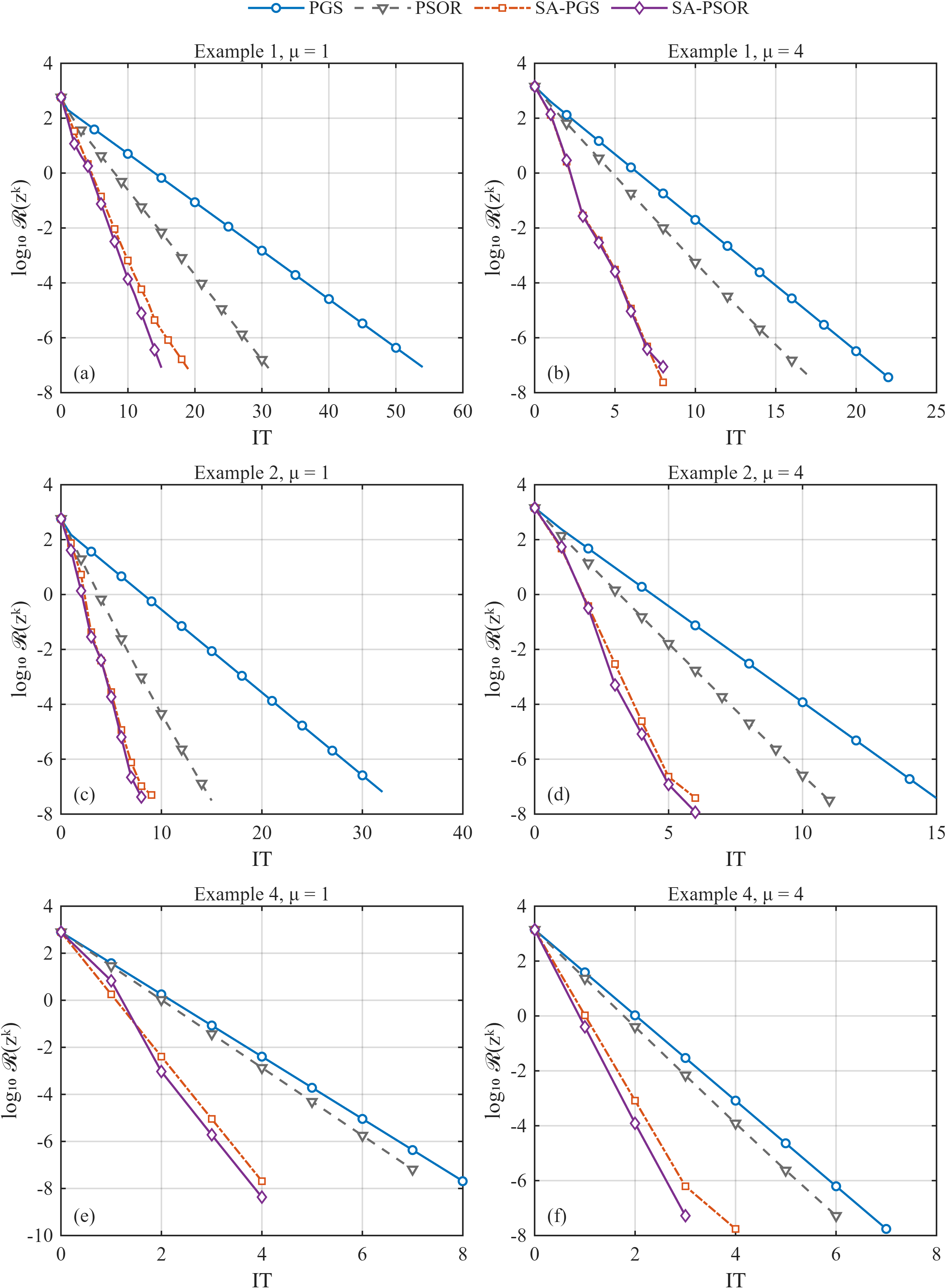}
		\caption{Natural-residual histories for Examples~\ref{Ex1},
			\ref{Ex2}, and \ref{Ex4} with \(m=200\):
			(a) Example~\ref{Ex1}, \(\mu=1\);
			(b) Example~\ref{Ex1}, \(\mu=4\);
			(c) Example~\ref{Ex2}, \(\mu=1\);
			(d) Example~\ref{Ex2}, \(\mu=4\);
			(e) Example~\ref{Ex4}, \(\mu=1\);
			and (f) Example~\ref{Ex4}, \(\mu=4\).}
		\label{fig:residual-ex124}
	\end{figure}

\begin{figure}[H]
		\centering
		\includegraphics[width=0.6\textwidth]
		{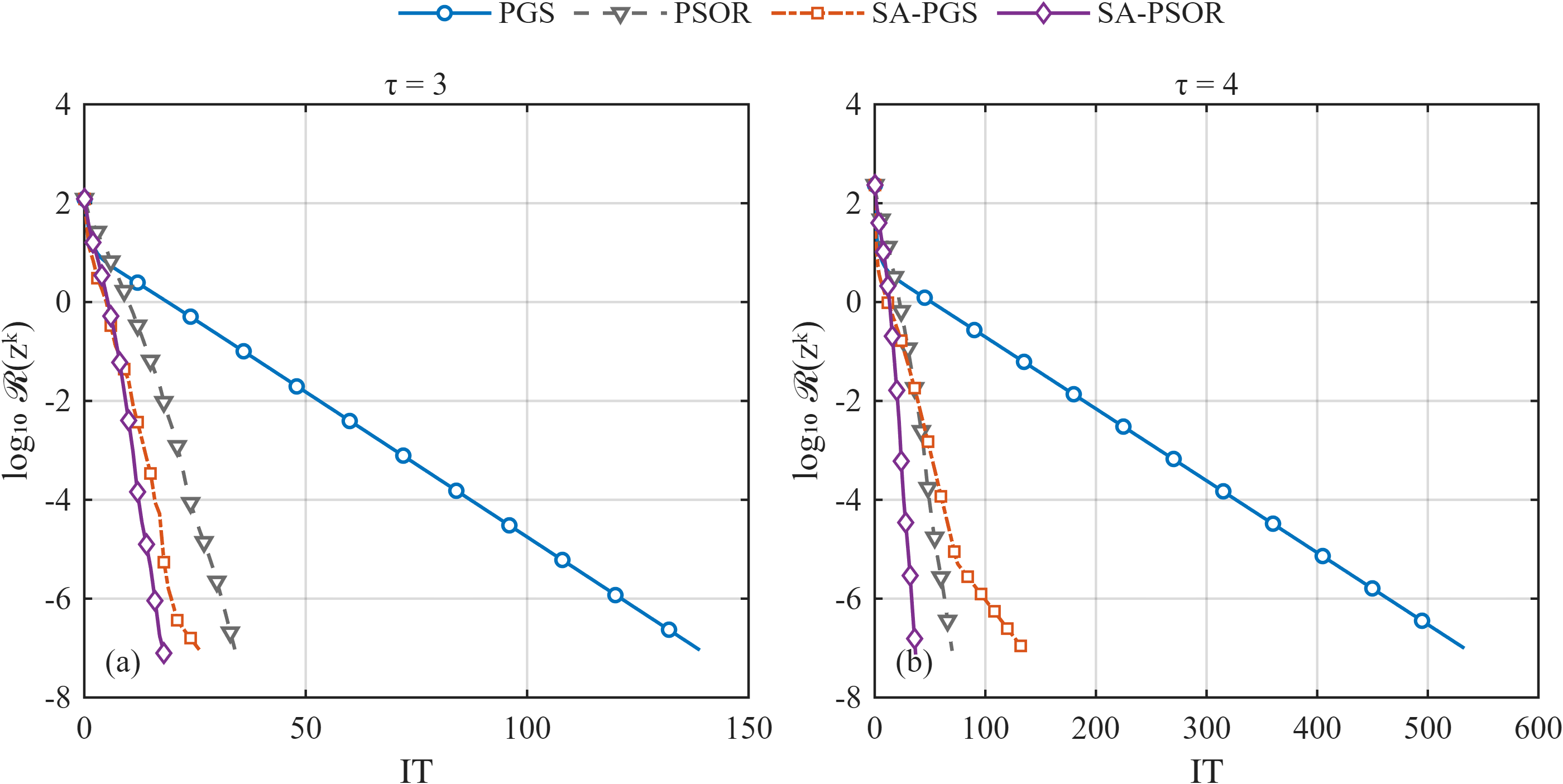}
		\caption{Natural-residual histories for the porous-dam problem in
			Example~\ref{Ex3}: (a) \(\tau=3\) and (b) \(\tau=4\).}
		\label{fig:residual-ex3}
	\end{figure}

\begin{figure}[H]
		\centering
		\includegraphics[width=0.6\textwidth]
		{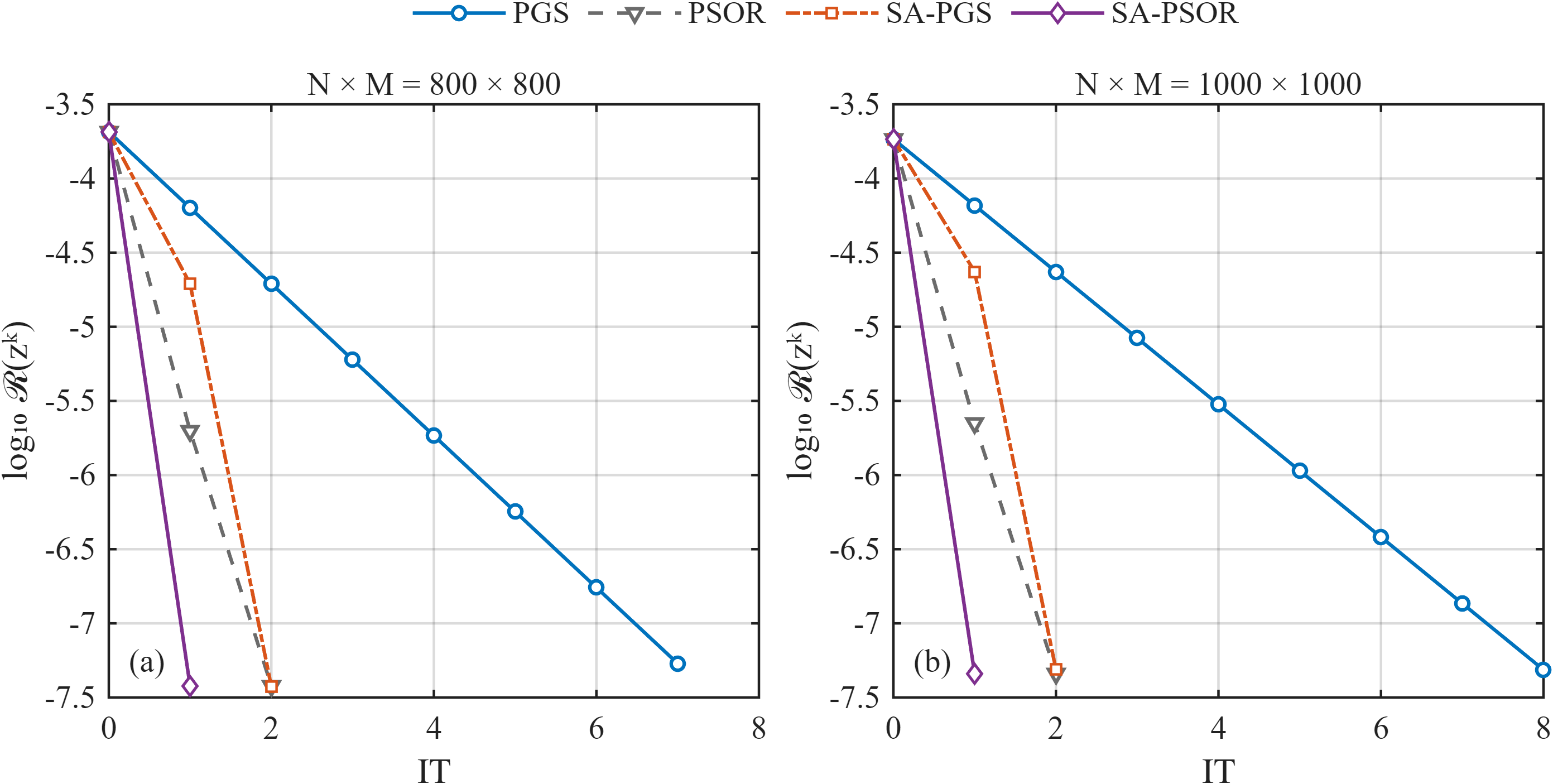}
		\caption{Natural-residual histories for the LCP at the final time level
			of the American put-option problem in Example~\ref{Ex5}:
			(a) \(N\times M=800\times800\) and
			(b) \(N\times M=1000\times1000\).}
		\label{fig:residual-ex5}
	\end{figure}

	To examine the convergence behavior more closely, the natural-residual
	histories of the classical and accelerated projected methods are presented
	in Figures~\ref{fig:residual-ex124}--\ref{fig:residual-ex5}. The parameters
	used in these plots are the same as those used in the corresponding
	performance tables.
	
	Figures~\ref{fig:residual-ex124}--\ref{fig:residual-ex5} show the
	natural residual as a function of the outer iteration count. In
	the displayed cases, the prescribed tolerance is reached in
	fewer outer iterations by SA-PGS and SA-PSOR than by PGS and
	PSOR, respectively. Since an outer iteration of either
	safeguarded method can use two projected sweeps, gains in outer
	iterations are interpreted alongside the sweep counts. The effect
	of spectral extrapolation on sweep counts and computing times is
	assessed in Table~\ref{tab:zero-extrapolation-comparison}, where
	the same sweep procedure is used with \(\gamma_k=0\) in the
	control runs.
	
	\FloatBarrier

\subsection{Comparison with recent projection-based methods}
\label{subsec:recent-projection-comparison}

We consider the sparse LCP used in Section~7.2 of Alcantara
and Lee~\cite{AlcantaraLee2025} and subsequently studied by
Xiao et al.~\cite{XiaoZhangZhong2026}. On this common benchmark,
we compare SA-PGS and SA-PSOR with MAP, AMAP, MAP\(^{+}\),
AMAP\(^{+}\), and EGA from~\cite{AlcantaraLee2025} and with
PGDN from~\cite{XiaoZhangZhong2026}.

For a prescribed dimension \(n\), the benchmark is defined by
\[
A=\operatorname{tridiag}(-1,4,-1)\in\mathbb{R}^{n\times n},
\qquad
q=-\mathbf{1},
\]
where \(\mathbf{1}\in\mathbb{R}^n\) is the vector of ones.
The coefficient matrix \(A\) is symmetric positive definite.

The MAP-type methods use a product-space feasibility
reformulation of the LCP. PGDN applies projected gradient
iterations to a complementarity-constrained least-squares
formulation and uses an active-face refinement. SA-PGS and
SA-PSOR work directly with the LCP variables through triangular
projected sweeps and safeguarded extrapolation. Since the work
performed in one iteration differs among these methods, we
report both the iteration count \(\mathrm{IT}\) and the
computing time \(\mathrm{CPU}\).

Following Alcantara and Lee~\cite[Section~7.2]{AlcantaraLee2025},
all methods start from zero and are allowed at most \(10{,}000\)
iterations. The MAP-type methods apply their internal stopping test
to the scaled LCP. PGDN checks the natural residual of the original
LCP and also retains its step-size stopping test. For every method,
the returned point is checked against the common criterion
\(\mathcal R(z)\leq 10^{-7}\) in the original LCP.

The parameters for PSOR, SA-PGS, and SA-PSOR were selected at
\(n=300\) using the search grids in
Appendix~\ref{app:parameter-selection}. The selected values
were fixed across all reported benchmark dimensions. The
MAP-type methods, EGA, and PGDN used the settings from their
respective references. Table~\ref{tab:recent-comparison}
reports the parameter values and the benchmark results.

	\begingroup
	\footnotesize
	\setlength{\tabcolsep}{2pt}
	\renewcommand{\arraystretch}{1.18}
	
	\begin{longtable}{@{}
			>{\centering\arraybackslash}p{0.22\textwidth}
			>{\centering\arraybackslash}p{0.055\textwidth}
			*{6}{>{\centering\arraybackslash}p{0.098\textwidth}}
			@{}}
		
	\caption{Performance comparison on the sparse tridiagonal LCP
		benchmark.}
		\label{tab:recent-comparison}\\
		
		\hline
		Method &  & \(n=500\) & \(n=1000\) & \(n=2000\)
		& \(n=3000\) & \(n=4000\) & \(n=5000\)\\
		\hline
		\endfirsthead
		
		\multicolumn{8}{c}
		{\textbf{\tablename~\thetable}\ (continued)}\\
		\hline
		Method &  & \(n=500\) & \(n=1000\) & \(n=2000\)
		& \(n=3000\) & \(n=4000\) & \(n=5000\)\\
		\hline
		\endhead
		
		\hline
		\multicolumn{8}{r}{(continued on next page)}\\
		\endfoot
		
		\hline
		\endlastfoot
		
		\multirow{3}{*}{\makecell[c]{PGS}}
		& IT  & 18 & 18 & 19 & 19 & 19 & 19\\*
		& CPU & 0.0021 & 0.0041 & 0.0088 & 0.0149 & 0.0216 & 0.0669\\*
		& RES & \(5.6887\mathrm{e}{-08}\) & \(8.1039\mathrm{e}{-08}\)
		& \(3.8333\mathrm{e}{-08}\) & \(4.7008\mathrm{e}{-08}\)
		& \(5.4314\mathrm{e}{-08}\) & \(6.0748\mathrm{e}{-08}\)\\
		\addlinespace[0.7mm]
		
		\multirow{3}{*}{\makecell[c]{PSOR\\ \(\alpha=1.1\)}}
		& IT  & 14 & 14 & 15 & 15 & 15 & 15\\*
		& CPU & 0.0016 & 0.0038 & 0.0066 & 0.0113 & 0.0162 & 0.0541\\*
		& RES & \(5.4743\mathrm{e}{-08}\) & \(7.4796\mathrm{e}{-08}\)
		& \(2.531\mathrm{e}{-08}\) & \(3.0713\mathrm{e}{-08}\)
		& \(3.5298\mathrm{e}{-08}\) & \(3.9353\mathrm{e}{-08}\)\\
		
		\hline
		
		\multirow{3}{*}{\makecell[c]{MAP\\ \(\lambda=1\)}}
		& IT  & 7 & 6 & 6 & 5 & 5 & 5\\*
		& CPU & 0.0034 & 0.0096 & 0.0463 & 0.1122 & 0.2158 & 1.0401\\*
		& RES & \(1.1995\mathrm{e}{-11}\) & \(1.5871\mathrm{e}{-11}\)
		& \(3.7144\mathrm{e}{-13}\) & \(1.3085\mathrm{e}{-11}\)
		& \(3.6063\mathrm{e}{-12}\) & \(1.3414\mathrm{e}{-12}\)\\
		\addlinespace[0.7mm]
		
		\multirow{3}{*}{%
			\makecell[c]{AMAP\\
				\(\lambda=1,\ \sigma=10^{-2}\)}}
		& IT  & 7 & 6 & 6 & 5 & 5 & 5\\*
		& CPU & 0.003 & 0.0098 & 0.0453 & 0.1107 & 0.2233 & 1.0605\\*
		& RES & \(1.1262\mathrm{e}{-11}\) & \(1.5234\mathrm{e}{-11}\)
		& \(3.4238\mathrm{e}{-13}\) & \(1.2594\mathrm{e}{-11}\)
		& \(3.4537\mathrm{e}{-12}\) & \(1.2715\mathrm{e}{-12}\)\\
		\addlinespace[0.7mm]
		
		\multirow{3}{*}{%
			\makecell[c]{MAP\(^{+}\)\\
				\(\lambda=1,\ s_{\min}=50\)}}
		& IT  & 7 & 6 & 6 & 5 & 5 & 5\\*
		& CPU & 0.0032 & 0.0097 & 0.0468 & 0.1107 & 0.229 & 1.0423\\*
		& RES & \(1.1995\mathrm{e}{-11}\) & \(1.5871\mathrm{e}{-11}\)
		& \(3.7144\mathrm{e}{-13}\) & \(1.3085\mathrm{e}{-11}\)
		& \(3.6063\mathrm{e}{-12}\) & \(1.3414\mathrm{e}{-12}\)\\
		\addlinespace[0.7mm]
		
		\multirow{3}{*}{%
			\makecell[c]{AMAP\(^{+}\)\\
				\(\lambda=1,\ \sigma=10^{-2}\)\\
				\(s_{\min}=25\)}}
		& IT  & 7 & 6 & 6 & 5 & 5 & 5\\*
		& CPU & 0.0032 & 0.0095 & 0.0458 & 0.1105 & 0.2379 & 1.0381\\*
		& RES & \(1.1262\mathrm{e}{-11}\) & \(1.5234\mathrm{e}{-11}\)
		& \(3.4238\mathrm{e}{-13}\) & \(1.2594\mathrm{e}{-11}\)
		& \(3.4537\mathrm{e}{-12}\) & \(1.2715\mathrm{e}{-12}\)\\
		\addlinespace[0.7mm]
		
		\multirow{3}{*}{\makecell[c]{EGA}}
		& IT  & 8952 & 8795 & 8921 & 8889 & 8892 & 8891\\*
		& CPU & 0.0499 & 0.0685 & 0.1184 & 0.1738 & 0.4145 & 1.2681\\*
		& RES & \(9.9845\mathrm{e}{-08}\) & \(9.9857\mathrm{e}{-08}\)
		& \(9.9803\mathrm{e}{-08}\) & \(9.9866\mathrm{e}{-08}\)
		& \(9.9869\mathrm{e}{-08}\) & \(9.9829\mathrm{e}{-08}\)\\
		\addlinespace[0.7mm]
		
		\multirow{3}{*}{%
			\makecell[c]{PGDN\\[-0.5mm]
				\scriptsize \(\alpha_0=1,\ \beta=0.5\)\\[-0.7mm]
				\scriptsize \(\sigma_A=10^{-4},\
				\varepsilon_N=10^{-3}\)\\[-0.7mm]
				\scriptsize \((\eta,s_N,j_N)=(0.8,5,3)\)}}
		& IT  & 8 & 8 & 8 & 8 & 8 & 8\\*
		& CPU & 0.003 & 0.0005 & 0.0009 & 0.0018 & 0.004 & 0.0111\\*
		& RES & \(7.1176\mathrm{e}{-15}\) & \(1.574\mathrm{e}{-15}\)
		& \(1.4733\mathrm{e}{-14}\) & \(1.4261\mathrm{e}{-15}\)
		& \(1.574\mathrm{e}{-15}\) & \(1.2162\mathrm{e}{-15}\)\\
		
		\hline
		
		\multirow{3}{*}{%
			\makecell[c]{\textbf{SA-PGS}\\
				\(\bar{\gamma}=2\)}}
		& IT  & 7 & 7 & 7 & 7 & 7 & 7\\*
		& CPU & 0.0017 & 0.0032 & 0.0063 & 0.0101 & 0.0151 & 0.0512\\*
		& RES & \(8.8571\mathrm{e}{-08}\) & \(8.8711\mathrm{e}{-08}\)
		& \(8.8781\mathrm{e}{-08}\) & \(8.8804\mathrm{e}{-08}\)
		& \(8.8815\mathrm{e}{-08}\) & \(8.8822\mathrm{e}{-08}\)\\
		\addlinespace[0.7mm]
		
		\multirow{3}{*}{%
			\makecell[c]{\textbf{SA-PSOR}\\
				\(\alpha=0.95,\ \bar{\gamma}=5\)}}
		& IT  & 7 & 7 & 7 & 7 & 7 & 7\\*
		& CPU & 0.0018 & 0.0047 & 0.0068 & 0.0095 & 0.0137 & 0.0532\\*
		& RES & \(9.8516\mathrm{e}{-08}\) & \(9.8678\mathrm{e}{-08}\)
		& \(9.8758\mathrm{e}{-08}\) & \(9.8785\mathrm{e}{-08}\)
		& \(9.8799\mathrm{e}{-08}\) & \(9.8807\mathrm{e}{-08}\)\\
		
	\end{longtable}
	\endgroup

	Table~\ref{tab:recent-comparison} shows that the proposed acceleration
	remains effective on this independent benchmark. SA-PGS requires seven
	iterations for every tested dimension, reducing the iteration count of PGS
	by approximately \(61\%\)-\(63\%\). Similarly, SA-PSOR requires seven
	iterations throughout, representing a reduction of approximately
	\(50\%\)--\(53\%\) relative to PSOR. The iteration counts of the proposed
	methods are comparable to those of the MAP-type methods and are uniformly
	smaller than those of PGDN. In contrast, EGA requires approximately
	\(8.8\times10^3\) iterations.
	
	The computational advantage of the proposed methods becomes more apparent
	as the dimension increases. Although the MAP-type methods require only
	five to seven iterations, their product-space operations result in
	considerably larger CPU times. At \(n=5000\), for example, SA-PGS and
	SA-PSOR require approximately \(0.05\) seconds, whereas the MAP-type
	methods require approximately one second. PGDN records the smallest CPU
	times for most dimensions on this tridiagonal benchmark, owing to the
	effectiveness of its active-face refinement for this particular structure.
	Nevertheless, SA-PGS and SA-PSOR require one fewer iteration, avoid an
	additional active-face linear-system solve, and provide a favorable balance
	between iteration count and computational cost.

We also compare the methods on the sequence of LCPs arising
from the American put-option problem in Example~\ref{Ex5}.
For each space-time grid, SA-PGS and SA-PSOR use the parameters
reported in Table~\ref{tab:ex5-comparison}. The MAP-type methods
and PGDN use the settings given in Table~\ref{tab:recent-comparison}.

As in the main experiments, the initial approximation for the LCP
at time level \(\tau_{\ell+1}\) is
\[
\boldsymbol z^{\,\ell+1,0}
=\bigl[\boldsymbol u^{\,\ell}
-\boldsymbol g^{\,\ell+1}\bigr]_+,
\qquad \ell=0,\ldots,M-1.
\]
At each time level, the natural residual of the returned point
is checked against the tolerance \(10^{-7}\) in the original LCP.
The iteration limit is \(1200\) per solver call. One call is made
per time level for SA-PGS, SA-PSOR, and PGDN, and up to four calls
are allowed for the MAP-type methods and EGA. If a returned point
fails the residual test, the solve is restarted from the same
warm start with the internal tolerance divided by ten.

We report \(\mathrm{IT}\) and \(\mathrm{CPU}\) for each space-time
grid \((N,M)\). For a successful run, \(\mathrm{IT}\) is the total
iteration count over all \(M\) time levels, including all solver
calls. The reported \(\mathrm{CPU}\) is the median elapsed time
in seconds for the full time march over nine runs in rotating
method order after one unrecorded warm-up. Timing begins after
assembly of the grid and coefficient matrix and includes all
solver calls and residual checks. Accuracy is checked using
\(\mathrm{RES}\), the largest terminal natural residual across
the \(M\) time levels. A run is marked \emph{Fail} if the residual
tolerance is missed at any time level after the allowed calls.

	\begin{table}[H]
		\centering
		\caption{Comparison with recent projection-based methods on the
			American put-option problem.}
		\label{tab:recent-american-comparison}
		\footnotesize
		\setlength{\tabcolsep}{2.5pt}
		\renewcommand{\arraystretch}{1.12}
		\begin{tabular}{@{}
				>{\centering\arraybackslash}p{0.16\textwidth}
				>{\centering\arraybackslash}p{0.06\textwidth}
				*{5}{>{\centering\arraybackslash}p{0.135\textwidth}}
				@{}}
			\hline
			Method & 
			& \((400,200)\)
			& \((600,400)\)
			& \((800,600)\)
			& \((800,800)\)
			& \((1000,1000)\)\\
			\hline
			
			\multirow{2}{*}{MAP}
			& IT  & 81133 & \textit{Fail} & \textit{Fail}
			& \textit{Fail} & \textit{Fail}\\*
			& CPU & 6.4041 & -- & -- & -- & --\\
			\addlinespace[0.7mm]
			
			\multirow{2}{*}{AMAP}
			& IT  & 8195 & 17242 & 20717 & 33578 & 33529\\*
			& CPU & 4.4765 & 11.6474 & 18.7838 & 24.7777 & 35.6299\\
			\addlinespace[0.7mm]
			
			\multirow{2}{*}{MAP\(^{+}\)}
			& IT  & 23836 & \textit{Fail} & \textit{Fail}
			& \textit{Fail} & \textit{Fail}\\*
			& CPU & 4.7725 & -- & -- & -- & --\\
			\addlinespace[0.7mm]
			
			\multirow{2}{*}{AMAP\(^{+}\)}
			& IT  & 6034 & 12162 & 16822 & 25685 & 27355\\*
			& CPU & 4.4856 & 11.0451 & 18.437 & 24.1353 & 34.7076\\
			\addlinespace[0.7mm]
			
			\multirow{2}{*}{EGA}
			& IT  & \textit{Fail} & \textit{Fail} & \textit{Fail}
			& 198476 & \textit{Fail}\\*
			& CPU & -- & -- & -- & 14.9668 & --\\
			\addlinespace[0.7mm]
			
			\multirow{2}{*}{PGDN}
			& IT  & 1772 & 5288 & 10968 & 5071 & 8569\\*
			& CPU & 0.2766 & 1.3015 & 3.2663 & 1.4706 & 3.0864\\
			
			\hline
			
			\multirow{2}{*}{\textbf{SA-PGS}}
			& IT  & 605 & 1206 & 1807 & 1860 & 2447\\*
			& CPU & 0.1862 & 0.4061 & 0.8653 & 0.8587 & 1.3154\\
			\addlinespace[0.7mm]
			
			\multirow{2}{*}{\textbf{SA-PSOR}}
			& IT  & 423 & 825 & 1231 & 1263 & 1576\\*
			& CPU & 0.143 & 0.2983 & 0.5573 & 0.5867 & 0.8753\\
			
			\hline
		\end{tabular}
	\end{table}

	Table~\ref{tab:recent-american-comparison} shows that SA-PGS and
	SA-PSOR attain the two smallest accumulated iteration counts on every
	grid. Relative to PGDN, SA-PGS reduces the iteration count by
	approximately \(63\%\)-\(84\%\), while SA-PSOR gives reductions of
	approximately \(75\%\)-\(89\%\). The advantages over AMAP and
	AMAP\(^{+}\) are still larger. On several grids, MAP, MAP\(^{+}\), and EGA fail to reach the prescribed residual tolerance within the allowed solver calls
	at one or more time levels.
	
	The reductions in iteration count are also reflected in the CPU times.
	Among the recent methods and the proposed methods compared in this
	table, SA-PSOR records the smallest CPU time on every grid. On the
	finest grid, it requires \(1576\) iterations and \(0.8753\) seconds,
	compared with \(8569\) iterations and \(3.0864\) seconds for PGDN.
	These results indicate that the proposed acceleration remains effective
	for the sequence of LCPs arising from the option-pricing discretization,
	despite the different formulations and computational structures of the
	compared methods.

\section{Conclusions and future work}
\label{sec:conclusions}

A safeguarded spectral acceleration framework is developed for the
classical PGS and PSOR methods. Exact iterate-wise equivalences with
particular modulus-based and fixed-point iterations are established
for specific parameter choices. A secant-based spectral correction
is combined with conditions on the safeguarding functional and the
natural residual, and the component-wise structure of the classical
projected sweeps is retained.

With the weighted fixed-point residual as the safeguarding functional,
\(Q\)-linear decay of the weighted fixed-point residual and \(R\)-linear convergence of the
iterates are established for sweeps that are contractive in a weighted
infinity norm. A computable relaxation bound is obtained for
\(H_+\)-matrices, and a \(P\)-matrix outside this class is exhibited
for which the PGS sweep is contractive for every \(q\). For symmetric
positive definite problems, a \(Q\)-linear objective-gap bound and
\(R\)-linear convergence of the iterates are established for
\(0<\alpha<2\) by using the quadratic objective as the safeguarding
functional. Under strict complementarity, conditions for eliminating
an error component by extrapolation are derived on the identified face.

Reductions in outer iteration counts are observed for SA-PGS and
SA-PSOR relative to their classical counterparts. Their computing
times are competitive with those of recent modulus-based and
projection-based methods on the tested problems. In each matched
comparison, the same sweep procedure is used in both runs, with
spectral extrapolation disabled in the control. Reductions in both
the projected sweep count and the median computing time are observed
with spectral extrapolation in seven of the ten comparisons. For the
American put-option problem, overlapping option-value and
early-exercise boundary curves are obtained with SA-PGS and SA-PSOR
on the finest grid.

The present work also suggests several directions for further study:
\begin{itemize}
	\item Adaptive selection of the relaxation parameter and the
	extrapolation bounds is suggested to reduce parameter tuning,
	along with block or parallel projected sweeps to lower
	computational cost.
	
	\item Corrections based on several recent directions are proposed
	for addressing multiple slowly decaying error components.
	
	\item Further analysis is needed to extend the local results
	beyond strict complementarity and the global results to weaker
	conditions on the projected sweep.
	
	\item Nonlinear complementarity problems, variational inequalities,
	and related projected fixed-point methods are identified as
	settings for further investigation of the safeguarding framework.
\end{itemize}

		\section*{Acknowledgements}
		
		The first author acknowledges the support of the Ministry of Education,
		Government of India, through the GATE fellowship (Registration No.
		MA22S25023148).
		
		\section*{Statements and Declarations}
		
		\noindent
		\textbf{Funding.}
		The authors received no funding for this work.
		
		\medskip
		\noindent
		\textbf{Competing Interests.}
		The authors declare that they have no financial or non-financial interests
		that are directly or indirectly related to the work reported in this article.	
		
		\subsection*{Data Availability}
		No data were used for the research presented in this work.

\appendix

\section{Proof of the iterate-wise equivalences}
\label{app:iteration-equivalence}

\begin{proof}[Proof of Proposition~\ref{prop:iteration-equivalence}]
	\textnormal{(i)}
	Adding \(Lx^{k+1}\) to both sides of the iteration in
	\eqref{eq:mbds-L-iteration} and using the recovery formula gives
	\[
	2Dx^{k+1}
	=\gamma\bigl(Lz^{k+1}+Uz^k-q\bigr).
	\]
	Since \(z^{k+1}=2[x^{k+1}]_+/\gamma\) and \(\gamma>0\), it follows that
	\[
	z^{k+1}
	=
	\left[D^{-1}\bigl(Lz^{k+1}+Uz^k-q\bigr)\right]_+.
	\]
	Component-wise, this is the projected sweep
	\eqref{eq:projected-splitting-map} with \(\alpha=1\). Hence
	\(z^{k+1}=T_1(z^k)\).
	
	\textnormal{(ii)}
	Substituting \(\Omega=\alpha D^{-1}\) and using
	\(z^k=[\xi^k]_+\) in \eqref{eq:fang-algorithm2} gives
	\[
	\xi^{k+1}
	=(1-\alpha)z^k
	+\alpha D^{-1}\bigl(Lz^{k+1}+Uz^k-q\bigr).
	\]
	Taking the component-wise positive part yields
	\[
	z^{k+1}
	=
	\left[
	(1-\alpha)z^k
	+\alpha D^{-1}\bigl(Lz^{k+1}+Uz^k-q\bigr)
	\right]_+.
	\]
	This is the projected sweep \eqref{eq:projected-splitting-map}, so
	\(z^{k+1}=T_\alpha(z^k)\).
\end{proof}

\section{Parameter search and sensitivity}
\label{app:parameter-selection}

\subsection{Parameter search grids}

For MSOR, GTMMSOR, PSOR, and SA-PSOR, the coarse relaxation
grid was
$
\alpha\in\{0.5,0.55,\ldots,1.95\}.
$
The coarse and refined searches for PSOR and SA-PSOR were
restricted to the convergence intervals given in
Subsection~\ref{subsec:parameter-selection}. The relaxation
parameter was refined within \(0.05\) of the coarse selection
using increments of \(0.01\).

For SA-PGS and SA-PSOR, the coarse candidates for the upper
bound on the extrapolation coefficient were drawn from
$
\{0.1,0.25,0.5,0.75,1,1.5,2,3,4,5,6\}.
$
Examples~\ref{Ex1}--\ref{Ex5} used the first five values. The
sparse LCP benchmark in
Subsection~\ref{subsec:recent-projection-comparison} used the
full set, with calibration at \(n=300\) and the same coarse
relaxation grid for PSOR and SA-PSOR. In both sets of experiments,
SA-PGS used \(\alpha=1\), and the accelerated methods used
\(\underline\gamma=0.05\) and \(\theta=0.99\).

For Examples~\ref{Ex1}--\ref{Ex5}, the search for
\(\bar\gamma\) was refined within \(0.2\) of the coarse selection
using increments of \(0.05\), subject to
\(0.05\leq\bar\gamma\leq1.5\). When the coarse search selected
\(\bar\gamma=1\), the refinement tested values ranging from
\(0.8\) to \(1.5\). For SA-PSOR, we refined one parameter at a
time and also tested joint changes of \(0\) and \(\pm0.01\) in
\(\alpha\) and \(0\) and \(\pm0.05\) in \(\bar\gamma\) around
the coarse pair. For SA-PGS in the porous-dam problem, we
retained the refined value as a candidate in an additional search
from \(1.5\) in increments of \(0.25\), up to \(10\) for
\(\tau=3\) and up to \(5\) for \(\tau=4,5\).

For DRTMGS and DRTMSOR, the coarse grids were
$
\vartheta\in\{0.5,0.6,\ldots,1.2\},
~
\omega_1\in\{0,0.1,\ldots,1\},
$
with \(\omega_2=0\). DRTMGS used \(\alpha=1\), while DRTMSOR
used \(\alpha\in\{0.8,1.0,\ldots,2.2\}\) for
Examples~\ref{Ex1}--\ref{Ex4}. For DRTMSOR in
Example~\ref{Ex5}, the coarse grids were
$
\alpha\in\{1,1.25,1.5,1.75\},~
\vartheta\in\{0.6,0.8,1,1.2\},~
\omega_1\in\{0.5,0.75,1\}.
$
The refined searches used increments of \(0.05\) within \(0.15\)
of the coarse \(\vartheta\) and \(\omega_1\) selections. For
DRTMSOR, the same increments were used within \(0.2\) of the
coarse \(\alpha\) selection. We also tested joint displacements
of \(0\) and \(\pm0.05\) in the parameters being tuned. For
a coarse selection of \(\vartheta=1.2\), the search was extended
to \(1.5\). For DRTMSOR, a coarse selection of
\(\alpha\geq1.75\) prompted an extension in increments of
\(0.1\) up to \(2.5\).

\subsection{Verification of the relaxation parameters}

Table~\ref{tab:projected-parameter-verification} compares the
selected PSOR and SA-PSOR relaxation parameters with their
applicable upper bounds. For the symmetric positive definite
problems, the bound \(2\) applies to every tested dimension
and grid. For the \(H_+\)-matrix problems in
Examples~\ref{Ex2} and \ref{Ex4}, the smallest upper bound
among the tested dimensions occurs at \(m=500\). The table
therefore uses this dimension to verify the selected parameters
for all tested sizes. PGS and SA-PGS use \(\alpha=1\), which
also lies inside the applicable intervals.

\begin{table}[H]
	\centering
	\caption{Verification of the sufficient convergence bounds for the
		relaxation parameters used in PSOR and SA-PSOR.}
	\label{tab:projected-parameter-verification}
	\footnotesize
	\setlength{\tabcolsep}{3.5pt}
	\renewcommand{\arraystretch}{1.12}
	\begin{tabular}{cclccccc}
		\hline
		Example & Case & Matrix class
		& \(r\) & \(\alpha_{\max}\)
		& \(\alpha_{\mathrm{PSOR}}\)
		& \(\alpha_{\mathrm{SA\text{-}PSOR}}\)
		& Verified\\
		\hline
		\multirow{2}{*}{\ref{Ex1}}
		& \(\mu=1\) & SPD & -- & \(2\) & \(1.26\) & \(1.2\) & Yes\\
		& \(\mu=4\) & SPD & -- & \(2\) & \(1.11\) & \(0.99\) & Yes\\
		\hline
		\multirow{2}{*}{\ref{Ex2}}
		& \(\mu=1\) & \(H_+\) & \(0.6928\) & \(1.1815\)
		& \(1.18\) & \(1.09\) & Yes\\
		& \(\mu=4\) & \(H_+\) & \(0.4330\) & \(1.3957\)
		& \(1.07\) & \(0.99\) & Yes\\
		\hline
		\multirow{4}{*}{\ref{Ex3}}
		& \(\tau=2\) & SPD & -- & \(2\) & \(1.23\) & \(1.2\) & Yes\\
		& \(\tau=3\) & SPD & -- & \(2\) & \(1.5\) & \(1.49\) & Yes\\
		& \(\tau=4\) & SPD & -- & \(2\) & \(1.7\) & \(1.7\) & Yes\\
		& \(\tau=5\) & SPD & -- & \(2\) & \(1.84\) & \(1.84\) & Yes\\
		\hline
		\multirow{2}{*}{\ref{Ex4}}
		& \(\mu=1\) & \(H_+\) & \(0.3200\) & \(1.5152\)
		& \(1.01\) & \(0.96\) & Yes\\
		& \(\mu=4\) & \(H_+\) & \(0.2000\) & \(1.6667\)
		& \(1.01\) & \(1.01\) & Yes\\
		\hline
		\multirow{5}{*}{\ref{Ex5}}
		& \((400,200)\)   & SPD & -- & \(2\) & \(1.28\) & \(1.23\) & Yes\\
		& \((600,400)\)   & SPD & -- & \(2\) & \(1.31\) & \(1.29\) & Yes\\
		& \((800,600)\)   & SPD & -- & \(2\) & \(1.34\) & \(1.33\) & Yes\\
		& \((800,800)\)   & SPD & -- & \(2\) & \(1.31\) & \(1.31\) & Yes\\
		& \((1000,1000)\) & SPD & -- & \(2\) & \(1.35\) & \(1.35\) & Yes\\
		\hline
	\end{tabular}
\end{table}

The bounds in Table~\ref{tab:projected-parameter-verification} are
sufficient rather than necessary. Hence, a parameter outside a listed
interval is not thereby guaranteed to cause divergence. The table shows
only that every parameter retained for the final PSOR and SA-PSOR
comparisons satisfies an applicable convergence theorem for every tested
problem dimension.


\subsection{Sensitivity to the relaxation parameter}

To examine the dependence on the SOR parameter more closely, additional
sensitivity experiments are performed for MSOR, GTMMSOR, DRTMSOR, PSOR,
and SA-PSOR. All parameters other than \(\alpha\) are fixed at their
previously selected values. For Examples~\ref{Ex1}, \ref{Ex2}, and
\ref{Ex4}, the iteration count is plotted against \(\alpha\) at \(m=200\)
for \(\mu=1\) and \(\mu=4\). The same comparison is made for
\(\tau=3,4\) in Example~\ref{Ex3} and for the grids
\((N,M)=(800,800)\) and \((1000,1000)\) in Example~\ref{Ex5}.

\begin{figure}[H]
	\centering
	\includegraphics[width=0.38\textwidth]{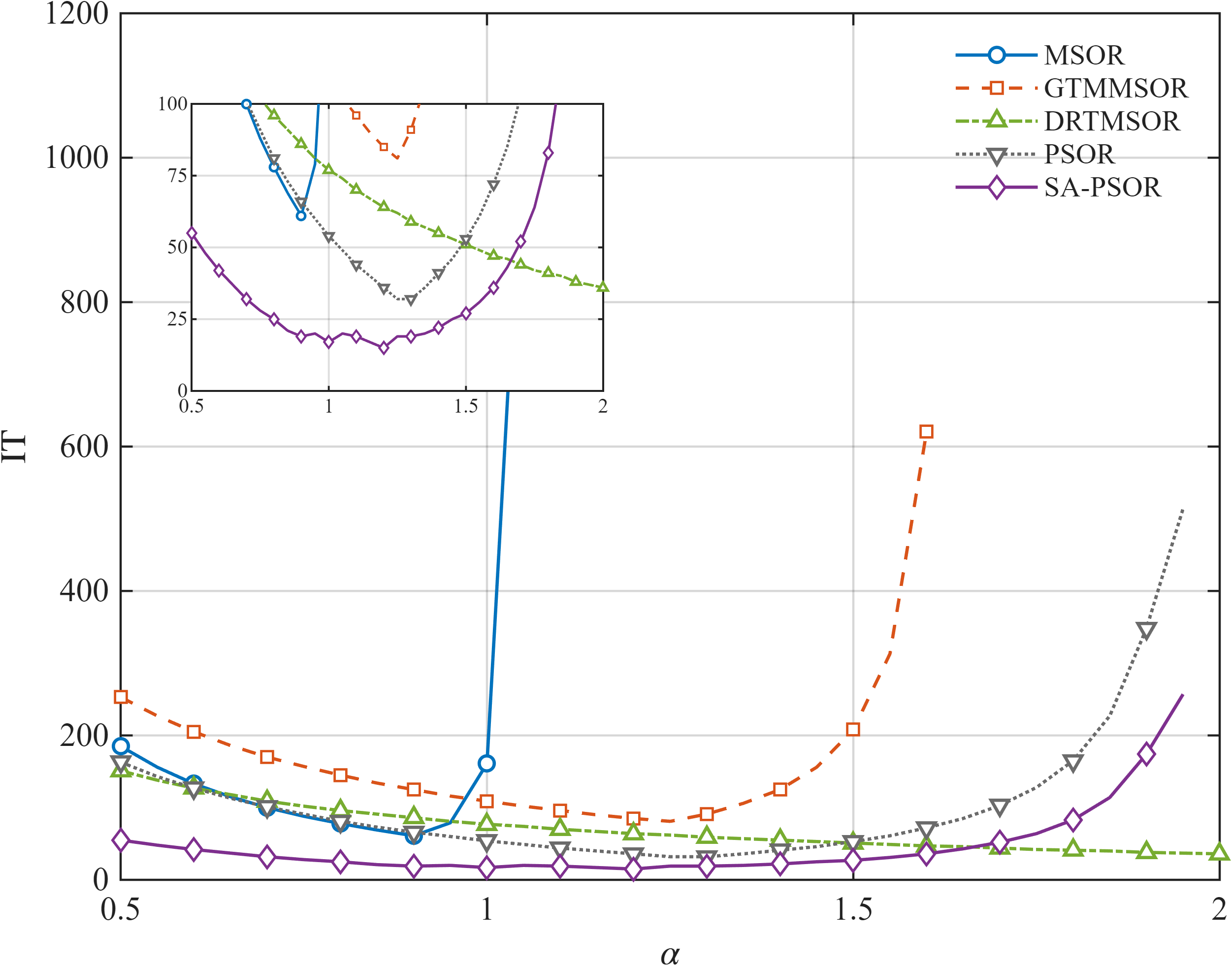}%
	\hspace{0.025\textwidth}%
	\includegraphics[width=0.38\textwidth]{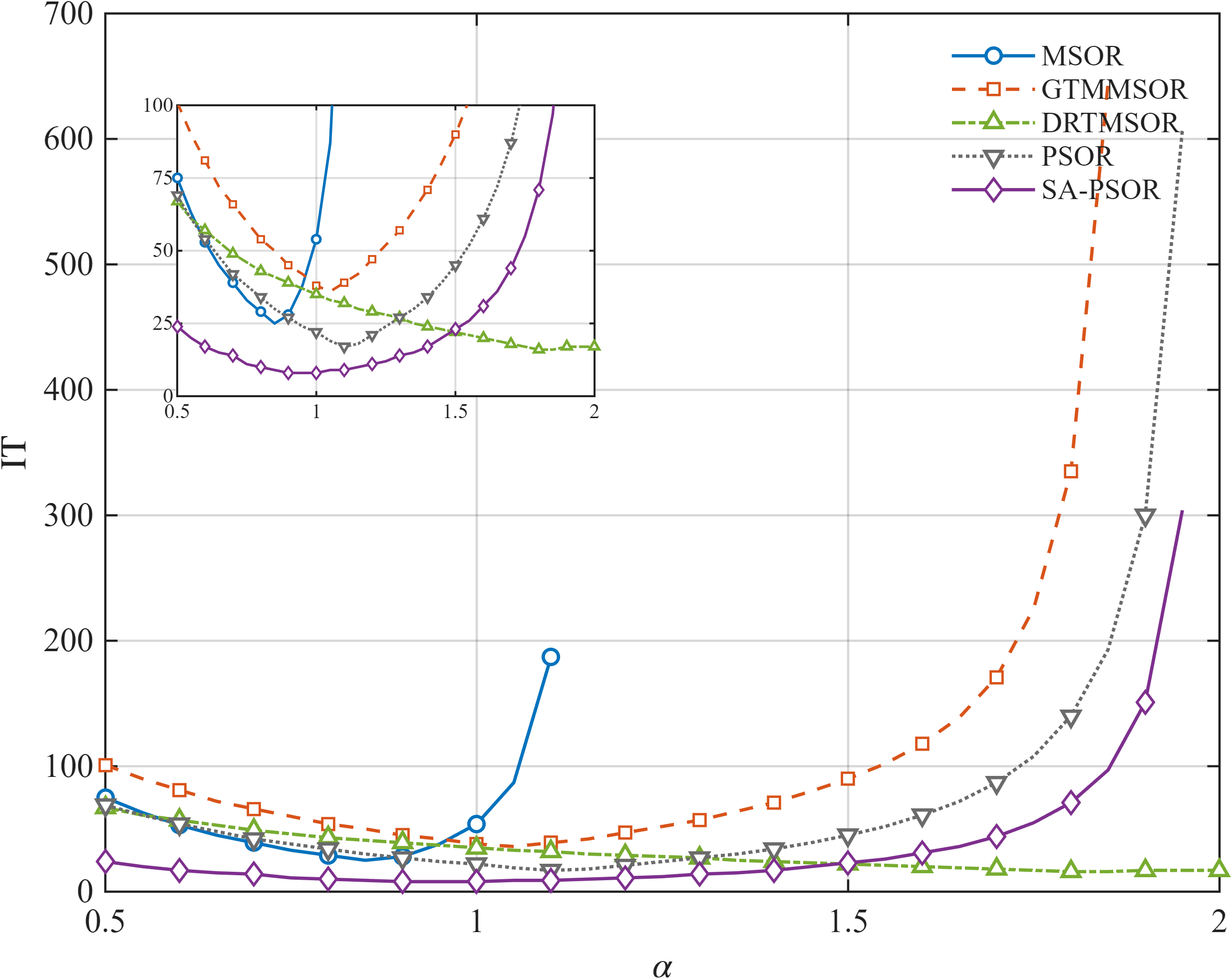}
	\caption{Dependence of the iteration count on the SOR parameter
		\(\alpha\) for Example~\ref{Ex1} with \(m=200\):
		\(\mu=1\) (left) and \(\mu=4\) (right).}
	\label{fig:alpha-ex1}
\end{figure}

\begin{figure}[H]
	\centering
	\includegraphics[width=0.38\textwidth]{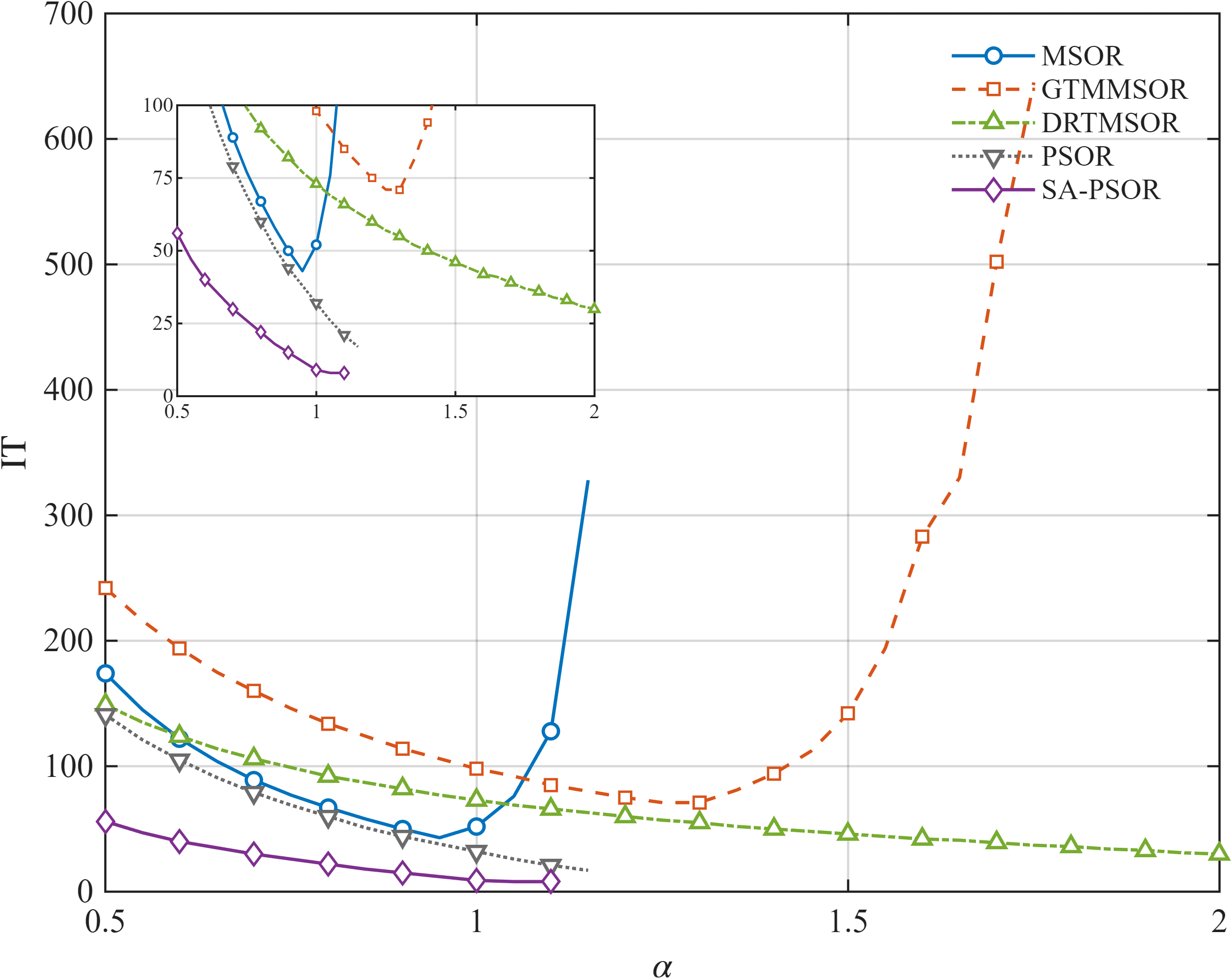}%
	\hspace{0.025\textwidth}%
	\includegraphics[width=0.38\textwidth]{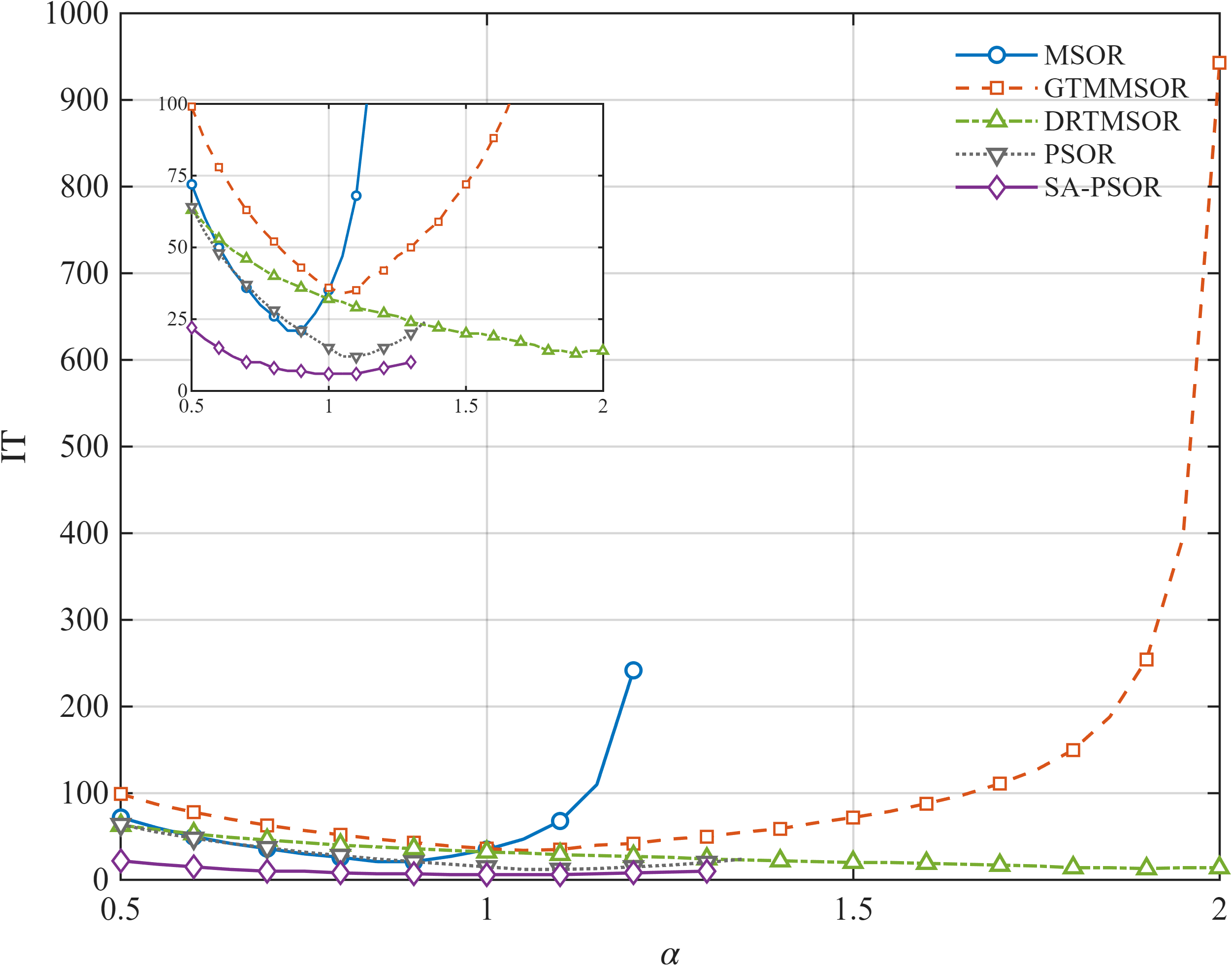}
	\caption{Dependence of the iteration count on the SOR parameter
		\(\alpha\) for Example~\ref{Ex2} with \(m=200\):
		\(\mu=1\) (left) and \(\mu=4\) (right).}
	\label{fig:alpha-ex2}
\end{figure}

\begin{figure}[H]
	\centering
	\includegraphics[width=0.38\textwidth]{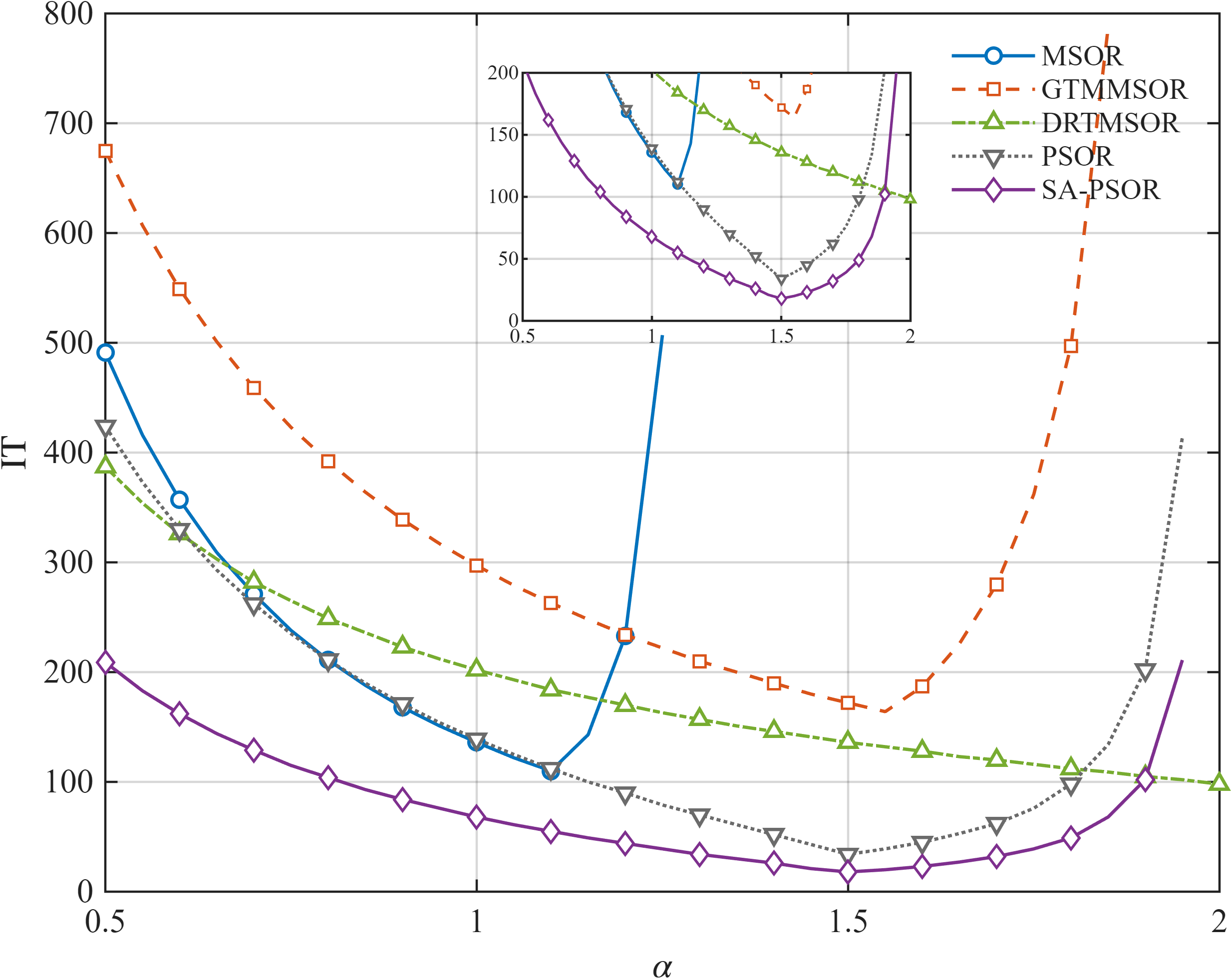}%
	\hspace{0.025\textwidth}%
	\includegraphics[width=0.38\textwidth]{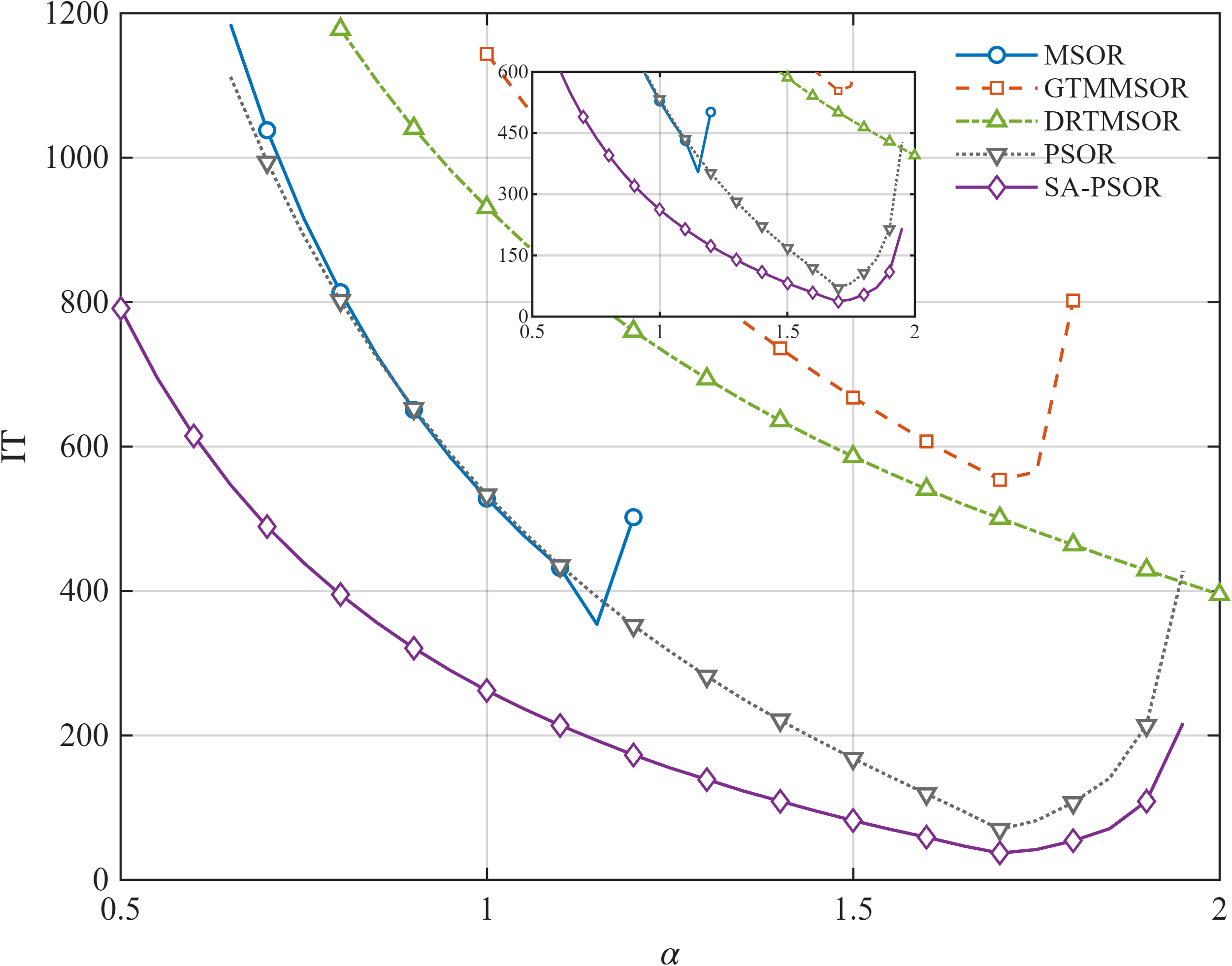}
	\caption{Dependence of the iteration count on the SOR parameter
		\(\alpha\) for the porous-dam problem in Example~\ref{Ex3}:
		\(\tau=3\) (left) and \(\tau=4\) (right).}
	\label{fig:alpha-ex3}
\end{figure}

\begin{figure}[H]
	\centering
	\includegraphics[width=0.38\textwidth]{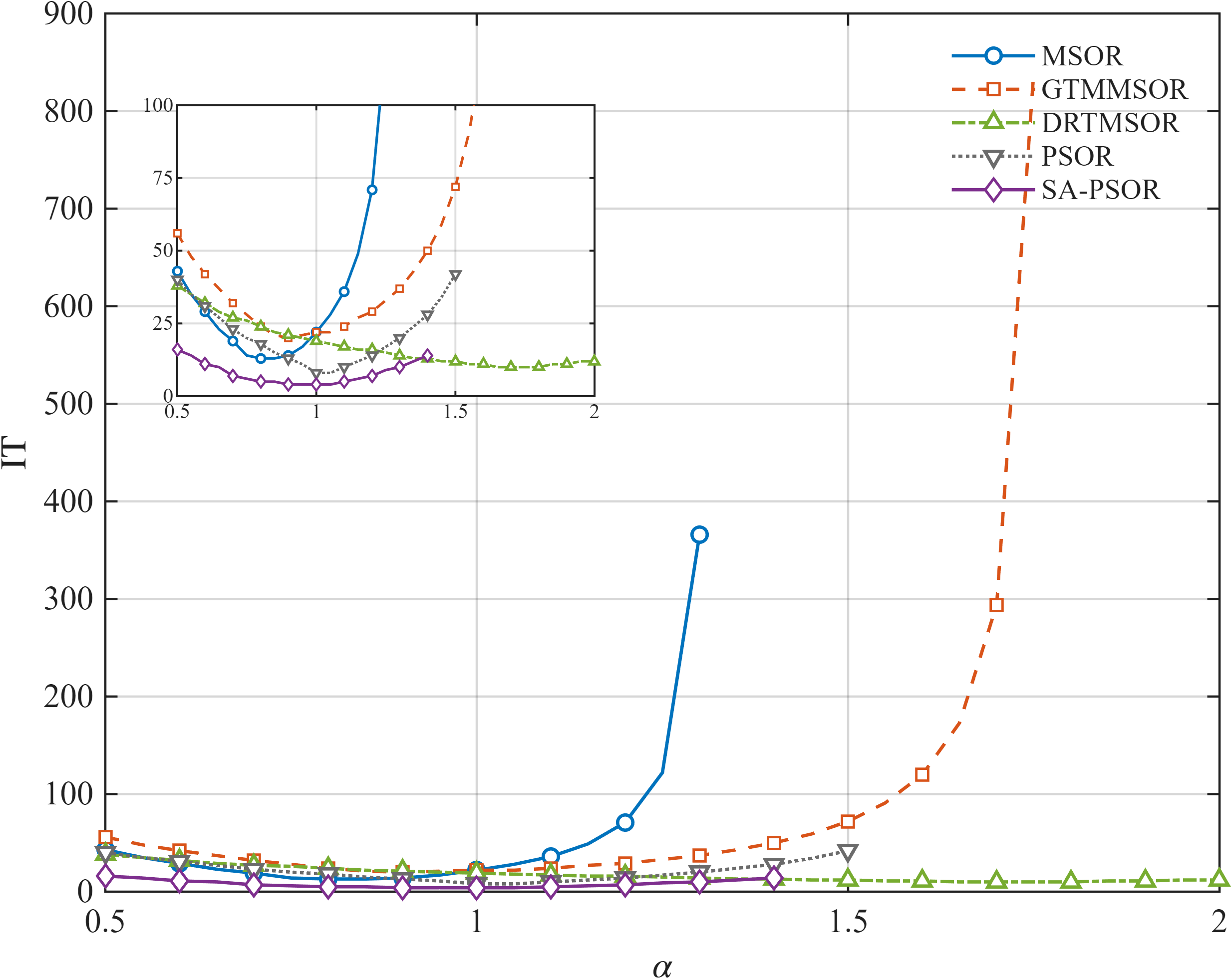}%
	\hspace{0.025\textwidth}%
	\includegraphics[width=0.38\textwidth]{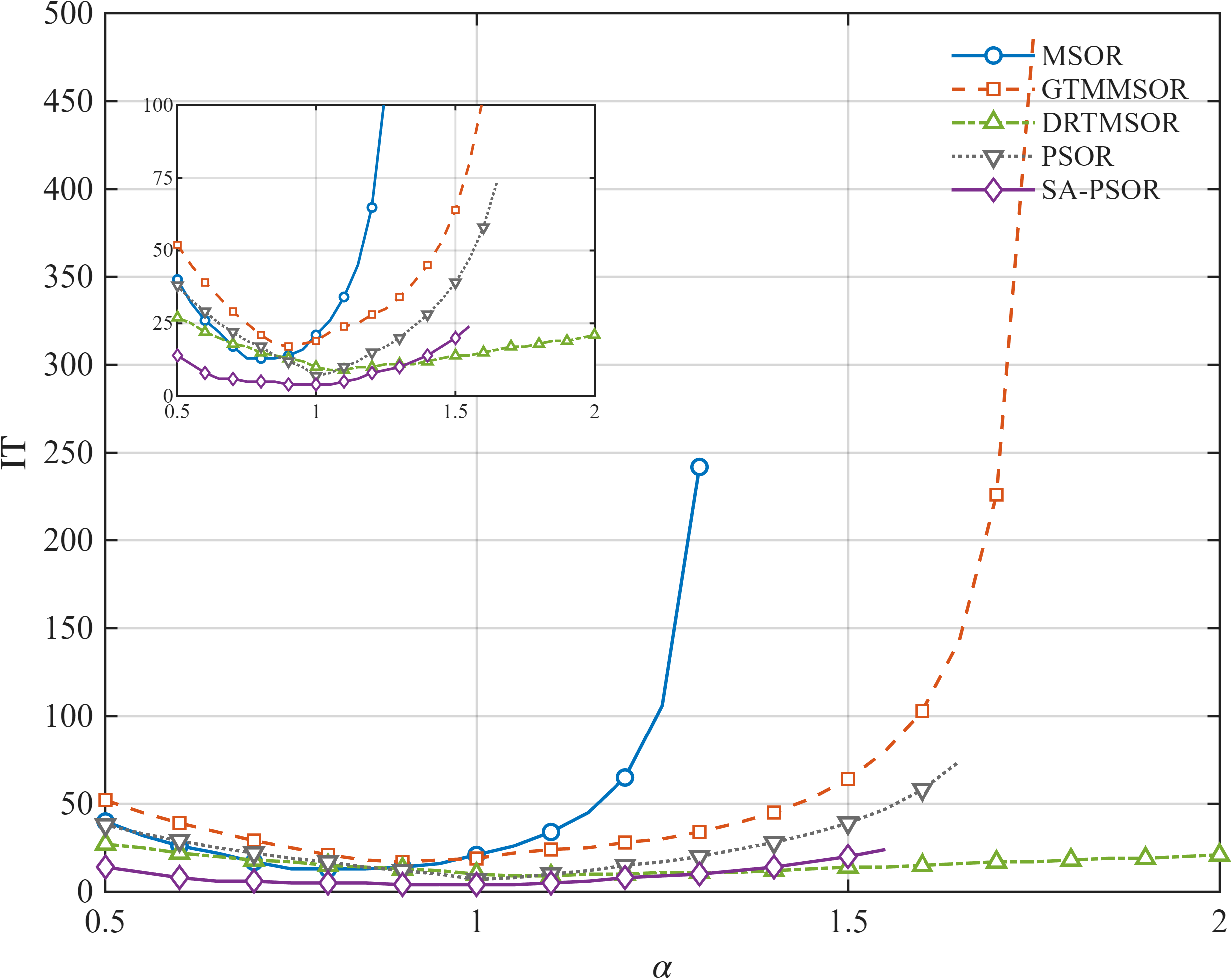}
	\caption{Dependence of the iteration count on the SOR parameter
		\(\alpha\) for Example~\ref{Ex4} with \(m=200\):
		\(\mu=1\) (left) and \(\mu=4\) (right).}
	\label{fig:alpha-ex4}
\end{figure}

\begin{figure}[H]
	\centering
	\includegraphics[width=0.38\textwidth]{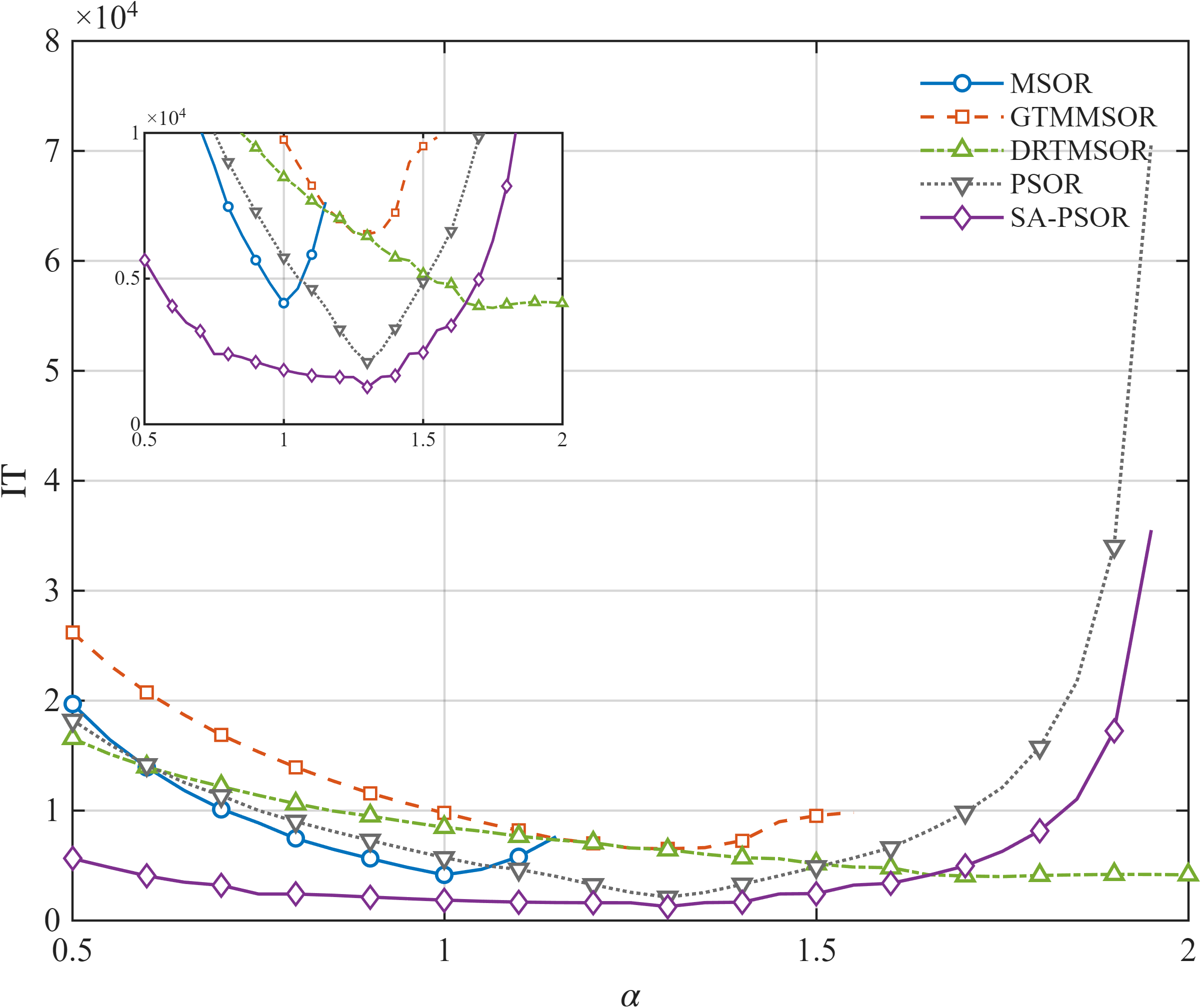}%
	\hspace{0.025\textwidth}%
	\includegraphics[width=0.38\textwidth]{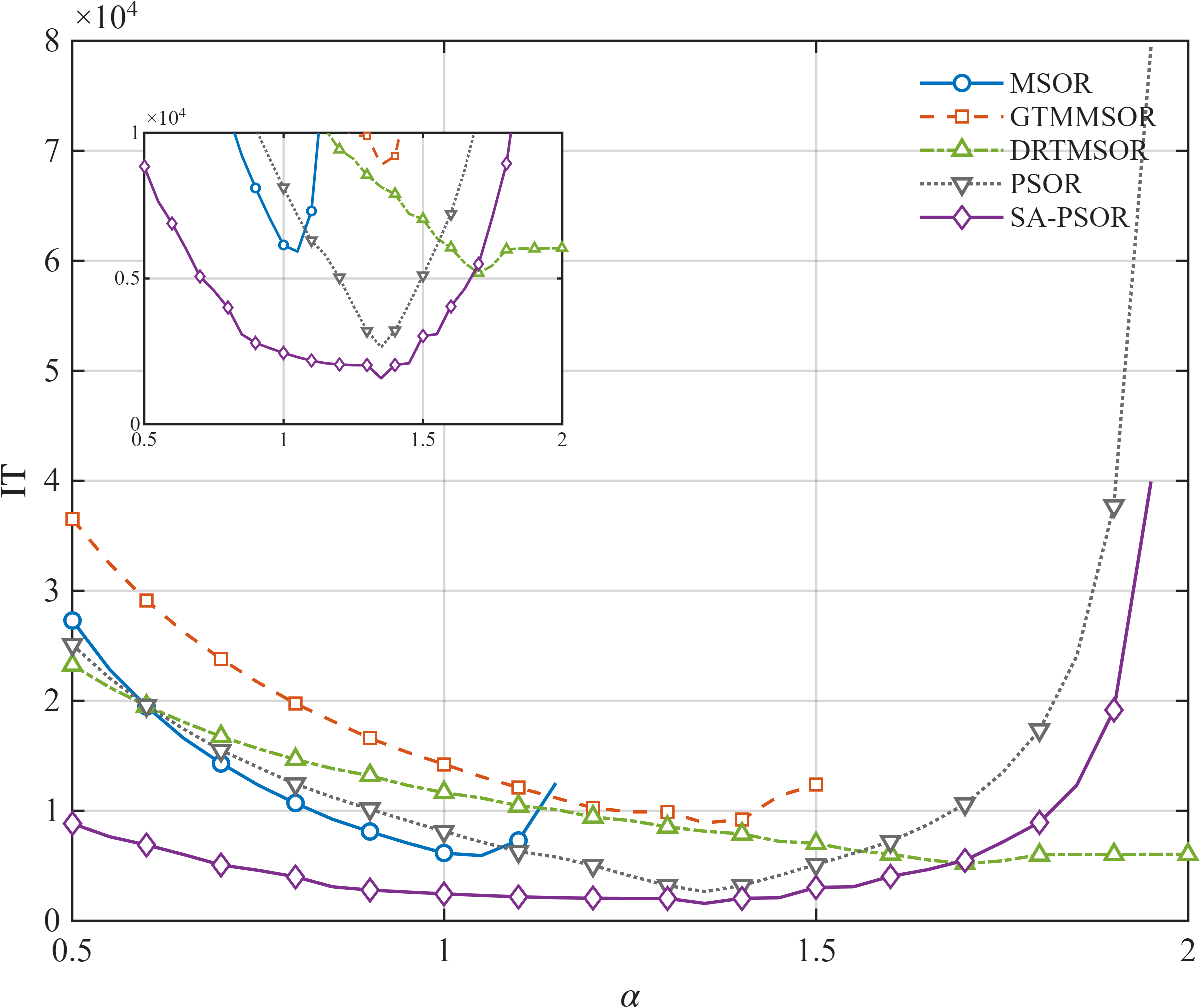}
	\caption{Dependence of the accumulated iteration count on the SOR
		parameter \(\alpha\) for the American put-option problem in
		Example~\ref{Ex5}: \((N,M)=(800,800)\) (left) and
		\((N,M)=(1000,1000)\) (right).}
	\label{fig:alpha-ex5}
\end{figure}

Figures~\ref{fig:alpha-ex1}--\ref{fig:alpha-ex5} show how the
outer iteration counts of the five SOR-type methods vary with
\(\alpha\). For PSOR and SA-PSOR, the tests were restricted to
their respective sufficient convergence intervals. Each curve
shows the counts for runs that met the stopping criterion
within the prescribed iteration limit.

	\bibliographystyle{elsarticle-num}
	\bibliography{cas-refs_1}
\end{document}